\documentclass[11pt, dvipsnames]{article}
\usepackage{amsmath}
\usepackage{amsthm}
\usepackage{mathtools}
\usepackage{amssymb}
\usepackage[makeroom]{cancel}

\usepackage{pdflscape}
\usepackage{multirow} 
\usepackage{graphicx}
\usepackage{tikz}
\usetikzlibrary{patterns}
\usetikzlibrary{decorations.pathreplacing}

\usepackage{xcolor}

\usepackage{enumitem}
\usepackage{hyperref}
\hypersetup{
    colorlinks,
    citecolor=BlueViolet,
    filecolor=blue,
    linkcolor=black,
    urlcolor=BlueViolet
}

\DeclareMathOperator*{\argmin}{\rm argmin}
\DeclareMathOperator*{\esssup}{\rm ess\,sup}
\DeclareMathOperator*{\essinf}{\rm ess\,inf}

\numberwithin{equation}{section}
\newtheorem{theorem}{Theorem}[section]

\newtheorem{lemma}{Lemma}[section]
\newtheorem{prop}{Proposition}[section]

\newtheorem{assumption}{Assumption}

\theoremstyle{definition}

\newtheorem{remark}{Remark}[section]
\newtheorem{example}{Example}[section]

\usepackage{comment}
\usepackage{rotating}
\usepackage{booktabs}
\usepackage{array}
\usepackage{placeins}

\newenvironment{steps}{%
  \begin{list}{}{%
    \setlength{\leftmargin}{1.1cm}
    \setlength{\labelsep}{0.3cm}
  }}{\end{list}}

\usepackage{geometry}
\usepackage{setspace}

\renewenvironment{abstract}
 {\small
  \begin{center}
  \bfseries \abstractname\vspace{-.5em}\vspace{0pt}
  \end{center}
  \list{}{
    \setlength{\leftmargin}{2.4cm}%
    \setlength{\rightmargin}{\leftmargin}%
  }%
  \item\relax}
 {\endlist}

\usepackage[authoryear]{natbib} 
\usepackage{apalike}

\allowdisplaybreaks
\title{Homogeneity Fusion for Sparse Grouped Network VAR Models}

\author{
Panagiotis Andreou\footnote{Department of Mathematics, Technical University of Munich, Germany. \texttt{panagiotis.andreou@tum.de}.} \\ Technical University of Munich
\and
Changryong Baek\footnote{Department of Statistics, Sungkyunkwan University, 25-2 Sungkyunkwan-ro, Jongno-gu, Seoul 03063, Korea. \texttt{crbaek@skku.edu}.} \\Sungkyunkwan University
\and
Vladas Pipiras\footnote{Department of Statistics and Operations Research, University of North Carolina at Chapel Hill, USA. \texttt{pipiras@email.unc.edu}.} \\ University of North Carolina at Chapel Hill
}

\date{\today}
\begin{document}
\maketitle 

\begin{abstract}
    We consider the problem of simultaneous parameter estimation, group detection, and network recovery in the Grouped Network Autoregression model under the setting where the underlying network is sparse and unknown. Building on recent advances in homogeneity fusion for structured regression, we propose an estimator that simultaneously recovers the true group and network structures with high probability, providing specific exponential bounds on the misspecification probability, and derive nonasymptotic concentration bounds for the corresponding estimation and prediction errors. To enable computation in high dimensions, we develop a block coordinate descent scheme iterating over network updates and group and parameter updates based on mixed integer programming. In this vein, we also consider the case where the network is recovered beforehand by a separate method, complementing existing literature on estimation with a known underlying network. We evaluate the finite-sample performance of our method through extensive simulations and illustrate its practical significance using real financial data.
\end{abstract}

\section{Introduction}
The study of network time series is becoming increasingly relevant across diverse fields, ranging from finance and social sciences to biology, with the common theme of multiple interacting time series evolving simultaneously on interconnected entities. A central challenge in these settings is to model and predict the joint evolution of the time series while accounting for the underlying network structure. In this work, we consider the Grouped Network Autoregression (GNAR) model introduced in \cite{zhu2023simultaneous}. Our key and novel contributions for the GNAR model are: $(i)$ we view the estimation problem through the lens of homogeneity fusion, a technique originally developed for the classical grouped linear regression setting; $(ii)$ we establish theoretical guarantees for the homogeneity fusion formulation, involving control of the misspecification probability and estimation error; $(iii)$ we allow for the possibility that the underlying network is unknown and must be inferred from data, along with other model parameters; $(iv)$ we consider several schemes based on mixed integer programs to implement the homogeneity fusion estimation in practice. The biggest challenge is to carve a path for theoretical developments related to part $(ii)$, namely, how to deal with the temporal and cross-sectional dependence structures of the underlying vector autoregressive model and how to extend the proof techniques available for homogeneity fusion estimation to the network setting. 

To define the GNAR model, let $G=(V, E)$ be a graph with adjacency matrix $A^*=(a_{ij}^*)_{i,j\in[d]}\in\{0, 1\}^{d\times d}$, with $[d]=\{1,\dots,d\}$, and without loss of generality, suppose that $V=[d]$. We assume there are no self-loops in the underlying network, i.e., $a_{ii}^*=0$ for $i\in [d]$. The network is assumed to be sparse, namely, the number $s^*$ of edges is significantly smaller than $d^2$. We further assume that there exists a latent partition $\{G_1^*,\dots,G_{K^*}^*\}$ of the node set $V$ into $K^*\geq1$ distinct groups, and say that a node $i\in[d]$ has group label $g_i^*=k\in[K^*]$ if $i\in G_{k}^*$. Set $\mathcal{G}^*=(g_i^*)_{i\in[d]}\in[K^*]^d$. The symbol $*$ is used throughout to indicate the true parameter values; candidate values will not carry the symbol and the distinction will be important to keep track of in the context of homogeneity fusion.

Let $Y_t=(Y_{1,t},\dots,Y_{d,t})'$ denote the $d$-vector time series at time $t\in\mathbb{Z}$, where $Y_{i,t}$ is associated with node $i\in[d]$. We assume that $\{Y_t\}_{t\in\mathbb{Z}}$ evolves according to the GNAR model (of lag order 1)
\begin{equation}\label{GNAR_model}
    Y_{i,t}=\sum_{j=1}^d\phi_{g_i^*g_j^*}^*\frac{a_{ij}^*}{n_i^*}Y_{j,t-1}+\nu_{g_i^*}^* Y_{i,t-1}+\varepsilon_{i,t}, \qquad i\in[d],
\end{equation}
where $n_i^*=\sum_{j=1}^d a_{ij}^*$ is the out-degree of node $i$, and the residuals $\varepsilon_{i,t}$ are assumed to be i.i.d. (across $i$ and $t$) and to follow a Gaussian distribution with mean 0 and variance $\sigma^2$. In practice, the series \eqref{GNAR_model} is observed for $t\in[T]$. Throughout, we adopt the convention that $1/n_i^*=0$ and hence $a_{ij}^*/n_i^*=0$ whenever $n_i^*=0$, and analogously for candidate networks. In particular, if $n_i^*=0$ for some $i\in[d]$, then the first term on the right-hand side of \eqref{GNAR_model} is equal to zero. We adopt a social network perspective and interpret a directed edge $a_{ij}^*=1$ or $i\to j$ as ``$i$ follows $j$''. Nodes in the same group $G_k^*$ share the own-lag coefficient $\nu_k^*$ and the interaction coefficients $(\phi_{kl}^*)_{l\in[K^*]}$. The coefficient $\phi_{kl}^*$ describes how nodes in group $k$ respond to their network neighbors in group $l$.

When the coefficients of $Y_{j,t-1}$ take a general form $b_{ij}^*$, the model \eqref{GNAR_model} reduces to a standard Vector Autoregression (VAR). Note that the ``diagonal'' terms $\nu_{g_i^*}^*Y_{i,t-1}$ are considered separately in the GNAR model. This is an important feature of the model that will affect its subsequent treatment; incorporating the ``diagonal'' terms into the first term of \eqref{GNAR_model}  leads to a different model which is not the focus of this work. We also note that, a priori, the grouping $\mathcal{G}^*$ of the nodes need not coincide with a possible community structure of the underlying network $A^*$.

As noted above, we address the problem of simultaneously estimating the adjacency matrix $A^*$ of the network, the group memberships $\mathcal{G}^*$ of the nodes, as well as the model parameters, $\phi^*$ and $\nu^*$, by proposing a suitable fusion estimator, establishing theoretical guarantees for its performance in the high-dimensional regime, allowing $d\to\infty$ along with $T\to\infty$, and suggesting several mixed integer programs for its practical implementation. We also specialize our approach to the case where the network is recovered by another method or known a priori. 

We next situate our work within the existing literature on network estimation, group detection, time series models, and homogeneity fusion.

\subsection{Related work}
The problem of inferring an unknown network from time series data is not new. In the VAR context mentioned above, a network, known as the Granger causality network, can be defined to have an edge $i\to j$ whenever $b_{ij}^*\neq0$. In a sparse setting, the Lasso estimation of $B^*=(b_{ij}^*)_{i,j\in[d]}$ was considered in the pioneering work of \cite{basumichailidis2015}. Different approaches were considered in \cite{davis2016sparse}, \cite{brownlees2018realized}, \cite{barigozzi2019nets}, and \cite{barigozzi2024fnets}, among others. Other sparse estimation techniques like best subset selection \citep{fan2018discoveries, guo2020best, roy2022high} have also been extensively analyzed. 

The simultaneous inference of a network and its community/group structure for time series models is less explored. \cite{basu2015network} introduce a group Lasso framework for learning a sparse Granger causality network with group structure from panel time series data. \citet{huang2012learning} jointly estimate a sparse VAR transition matrix and separate clusterings of its rows and columns through a Bayesian model in which the coefficients within each block share a common prior scale. \cite{gudhmundsson2021detecting} propose a spectral clustering algorithm to infer the community structure of a generalized stochastic block model based on time series observations, without recovering the network itself. \cite{martin2024nirvar} introduce a restricted VAR model and propose an estimator that infers the latent group structure and the VAR coefficients without requiring an observed network. \citet{martin2026spectral} show that spectral clustering of the sample covariance matrix can exactly recover the communities of an unobserved stochastic block model with high probability from time series observations. \citet{kim2026latent} study how sending and receiving communities vary across seasons or lag horizons in VAR-type models and derive rates for the fraction of misclassified nodes in each setting. In the GNAR model \eqref{GNAR_model}, the groups are defined by shared own-lag and spillover coefficients and may differ from the communities of $A^*$. A complementary setting is studied in \citet{andreou2026homogeneityfactors}, who consider homogeneous weak factor models arising from grouped network autoregressions on dense networks. In the present work, we focus on sparse networks and seek to recover their individual edges together with the underlying coefficient groups.

Time series models with group structure in the sense of \eqref{GNAR_model} were considered in \cite{su2016identifying} and \cite{wang2018homogeneity} in the context of panel data. Under network time series models assuming a known underlying network, a first network VAR model was considered in \cite{zhu2017network}, who proposed to estimate its parameters via least-squares estimation and established theoretical properties of the approach. Several models have been considered as extensions of this basic model, including by \cite{zhu2020grouped}, who introduced and analyzed a simplified version of the GNAR model, \cite{tang2021network}, who augmented the model of \cite{zhu2017network} with individual effects, and \cite{chen2023community}, where the Community-augmented Network Autoregression (CNAR) model was analyzed, clarifying the distinction between groups and communities. The generalized network VAR model is studied in \cite{knight2020generalized}, with a community version recently analyzed in \cite{nason2025generalized}, while non-linear network VAR models are analyzed in \cite{armillotta2023nonlinear}. \citet{yin2023general} study node-specific autoregressive and network effects with a prespecified network weight matrix and examine the effect of misspecifying that matrix. In a functional-coefficient extension, \citet{yin2026functional} allow these effects to vary with a node-specific threshold variable. Closest to the known-network setting of \eqref{GNAR_model}, \citet{li2026estimation} allow the group-specific own-lag coefficients and group-pair spillover coefficients to vary smoothly over time. Given the adjacency matrix, they establish consistent estimation of both the group memberships and the number of groups. Our contributions to this line of work are the theoretical analysis of the homogeneity fusion estimation assuming an unknown network and other parameters, mixed integer programming (MIP) formulations for estimation, and a numerical assessment of network, group, and parameter recovery.

Models of the form \eqref{GNAR_model} exhibit homogeneity fusion. In the classical linear regression literature, homogeneity fusion can be viewed as an extension of the best subset selection problem, where the sparsity assumption is augmented by that of a latent group structure, with covariates in the same group sharing the same coefficient \citep{shen2010grouping, shen2013constrained, zhu2013simultaneous, ke2015homogeneity, liu2020identification, wang2024supervised}. Our setup \eqref{GNAR_model} is more involved, since there is cross-sectional dependence arising from the unknown network, as well as temporal dependence due to the autoregressive nature of the model. We extend the homogeneity fusion framework to this challenging setup, making it suitable for high-dimensional time series. We draw on the recent work of \cite{wang2024supervised}, who conduct simultaneous group and support recovery, along with parameter estimation, in the classical grouped linear regression setting, and develop a mixed integer programming formulation of the fusion optimization problem. The idea of framing statistical problems as mixed integer programs first appeared in \cite{bertsimas2016} in order to solve the best subset selection problem for much larger dimensions with the use of modern mixed integer solvers, and was further explored in \cite{hastie2020best}. In a functional network autoregression, \citet{zakiyeva2025large} use mixed integer optimization to estimate an unknown binary adjacency matrix together with node-specific autoregressive and network effects.

To the best of our knowledge, this is the first work to give a nonasymptotic bound on the probability of incorrect joint recovery of the directed network and the coefficient groups in a sparse GNAR model when both are unknown. Combining this recovery bound with nonasymptotic bounds on the estimation and prediction errors of the oracle estimator gives corresponding bounds for the homogeneity fusion estimator.

\subsection{Paper structure and notation}
This paper is organized as follows. In Section \ref{S.GroupIdentificationNetworkRecovery}, we provide useful regression expressions of the GNAR model, define appropriate quantities that capture the underlying network and group structures, and present intermediate results. In Section \ref{Section.Theory}, we introduce the optimization problem underlying the homogeneity fusion estimator and study its theoretical properties in terms of misspecification, estimation, and prediction errors. Section~\ref{sec:twostep} studies a two-step procedure that combines network recovery via thresholded Lasso with homogeneity fusion for group estimation, and establishes guarantees for recovering both structures. Section \ref{S.Implementation} describes how estimation can be conducted in practice using mixed integer programming and a block coordinate descent scheme. Section \ref{S.NumericalStudies} presents an extensive simulation study assessing the finite-sample performance of our estimator, as well as an application to a real dataset on stock-index realized volatilities. The proofs of the main results are given in Appendix \ref{appendix_proofs}, while auxiliary results and their proofs are collected in Appendix \ref{appendix_technical_lemmas}.

\vspace{0.3cm}\noindent
\textit{Notation.} We denote the set $\{1,\dots,N\}$ by $[N]$. Let $\mathbb{S}^{d-1}=\{v\in\mathbb{R}^d:\,\|v\|_2=1\}$ denote the unit sphere in $\mathbb{R}^d$. All vectors are column vectors, unless otherwise specified. We shall sometimes write $\mathbb{R}^{d\times 1}$ for $\mathbb{R}^d$ to emphasize that its elements are column vectors. Vectors are denoted with lower-case letters, while matrices are denoted with upper-case letters. The $\ell_p$-norm of a vector $x=(x_1,\dots,x_d)'\in\mathbb{R}^d$ is defined as $\|x\|_p=(\sum_{i=1}^d |x_i|^p)^{1/p}$, for $1\leq p<\infty$, and $\|x\|_\infty=\max_{i\in[d]}|x_i|$. We also define $\|x\|_0=\sum_{i=1}^d1_{\{x_i\neq0\}}$ to be the number of non-zero elements of the vector $x$. For a matrix $M=(m_{ij})\in\mathbb{R}^{n\times p}$, $M'\in\mathbb{R}^{p\times n}$ denotes its transpose, $M_{k,\cdot}$ its $k$-th row, and $M_{\cdot,\ell}$ its $\ell$-th column, for $k\in[n]$ and $\ell\in[p]$. We define the spectral and Frobenius norms of $M$ as $\|M\|=\sup_{x\neq0}\frac{\|Mx\|_2}{\|x\|_2}$ and $\|M\|_F=(\text{tr}(M'M))^{1/2}$, respectively. The spectral radius $\rho(M)$ is the maximum absolute eigenvalue of $M$. The infinity norm of a matrix $M$ is defined as the maximum absolute row sum, namely, $\|M\|_\infty=\max_{i\in[n]}\sum_{j=1}^p|m_{ij}|$. The 1-norm of $M$ is defined as the maximum absolute column sum, namely, $\|M\|_1=\max_{j\in[p]}\sum_{i=1}^n|m_{ij}|$. Finally, if $n=p$ and $M$ is symmetric, we denote its minimum and maximum eigenvalues by $\lambda_{\min}(M)$ and $\lambda_{\max}(M)$, respectively. For sequences of real numbers $(a_n)$ and $(b_n)$, we write $a_n=O(b_n)$ if $|a_n|\leq C|b_n|$ for some constant $C>0$ and all sufficiently large $n$, and $a_n\asymp b_n$ if $a_n=O(b_n)$ and $b_n=O(a_n)$.

\section{GNAR model and homogeneity fusion}\label{S.GroupIdentificationNetworkRecovery}
We begin with a sufficient condition for stationarity, which provides the setting for the theoretical analysis that follows. We assume this condition throughout the paper. To state it, note that we can equivalently write \eqref{GNAR_model} in the form of a VAR$(1)$ model as
\begin{equation}\label{GNAR_model_VAR_form}
    Y_t=B^*Y_{t-1}+\varepsilon_t, \qquad t\in[T],
\end{equation}
where
\[ Y_t=\begin{pmatrix}
    Y_{1,t} \\ \vdots \\ Y_{d,t}
\end{pmatrix}, \quad \varepsilon_t=\begin{pmatrix}
    \varepsilon_{1,t} \\ \vdots \\ \varepsilon_{d,t}
\end{pmatrix}, \quad B^*=(b_{ij}^*)_{i,j\in[d]}, \quad b_{ij}^*=\begin{cases}
    \phi_{g_i^*g_j^*}^*\frac{a_{ij}^*}{n_i^*}, &\text{if}\,\,i\neq j, \\ 
    \nu_{g_i^*}^*, &\text{if}\,\,i=j.
\end{cases} \]

\begin{prop}\label{prop-stationarity}
    If $\max_{l\in [K]}\left(\max_{k\in[K]}|\phi_{lk}^*|+|\nu_l^*|\right)<1$, then $\rho(B^*)<1$ and the GNAR model \eqref{GNAR_model} is stationary. Furthermore, there is $C^*\in(0, 1)$ such that $\sum_{j=1}^d|b_{ij}^*|\leq C^*$ for any $i\in[d]$.
\end{prop}

The proof of this result is given in Appendix \ref{appendix_stationarity} and proceeds by showing that $\rho(B^*)<1$ as a sufficient condition for the stationarity of the respective VAR$(1)$ model. Similar conditions for stationarity appear in \cite{zhu2017network}, \cite{gudhmundsson2021detecting}, \cite{zhu2023simultaneous}, and \cite{chen2023community}.

\subsection{Regression form and network-grouping parameter of the GNAR model}\label{S.GroupRecovery}
In this section, we express the GNAR model \eqref{GNAR_model} in the standard regression form, as well as in a reduced form that takes into account the homogeneity fusion structure of the model.

First, note that \eqref{GNAR_model_VAR_form} can equivalently be written as
\begin{equation}\label{eqn:regression-form}
    Y=Z\beta^*+\varepsilon,
\end{equation}
where 
\begin{equation}\label{regression-main_quantities1}
    Y=\text{vec}\begin{pmatrix}
    Y'_1 \\ \vdots \\ Y'_T
\end{pmatrix}\in\mathbb{R}^{dT\times1},\quad X=\begin{pmatrix}
    Y'_0 \\ \vdots \\ Y'_{T-1}
\end{pmatrix}\in\mathbb{R}^{T\times d},
\end{equation}
\begin{equation}\label{regression-main_quantities2}
    Z=I_d\otimes X=\begin{pmatrix}
        X & 0_{T\times d} & \dots & 0_{T\times d} \\
        0_{T\times d} & X & \dots & 0_{T\times d} \\
        \vdots & \vdots & \ddots & \vdots \\
        0_{T\times d} & 0_{T\times d} & \dots & X
    \end{pmatrix}
    \in\mathbb{R}^{dT\times d^2}, \quad \varepsilon=\text{vec}\begin{pmatrix}
    \varepsilon'_1 \\ \vdots \\ \varepsilon'_T
\end{pmatrix}\in\mathbb{R}^{dT\times1},
\end{equation}
\begin{equation}\label{regression-main_quantities3}
    \beta^*=(b_{11}^*,\dots,b_{1d}^*,\dots,b_{d1}^*,\dots,b_{dd}^*)'=\mathrm{vec}(B^{*\prime})\in\mathbb{R}^{d^2\times1}.
\end{equation}
In order to utilize the latent group structure of the GNAR model, we define the quantities
\begin{equation}\label{beta_star_nu_star}
    \beta_R^*=\begin{pmatrix}
    \phi_R^* \\ \nu_R^*
\end{pmatrix}\in\mathbb{R}^{(K^2+K)\times1}, \quad \nu_R^*=\left(\nu_1^*,\dots,\nu_K^*\right)'\in\mathbb{R}^{K\times1},
\end{equation}
\begin{equation}\label{phi_star}
    \phi_R^*=\left(\phi_{11}^*, \dots, \phi_{K1}^*, \dots, \phi_{1K}^*, \dots, \phi_{KK}^*\right)'\in\mathbb{R}^{K^2\times1},
\end{equation} 
\begin{equation}\label{matrix-Z_G(B*)}
    Z_{\mathbb{G}^*}=\begin{pmatrix}
    \frac{1}{n_1^*}\sum\limits_{j\in I_{1,11}^*}X_{\cdot, j} & \cdots & \frac{1}{n_1^*}\sum\limits_{j\in I_{1,KK}^*}X_{\cdot, j} & 1_{\{g_1^*=1\}}X_{\cdot,1} & \cdots & 1_{\{g_1^*=K\}}X_{\cdot,1} \\ 
    \vdots & \ddots & \vdots & \vdots & \ddots & \vdots \\ 
    \frac{1}{n_d^*}\sum\limits_{j\in I_{d,11}^*}X_{\cdot, j} & \cdots & \frac{1}{n_d^*}\sum\limits_{j\in I_{d,KK}^*}X_{\cdot, j} & 1_{\{g_d^*=1\}}X_{\cdot,d} & \cdots & 1_{\{g_d^*=K\}}X_{\cdot,d}
\end{pmatrix}\in\mathbb{R}^{dT\times (K^2+K)},
\end{equation}
where the sets $I_{i,kl}^*$ are defined as
\begin{equation}\label{level_sets_I_star}
    I_{i,kl}^*:=\{ j\in[d]:\,g_i^*=k, g_j^*=l, a_{ij}^*=1 \},
\end{equation}
for $i\in[d]$ and $k,l\in[K]$. The use of the index $\mathbb{G}^*$ is clarified below. Then, the GNAR model \eqref{GNAR_model} can be written in the homogeneity fusion form as
\begin{equation}\label{eqn:homogeneity-fusion}
    Y=Z_{\mathbb{G}^*}\beta_R^*+\varepsilon.
\end{equation}
The reduced form \eqref{eqn:homogeneity-fusion} of the regression states that, for $i\in[d]$, 
\[ \begin{pmatrix}
    Y'_1 \\ \vdots \\ Y'_T
\end{pmatrix}_{\cdot, i}=\sum_{k,l=1}^K\frac{1}{n_i^*}\sum_{j\in I_{i,kl}^*}X_{\cdot, j}\phi_{kl}^*+\sum_{k=1}^K1_{\{g_i^*=k\}}X_{\cdot, i}\nu_k^*+\begin{pmatrix}
    \varepsilon'_1 \\ \vdots \\ \varepsilon'_T
\end{pmatrix}_{\cdot, i}. \]

The non-sparsity parameter of the true model is defined as
\begin{equation}\label{sparsity}
    s^*=\sum_{i, j=1}^da_{ij}^*.
\end{equation}
Since $a_{ii}^*=0$ by assumption, $s^*$ counts only the non-zero off-diagonal terms. For $i\in[d]$, set also
\begin{equation}\label{sparsities}
    s_\natural^*=(n_1^*,\dots,n_d^*).
\end{equation}
Some of our results will be stated in terms of these non-sparsity levels per $d$ equations. The analogous results could be formulated for the overall non-sparsity level $s^*$ but the $s_\natural^*$-formulation provides additional insight (see, e.g., Remark \ref{remark-pereqn_vs_overall}). 

In estimation, we will work with a general matrix $B$ or its vectorized form $\beta$ associated with an adjacency matrix $A$, group structure $\mathcal{G}$, and GNAR parameters $\phi_{kl}$ and $\nu_k$, $k, l\in[K]$. We shall refer to the pair 
\begin{equation}\label{network-grouping-parameter}
    \mathbb{G}=(\mathcal{G},\,A)
\end{equation}
as the \textit{network-grouping parameter}, since it provides information about the network and the group structure simultaneously. We write $\mathbb{G}^*=(\mathcal{G}^*, A^*)$ for the true network-grouping parameter. 

For general model parameters $A, \mathcal{G}, \phi_{kl}$ and $\nu_k$, we define 
\begin{equation}\label{model_parameters_non_true}
    \beta_R, \quad \nu_R, \quad \phi_R, \quad Z_{\mathbb{G}}, \quad I_{i,kl}, \quad s \quad\text{and}\quad s_\natural,
\end{equation}
as in \eqref{beta_star_nu_star}, \eqref{phi_star}, \eqref{matrix-Z_G(B*)}, \eqref{level_sets_I_star}, \eqref{sparsity}, and \eqref{sparsities} without the true model symbol $*$.

\subsection{Network-grouping identification matrix}\label{SS.network-grouping}
For a network-grouping parameter $\mathbb{G}$ in \eqref{network-grouping-parameter}, we define the $d^2\times(K^2+K)$ \textit{network-grouping identification matrix} $N_{\mathbb{G}}$ as 
\begin{equation}\label{matrix_N_G}
    N_{\mathbb{G}}=\big( \underbrace{N_{\mathbb{G}}^{\text{off}}}_{d^2\times K^2} \quad \underbrace{N_{\mathbb{G}}^{\text{diag}}}_{d^2\times K}\big), 
\end{equation}
where
\[ \left(N_{\mathbb{G}}^{\text{off}}\right)_{(i-1)d + j, (g_j-1)K + g_i} = \frac{a_{ij}}{n_i} = 
\begin{cases}
\frac{1}{n_i}, & \text{if } a_{ij}=1, \\
0, & \text{otherwise},
\end{cases} \]
for $i,j \in [d]$, and
\[ \left(N_{\mathbb{G}}^{\text{diag}}\right)_{(i-1)d + i, g_i} = 1 \quad \text{for } i \in [d], \]
with all other entries of $N_{\mathbb{G}}^{\text{diag}}$ equal to zero. In general, the matrix $N_{\mathbb{G}}$ is defined as
\begin{equation}\label{matrix-M_G(B)}
    \left(N_{\mathbb{G}}\right)_{m,k}=\begin{cases}
    \frac{1}{n_i}, &\text{if}\,\,k\leq K^2, a_{ij}=1, m=(i-1)d+j, k=(g_j-1)K+g_i, \\ 
    1, &\text{if}\,k>K^2, m=(i-1)d+i, k=K^2+g_i, \\
    0, &\text{otherwise.}
\end{cases}
\end{equation}
We refer to $N_{\mathbb{G}}^{\text{off}}$ and $N_{\mathbb{G}}^{\text{diag}}$ as the off-diagonal and diagonal parts of $N_{\mathbb{G}}$, respectively.
It follows from \eqref{regression-main_quantities2} and \eqref{matrix-M_G(B)} that
\begin{equation}\label{eqn-Z_G=ZM_G}
    Z_{\mathbb{G}}=ZN_{\mathbb{G}} \quad\text{and}\quad \beta=N_{\mathbb{G}}\beta_R.
\end{equation} 
The relation \eqref{eqn-Z_G=ZM_G} will allow deriving results for $Z_{\mathbb{G}}$ from those for $Z$. This will require several auxiliary results about $N_{\mathbb{G}}$ which we state next, deferring their proofs to Appendix \ref{appendix_group_recovery}. 

For groups $k, l\in[K]$, we define
\begin{equation}\label{sets_Ikl_star}
    I_{kl}^*=\{(i,j)\in[d]^2:\,a_{ij}^*=1, g_i^*=k, g_j^*=l\}, \quad s_{kl}^*=|I_{kl}^*|,
\end{equation}
\begin{equation}\label{n_bar_kl_star}
    \bar{n}_{kl}^*=\max\limits_{i\in[d]}\big\{n_i^*:\, (i, j)\in I_{kl}^*\,\,\text{for some}\,\,j\in[d]\big\},
\end{equation}
with the convention that the maximum over an empty set is zero.
We also let $d_k^*$ denote the number of the $d$ nodes in group $k$, namely,
\begin{equation}\label{d_k_star}
    d_k^*=\big|\{i\in[d]:\,g_i^*=k\}\big|,
\end{equation}
as well as
\begin{equation}\label{xi_minus_star_xi_plus_star}
    \xi_{-}^*=\min\left\{ \min\limits_{k, l\in[K]}\sum_{(i,j)\in I_{kl}^*}\frac{1}{n_i^{*2}}, \,\min\limits_{k\in[K]}d_k^* \right\} \quad\text{and}\quad \xi_{+}^*=\max\left\{ \max\limits_{k, l\in[K]}\sum_{(i,j)\in I_{kl}^*}\frac{1}{n_i^{*2}}, \,\max\limits_{k\in[K]}d_k^*\right\}.
\end{equation}
Note that $(i,j)\in I_{kl}^*$ implies $n_i^*\geq 1$, so that all denominators appearing in \eqref{xi_minus_star_xi_plus_star} are strictly positive.
We can similarly define the corresponding quantities $I_{kl}, s_{kl}, \bar{n}_{kl}, d_k, \xi_{-}$ and $\xi_{+}$ for a general network-grouping parameter $\mathbb{G}$.

\begin{remark}\label{remark_sparsity_groups} 
    Note that $\xi_{-}^*=0$ corresponds to $s_{kl}^*=0$ for some $k, l\in[K]$. Our results will allow for this case, but the resulting bounds will be informative only when $\xi_{-}^*>0$. 
\end{remark}

\begin{prop}\label{prop-lamba_min_G(B)}
    The network-grouping identification matrix $N_{\mathbb{G}}$ has the property that $N'_{\mathbb{G}}N_{\mathbb{G}}$ is diagonal. Moreover,
    \begin{equation}\label{prop-M'_GM_G-ineqs}
        \lambda_{\min}\left(N'_{\mathbb{G}}N_{\mathbb{G}}\right)=\xi_{-} \quad\text{and}\quad \|N_{\mathbb{G}}\|^2=\lambda_{\max}\left(N'_{\mathbb{G}}N_{\mathbb{G}}\right)=\xi_{+}.
    \end{equation}
\end{prop}

In trying to recover the true group and network structure, it is crucial to handle the difference $N_{\mathbb{G}}-N_{\mathbb{G}^*}$. This is done in the following result. Set
\begin{equation}\label{rho_1}
    \rho_e(A, A^*) = \sum_{i,j=1}^d1_{\{a_{ij}\neq a_{ij}^*\}}, \,\,
    \rho_g(\mathcal{G}, \mathcal{G}^*)= \sum_{i=1}^d1_{\{g_i\neq g_i^*\}}, \,\,
    \rho_{e,g}(\mathbb{G}, \mathbb{G}^*) = \sum_{i,j=1}^d1_{\{a_{ij}=a_{ij}^*=1\}}1_{\{(g_i, g_j)\neq(g_i^*, g_j^*)\}}.
\end{equation}

\begin{prop}\label{prop-difference-of-Ms}
     Consider the matrices $N_{\mathbb{G}}$ and $N_{\mathbb{G}^*}$ defined by \eqref{matrix-M_G(B)} for two network-grouping parameters $\mathbb{G}$ and $\mathbb{G}^*$. 
    Then,
    \begin{equation}\label{ineq_NG_minus_NGstar}
        \|N_{\mathbb{G}}-N_{\mathbb{G}^*}\|^2\leq4(\rho_e(A, A^*)+\rho_g(\mathcal{G}, \mathcal{G}^*)+\rho_{e,g}(\mathbb{G}, \mathbb{G}^*)).
    \end{equation}
\end{prop}

\begin{remark}\label{remark_new_distance}
    The terms in \eqref{rho_1} together with the inequality \eqref{ineq_NG_minus_NGstar} motivate us to define the dissimilarity measure $\rho(\mathbb{G}, \mathbb{G}^*)$ in Section \ref{subsection.networkgroupingsensitivity}. After examining the proof of Proposition \ref{prop-difference-of-Ms}, we note that we can in fact obtain the tighter upper bound
    \[ \|N_{\mathbb{G}}-N_{\mathbb{G}^*}\|^2\leq4(\rho'_e(A, A^*)+\rho_g(\mathcal{G}, \mathcal{G}^*)+\rho'_{e,g}(\mathbb{G}, \mathbb{G}^*)), \]
    where 
    \begin{equation}\label{rho'_e}
        \rho'_e(A, A^*) = \sum_{i,j=1}^d\left(\frac{1}{n_i^2}+\frac{1}{n_i^{*2}}\right)1_{\{a_{ij}\neq a_{ij}^*\}}, \,\, \rho'_{e,g}(\mathbb{G}, \mathbb{G}^*)=\sum_{i,j=1}^d\left(\frac{1}{n_i^2}+\frac{1}{n_i^{*2}}\right)1_{\{a_{ij}=a_{ij}^*=1\}}1_{\{(g_i, g_j)\neq(g_i^*, g_j^*)\}},
    \end{equation}
    and define the analogous dissimilarity measure $\rho'(\mathbb{G}, \mathbb{G}^*)$. Note that \eqref{rho'_e} involves $n_i$ and $n_i^*$, in contrast to \eqref{rho_1}. We find it challenging to handle the combinatorics surrounding them in our theoretical developments and thus work with $\rho(\mathbb{G}, \mathbb{G}^*)$ instead of $\rho'(\mathbb{G}, \mathbb{G}^*)$.
\end{remark}

\begin{remark}\label{remark_normdiff_vs_norm}
    Note that the quantity $\|N_{\mathbb{G}}-N_{\mathbb{G}^*}\|^2$ or its bound \eqref{ineq_NG_minus_NGstar} in Proposition \ref{prop-difference-of-Ms} quantifies the dissimilarity between $\mathbb{G}$ and $\mathbb{G}^*$, and differs fundamentally from the quantities $\|N_{\mathbb{G}}\|^2$ or $\|N_{\mathbb{G}^*}\|^2$ in Proposition \ref{prop-lamba_min_G(B)}. In fact, focusing on $\rho_g(\mathcal{G}, \mathcal{G}^*)$, and as $\mathcal{G}$ starts to differ from $\mathcal{G}^*$, note that this term can be as small as $O(1)$ as $d\to\infty$, whereas, e.g., $\|N_{\mathbb{G}^*}\|^2$ is at least $\max_{k\in[K]}d_k^*$ and hence of the larger order $O(d)$, if the group sizes are balanced (i.e., $d_k$'s are comparable to $d$). For this reason, some of our theoretical developments will use $\|N_{\mathbb{G}}-N_{\mathbb{G}^*}\|^2$ over $\|N_{\mathbb{G}^*}\|^2$.
\end{remark}

\subsection{Residual representations for the GNAR model}
Two aspects of the regression equation \eqref{eqn:regression-form} (or \eqref{eqn:homogeneity-fusion}) make its analysis more challenging: the stochastic nature of the regressors $Z$ and their dependence on the residuals $\varepsilon$. To tackle these challenges, we shall exploit here the autoregressive nature of the GNAR model and express $Z$ as a linear model-dependent matrix transformation of $\varepsilon$. The matrix transformation, as well as other matrix transformations related to the reduced form \eqref{eqn:homogeneity-fusion}, will play a key role. Several bounds on their norms are also derived in this section.

Observe first that there are two ways of collecting the vector residuals, namely,
\begin{equation}\label{residuals_starting_from_1}
    \varepsilon=\text{vec}\begin{pmatrix}
    \varepsilon'_1 \\ \vdots \\ \varepsilon'_T
\end{pmatrix}=\begin{pmatrix}
    \varepsilon_{1,1} \\ \vdots \\ \varepsilon_{1,T} \\ \vdots \\ \varepsilon_{d,1} \\ \vdots \\ \varepsilon_{d,T}
\end{pmatrix} \quad\text{and}\quad \bar{\varepsilon}=\begin{pmatrix}
    \varepsilon_1 \\ \vdots \\ \varepsilon_T 
\end{pmatrix}=\begin{pmatrix}
    \varepsilon_{1,1} \\ \vdots \\ \varepsilon_{d,1} \\ \vdots \\ \varepsilon_{1,T} \\ \vdots \\ \varepsilon_{d,T}
\end{pmatrix}.
\end{equation}
The regression equations \eqref{eqn:regression-form} and \eqref{eqn:homogeneity-fusion} are written using the former expression. However, the latter one is more useful in linking the vector of observations to the vector of residuals via a matrix with block structure. For subsequent reference, note that these two residual vectors can be linearly connected via a permutation matrix $P$ through the relationship $\bar{\varepsilon}=P\varepsilon$, where $P$ is the $dT\times dT$ matrix defined by
\[ P=\begin{pmatrix}
    1 & 0 & \cdots & 0 & \cdots & 0 & 0 & \cdots & 0 \\ 
    \vdots & \vdots & \ddots & \vdots & \ddots & \vdots & \vdots & \ddots & \vdots \\ 
    0 & 0 & \cdots & 0 & \cdots & 1 & 0 & \cdots & 0 \\
    0 & 1 & \cdots & 0 & \cdots & 0 & 0 & \cdots & 0 \\ 
    \vdots & \vdots & \ddots & \vdots & \ddots & \vdots & \vdots & \ddots & \vdots \\ 
    0 & 0 & \cdots & 0 & \cdots & 0 & 1 & \cdots & 0 \\
    \vdots & \vdots & \ddots & \vdots & \ddots & \vdots & \vdots & \ddots & \vdots \\
    0 & 0 & \cdots & 1 & \cdots & 0 & 0 & \cdots & 0 \\ 
    \vdots & \vdots & \ddots & \vdots & \ddots & \vdots & \vdots & \ddots & \vdots \\ 
    0 & 0 & \cdots & 0 & \cdots & 0 & 0 & \cdots & 1 \\
\end{pmatrix} \]
or, in compact form, $P_{(t-1)d+i, (i-1)T+t}=1$, $i\in[d], t\in[T]$, and 0 everywhere else. That is, $P$ consists of $T\times d$ blocks (with $d$ block rows and $T$ block columns), each consisting of 0 entries with the exception of a single entry 1. The expression of $P$ above depicts 6 such blocks (for 3 block rows and 2 block columns).

For simplicity, we first write the residual representation under the initialization $Y_{-1}=0$. The corresponding representation under the stationary initialization used in our theoretical analysis is discussed in Remark~\ref{remark_stationary_initialization} below.
Since $Y_t=B^*Y_{t-1}+\varepsilon_t$, we can express the stacked vector of lagged values as
\begin{equation}\label{Y_and_epsilon}
    \begin{pmatrix}
    Y_0 \\ Y_1 \\ Y_2 \\ \vdots \\ Y_{T-1}
\end{pmatrix}=\begin{pmatrix}
    I_d & 0 & 0 & \cdots & 0 \\ 
    B^* & I_d & 0 & \cdots & 0 \\ 
    B^{*2} & B^* & I_d & \cdots & 0 \\ 
    \vdots & \vdots & \vdots & \ddots & \vdots & \\
    B^{*T-1} & B^{*T-2} & B^{*T-3} & \cdots & I_d
\end{pmatrix}\begin{pmatrix}
    \varepsilon_0 \\ \varepsilon_1 \\ \varepsilon_2 \\ \vdots \\ \varepsilon_{T-1}
\end{pmatrix}.
\end{equation}

\begin{remark}\label{remark_stationary_initialization}
    The initialization $Y_{-1}=0$ in \eqref{Y_and_epsilon} is used only to simplify the notation in the residual representation. The concentration arguments below involving the stationary covariance matrix $\Gamma_0$ and the spectral density $f_Y$ are understood under the stationary version of the model. Specifically, under the stability condition of Proposition~\ref{prop-stationarity}, we may take $Y_0\sim\mathcal{N}(0,\Gamma_0)$, with $\Gamma_0=\mathbb{E}[Y_tY'_t]$, where $Y_0$ is independent of $\{\varepsilon_t: t\geq1\}$. In this case, the representation \eqref{Y_and_epsilon} remains valid after replacing the first block $\varepsilon_0$ on its right-hand side by $Y_0$. The same replacement applies to the subsequent residual representations.
    The Hanson--Wright arguments in our proofs can then be applied by introducing
    \[ \widetilde{\eta}=\begin{pmatrix}
    Y_0\\ \varepsilon_1\\ \vdots\\ \varepsilon_T
    \end{pmatrix}\sim\mathcal{N}(0,\Omega_0),\qquad\Omega_0=\operatorname{diag}\left(\Gamma_0,\sigma^2I_{dT}\right), \]
    and writing $\widetilde{\eta}=\Omega_0^{1/2}g$, where $g\sim\mathcal{N}(0,I_{d(T+1)})$. Taking $\kappa_0=\|\Omega_0\|=\lambda_{\max}(\Gamma_0)\vee\sigma^2$, we have $\|\Omega_0^{1/2}A\Omega_0^{1/2}\|_F\leq\kappa_0\|A\|_F$ and $\|\Omega_0^{1/2}A\Omega_0^{1/2}\|\leq\kappa_0\|A\|$ for every conformable matrix $A$. Consequently, passing from zero initialization to stationary initialization only replaces the factors $\sigma^4$ and $\sigma^2$ in the relevant Hanson--Wright denominators by $\kappa_0^2$ and $\kappa_0$, respectively, and the achieved rates of our theoretical results do not change. We retain the simpler zero-initialization notation in the algebra below.
\end{remark}

Analogously to \eqref{residuals_starting_from_1}, we define the lagged vectors of residuals:
\begin{equation}\label{residuals_starting_from_0}
    \varepsilon_{\bullet}=\text{vec}\begin{pmatrix}
    \varepsilon'_0 \\ \vdots \\ \varepsilon'_{T-1}
\end{pmatrix}=\begin{pmatrix}
    \varepsilon_{1,0} \\ \vdots \\ \varepsilon_{1,T-1} \\ \vdots \\ \varepsilon_{d,0} \\ \vdots \\ \varepsilon_{d,T-1}
\end{pmatrix} \quad\text{and}\quad \bar{\varepsilon}_{\bullet}=\begin{pmatrix}
    \varepsilon_0 \\ \vdots \\ \varepsilon_{T-1} 
\end{pmatrix}=\begin{pmatrix}
    \varepsilon_{1,0} \\ \vdots \\ \varepsilon_{d,0} \\ \vdots \\ \varepsilon_{1,T-1} \\ \vdots \\ \varepsilon_{d,T-1}
\end{pmatrix}.
\end{equation}
The analogous relation $\bar{\varepsilon}_{\bullet}=P\varepsilon_{\bullet}$ continues to hold.
If $X=(Y_0, Y_1, \dots, Y_{T-1})'$ is the $T\times d$ matrix of lagged values defined in \eqref{regression-main_quantities1}, then \eqref{Y_and_epsilon} yields 
\begin{equation}\label{Y_and_epsilon_j}
    X_{\cdot, i}:=\begin{pmatrix}
    Y_{i,0} \\ Y_{i,1} \\ Y_{i,2} \\ \vdots \\ Y_{i,T-1}
\end{pmatrix}=\begin{pmatrix}
    I_{i,\cdot} & 0_{i,\cdot} & 0_{i,\cdot} & \cdots & 0_{i,\cdot} \\ 
    B_{i,\cdot}^* & I_{i,\cdot} & 0_{i,\cdot} & \cdots & 0_{i,\cdot} \\ 
    (B^{*2})_{i,\cdot} & B_{i,\cdot}^* & I_{i,\cdot} & \cdots & 0_{i,\cdot} \\ 
    \vdots & \vdots & \vdots & \ddots & \vdots \\
    (B^{*T-1})_{i,\cdot} & (B^{*T-2})_{i,\cdot} & (B^{*T-3})_{i,\cdot} & \cdots & I_{i,\cdot}
\end{pmatrix}\begin{pmatrix}
    \varepsilon_0 \\ \varepsilon_1 \\ \varepsilon_2 \\ \vdots \\ \varepsilon_{T-1}
\end{pmatrix}=:\bar{\Psi}_i\bar{\varepsilon}_{\bullet}=:\Psi_i\varepsilon_{\bullet},
\end{equation}
where $\Psi_i:=\bar{\Psi}_iP$ is a $T\times dT$ matrix, for $i\in[d]$. Thus, we can express $X$ as
\[ X=(\Psi_1\varepsilon_{\bullet}, \Psi_2\varepsilon_{\bullet},\dots,\Psi_d\varepsilon_{\bullet})\in\mathbb{R}^{T\times d}. \]
By using \eqref{Y_and_epsilon_j}, the matrix $Z_{\mathbb{G}^*}\in\mathbb{R}^{dT\times(K^2+K)}$ in \eqref{matrix-Z_G(B*)} can be expressed as
\[ Z_{\mathbb{G}^*}=\begin{pmatrix}
    \frac{1}{n_1^*}\sum\limits_{j\in I_{1,11}^*}\Psi_j\varepsilon_{\bullet} & \cdots & \frac{1}{n_1^*}\sum\limits_{j\in I_{1,KK}^*}\Psi_j\varepsilon_{\bullet} & 1_{\{g_1^*=1\}}\Psi_1\varepsilon_{\bullet} & \cdots & 1_{\{g_1^*=K\}}\Psi_1\varepsilon_{\bullet} \\ 
    \vdots & \ddots & \vdots & \vdots & \ddots & \vdots \\ 
    \frac{1}{n_d^*}\sum\limits_{j\in I_{d,11}^*}\Psi_j\varepsilon_{\bullet} & \cdots & \frac{1}{n_d^*}\sum\limits_{j\in I_{d,KK}^*}\Psi_j\varepsilon_{\bullet} & 1_{\{g_d^*=1\}}\Psi_d\varepsilon_{\bullet} & \cdots & 1_{\{g_d^*=K\}}\Psi_d\varepsilon_{\bullet}
\end{pmatrix}, \]
where the level sets $I_{i,kl}^*$ are defined in \eqref{level_sets_I_star}.
Recalling the definition of $\beta_R^*$ from Section \ref{S.GroupRecovery}, we get
\begin{equation}\label{matrix-ZGB*}
    Z_{\mathbb{G}^*}\beta_R^*=\begin{pmatrix}
    \frac{\phi_{11}^*}{n_1^*}\sum\limits_{j\in I_{1,11}^*}\Psi_j+\dots+\frac{\phi_{KK}^*}{n_1^*}\sum\limits_{j\in I_{1,KK}^*}\Psi_j+\nu_1^*1_{\{g_1^*=1\}}\Psi_1+\dots+\nu_K^*1_{\{g_1^*=K\}}\Psi_1 \\ 
    \vdots \\
    \frac{\phi_{11}^*}{n_d^*}\sum\limits_{j\in I_{d,11}^*}\Psi_j+\dots+\frac{\phi_{KK}^*}{n_d^*}\sum\limits_{j\in I_{d,KK}^*}\Psi_j+\nu_1^*1_{\{g_d^*=1\}}\Psi_d+\dots+\nu_K^*1_{\{g_d^*=K\}}\Psi_d
\end{pmatrix}\varepsilon_{\bullet}. 
\end{equation}
Similarly, for a network-grouping $\mathbb{G}$, and using \eqref{model_parameters_non_true}, we can write
\begin{equation}\label{matrix-ZMbarB}
    Z_{\mathbb{G}}\beta_R^*=\begin{pmatrix}
    \frac{\phi_{11}^*}{n_1}\sum\limits_{j\in I_{1,11}}\Psi_j+\dots+\frac{\phi_{KK}^*}{n_1}\sum\limits_{j\in I_{1,KK}}\Psi_j+\nu_1^*1_{\{g_1=1\}}\Psi_1+\dots+\nu_K^*1_{\{g_1=K\}}\Psi_1 \\ 
    \vdots \\
    \frac{\phi_{11}^*}{n_d}\sum\limits_{j\in I_{d,11}}\Psi_j+\dots+\frac{\phi_{KK}^*}{n_d}\sum\limits_{j\in I_{d,KK}}\Psi_j+\nu_1^*1_{\{g_d=1\}}\Psi_d+\dots+\nu_K^*1_{\{g_d=K\}}\Psi_d
\end{pmatrix}\varepsilon_{\bullet}.
\end{equation}
Combining the above, we can write
\begin{equation}\label{epsilon_quadratic_form1}
    \varepsilon'\left( Z_{\mathbb{G}^*}-Z_{\mathbb{G}} \right)\beta_R^*=\varepsilon'\Psi_{\mathbb{G}}\varepsilon_{\bullet},
\end{equation}
where
\begin{equation}\label{matrix-Psi_G}
    \Psi_{\mathbb{G}}:=\begin{pmatrix}
    \left(\frac{\phi_{11}^*}{n_1^*}\sum\limits_{j\in I_{1,11}^*}\Psi_j-\frac{\phi_{11}^*}{n_1}\sum\limits_{j\in I_{1,11}}\Psi_j\right)+\dots+\nu_K^*\left(1_{\{g_1^*=K\}}-1_{\{g_1=K\}}\right)\Psi_1 \\ 
    \vdots \\
    \left(\frac{\phi_{11}^*}{n_d^*}\sum\limits_{j\in I_{d,11}^*}\Psi_j-\frac{\phi_{11}^*}{n_d}\sum\limits_{j\in I_{d,11}}\Psi_j\right)+\dots+\nu_K^*\left(1_{\{g_d^*=K\}}-1_{\{g_d=K\}}\right)\Psi_d
\end{pmatrix}. 
\end{equation}
Similarly, 
\begin{equation}\label{epsilon_quadratic_form2}
    \varepsilon'Z_{\mathbb{G}}=\left( \varepsilon'\widetilde{\Psi}_{\mathbb{G},11}\varepsilon_{\bullet}, \cdots, \varepsilon'\widetilde{\Psi}_{\mathbb{G},KK}\varepsilon_{\bullet}, \varepsilon'\widetilde{\Psi}_{\mathbb{G},1}\varepsilon_{\bullet}, \cdots, \varepsilon'\widetilde{\Psi}_{\mathbb{G},K}\varepsilon_{\bullet} \right),
\end{equation}
where 
\[ \widetilde{\Psi}_{\mathbb{G},kl}:=\begin{pmatrix}
    \frac{1}{n_1}\sum\limits_{j\in I_{1,kl}}\Psi_j \\ \vdots \\ \frac{1}{n_d}\sum\limits_{j\in I_{d,kl}}\Psi_j
\end{pmatrix} \quad\text{and}\quad \widetilde{\Psi}_{\mathbb{G},k}:=\begin{pmatrix}
    1_{\{g_1=k\}}\Psi_1 \\ \vdots \\ 1_{\{g_d=k\}}\Psi_d
\end{pmatrix}, \qquad k, l\in[K]. \]
The following result provides bounds on the spectral and Frobenius norms of the matrices $\Psi_{\mathbb{G}}, \widetilde{\Psi}_{\mathbb{G},kl}$, and $\widetilde{\Psi}_{\mathbb{G},k}$ that will be used in the proof of Theorem \ref{thm-misspecification-probability} below to work with the terms \eqref{epsilon_quadratic_form1} and \eqref{epsilon_quadratic_form2}. 

Define the quantities
    \begin{equation}\label{phi_max_nu_max}
        \phi_{\max}^*=\max\limits_{k,l\in[K]}|\phi_{kl}^*|, \quad \nu_{\max}^*=\max\limits_{k\in[K]}|\nu_{k}^*|, \quad n_{\max}^*=\max\limits_{i\in[d]}n_i^*,
    \end{equation}
    and recall the existence of $C^*\in(0, 1)$ from Proposition \ref{prop-stationarity}.

\begin{prop}\label{prop-Frobenius_Spectral_norm_bounds}
    Suppose $n_i\leq n_i^*$, for every $i\in[d]$. We have:
    \begin{equation}\label{lemma_FrobSpec_ineq_Psi_i}
        \|\Psi_i\|_F\leq\sqrt{\frac{T}{1-C^{*2}}} \quad\text{and}\quad\|\Psi_i\|\leq\frac{1}{1-C^*},
    \end{equation}
    \begin{equation}\label{lemma_FrobSpec_ineq_Psi_G_Frob}
        \|\Psi_{\mathbb{G}}\|_F\leq\sqrt{\frac{dT}{1-C^{*2}}}K\left(3K\phi_{\max}^*+2\nu_{\max}^*\right),
    \end{equation}
    \begin{equation}\label{lemma_FrobSpec_ineq_Psi_G_spectral_Frob}
        \frac{\|\Psi_{\mathbb{G}}\|_F}{\sqrt{T}},\,\|\Psi_{\mathbb{G}}\|\leq\frac{\sqrt{d}}{1-C^*}K\left(3K\phi_{\max}^*+2\nu_{\max}^*\right),
    \end{equation}
    \begin{equation}\label{lemma_FrobSpec_ineq_Psi_tilda_kl}
        \|\widetilde{\Psi}_{\mathbb{G},kl}\|_F\leq\sqrt{\frac{dT}{1-C^{*2}}} \quad\text{and}\quad\frac{\|\widetilde{\Psi}_{\mathbb{G},kl}\|_F}{\sqrt{T}},\, \|\widetilde{\Psi}_{\mathbb{G},kl}\|\leq\frac{\sqrt{d}}{1-C^*},
    \end{equation}
    \begin{equation}\label{lemma_FrobSpec_ineq_Psi_tilda_k}
        \|\widetilde{\Psi}_{\mathbb{G},k}\|_F\leq\sqrt{\frac{dT}{1-C^{*2}}} \quad\text{and}\quad\frac{\|\widetilde{\Psi}_{\mathbb{G},k}\|_F}{\sqrt{T}},\, \|\widetilde{\Psi}_{\mathbb{G},k}\|\leq\frac{\sqrt{d}}{1-C^*},
    \end{equation}
    for $i\in[d]$ and $k, l\in[K]$.
\end{prop} 

The proof of Proposition \ref{prop-Frobenius_Spectral_norm_bounds} can be found in Appendix \ref{appendix_proofs}. The assumption of the proposition is also stated as Assumption \ref{assumption_sparsities}\textit{(i)} in Section \ref{Subsection.HomFusionAssumptions}.

\vspace{0.2cm}
Note again that $\varepsilon$ collects the errors $\varepsilon_t$ at times $t=1,\dots,T$, whereas $\varepsilon_{\bullet}$ at times $t=0,\dots,T-1$. It will be useful to have another vector $\widetilde{\varepsilon}$ which includes all the times $t=0,\dots,T$, defined as
\begin{equation}\label{vector_epsilon_tilde}
    \widetilde{\varepsilon}=\text{vec}\begin{pmatrix}
    \varepsilon'_0 \\ \varepsilon'_1 \\ \vdots \\ \varepsilon'_T
\end{pmatrix}.
\end{equation}
We then have 
\begin{equation}\label{epsilons_relations}
    \varepsilon=P_{+}\widetilde{\varepsilon}, \quad \varepsilon_{\bullet}=P_{-}\widetilde{\varepsilon},
\end{equation}
where $P_{+}=I_d\otimes S_{+}\in\mathbb{R}^{dT\times d(T+1)}$, $P_{-}=I_d\otimes S_{-}\in\mathbb{R}^{dT\times d(T+1)}$, $S_{+}, S_{-}\in\mathbb{R}^{T\times(T+1)}$ such that $(S_{+})_{t, t+1}=1$ and $(S_{-})_{t, t}=1$ for $t\in[T]$, and 0 for other entries, that is,
\begin{equation}\label{matrices_Splus_Sminus}
    S_{+}=\begin{pmatrix}
    0 & 1 & 0 & \cdots & 0 \\ 
    0 & 0 & 1 & \cdots & 0 \\ 
    \vdots & \vdots & \vdots & \ddots & \vdots \\
    0 & 0 & 0 & \cdots & 1
\end{pmatrix}, \quad S_{-}=\begin{pmatrix}
    1 & 0 & \cdots & 0 & 0 \\
    0 & 1 & \cdots & 0 & 0 \\
    \vdots & \vdots & \ddots & \vdots & \vdots \\
    0 & 0 & \cdots & 1 & 0
\end{pmatrix}.
\end{equation}
For reference below, observe that 
\begin{equation}\label{norms_of_P_matrices}
    \|P_{+}\|=1, \quad\|P_{-}\|=1,
\end{equation}
since $S_{+}S'_{+}=S_{-}S'_{-}=I_T$ and thus $P_{+}P'_{+}=P_{-}P'_{-}=I_d\otimes(S_{+}S'_{+})=I_d\otimes I_T=I_{dT}$.

\begin{remark}
    As noted above, the terms \eqref{epsilon_quadratic_form1} and \eqref{epsilon_quadratic_form2} arise in the proof of Theorem \ref{thm-misspecification-probability}. Proposition \ref{prop-Frobenius_Spectral_norm_bounds} will allow deriving their concentration bounds. Another possibility would be to write $\varepsilon'(Z_{\mathbb{G}^*}-Z_{\mathbb{G}})=\varepsilon'Z(N_{\mathbb{G}^*}-N_{\mathbb{G}})$ for \eqref{epsilon_quadratic_form1} and $\varepsilon'Z_{\mathbb{G}}=\varepsilon'ZN_{\mathbb{G}}$ for \eqref{epsilon_quadratic_form2}, and use concentration bounds for $\varepsilon'Z$ in conjunction with the bounds on $\|N_{\mathbb{G}^*}-N_{\mathbb{G}}\|$ and $\|N_{\mathbb{G}}\|$ from Propositions \ref{prop-lamba_min_G(B)} and \ref{prop-difference-of-Ms}. Our calculations omitted here suggest that the latter approach yields larger bounds, mainly because deriving a concentration bound for $\|\varepsilon'Z\|_2$ introduces a prefactor of $d^2$ compared to the low-dimensional prefactor $K^2+K$ our current approach yields for $\|\varepsilon'Z_{\mathbb{G}}\|_2$. Note, however, that while $\|N_{\mathbb{G}^*}-N_{\mathbb{G}}\|$ is bounded by the ``difference'' between $\mathbb{G}$ and $\mathbb{G}^*$ (to be formalized in Section \ref{subsection.networkgroupingsensitivity}), the bounds on the norms of $\Psi_{\mathbb{G}}$ for \eqref{epsilon_quadratic_form1} in Proposition \ref{prop-Frobenius_Spectral_norm_bounds} involve only true model parameters.
\end{remark}

\section{Theory of homogeneity fusion estimation}\label{Section.Theory}
In this section, we establish theoretical guarantees for homogeneity fusion estimation for the GNAR model, beginning with the assumptions required for our analysis. We then present the optimization problem whose solution constitutes an estimator of the underlying network, grouping, and model parameters, and introduce the network-grouping sensitivity coefficient, a quantity that assesses the intrinsic difficulty of simultaneous network and grouping recovery. Finally, we state the two main results of this paper, providing non-asymptotic bounds on the misspecification probability and the estimation and prediction errors of the aforementioned estimator.

\subsection{Homogeneity fusion estimator and assumptions}\label{Subsection.HomFusionAssumptions}
We begin by introducing some assumptions that we will utilize in the subsequent analysis. For the
non-sparsity parameters $s$ and $s_\natural$, we shall make one of the following assumptions.

\begin{assumption}\label{assumption_sparsities}
    (i) Assume that $n_i\leq n_i^*$, $i\in[d]$. (ii) Assume that $s\leq s^*$.
\end{assumption}
Assumption \ref{assumption_sparsities}\textit{(i)} will be used in the theoretical developments of this paper. More generally, one could assume $n_i\leq Cn_i^*$, $i\in[d]$, for some constant $C>0$; we take $C=1$ for simplicity. In numerical experiments, some considered settings will satisfy Assumption \ref{assumption_sparsities}\textit{(ii)}, but not \ref{assumption_sparsities}\textit{(i)}, or neither assumption. 

\begin{assumption}\label{assumption_groups}
    Assume $K=K^*$.
\end{assumption}

\begin{assumption}\label{assumption_xis}
    Assume that $\xi_-^*>0$ and that there exist absolute constants $0<L_-\leq1\leq L_+$ such that $L_-\xi_-^*\leq\xi_-\leq\xi_+\leq L_+\xi_+^*$.
\end{assumption}

\begin{assumption}\label{assumption_network_identifiability}
    For $i, j$, $a_{ij}^*=1$ implies $\phi_{g_i^*g_j^*}^*\neq0$.
\end{assumption}
Assumption \ref{assumption_network_identifiability} ensures that the network $A^*$ is identifiable from the coefficient matrix $B^*$. It rules out edges whose associated coefficient is exactly zero, so that $a_{ij}^*=1_{\{b_{ij}^*\neq0\}}$, for $i\neq j$.

\begin{assumption}\label{assumption_group_identifiability}
    There exists $\gamma_\nu>0$ such that $\min_{k\neq l}|\nu_k^*-\nu_l^*|\geq\gamma_\nu$.
\end{assumption}
A similar assumption is stated as Condition 2(b) in \citet{zhu2023simultaneous}. It would be possible to not impose Assumption~\ref{assumption_group_identifiability} in this work, but at the cost of additional technical arguments.

\medskip
In order to estimate the true network $A^*$, the group membership vector $\mathcal{G}^*$, and the parameters $\phi_R^*$ and $\nu_R^*$, we propose to consider the following optimization problem:
\begin{align}\label{fusion_estimator_regression}
    \argmin_{\substack{A\in\{0, 1\}^{d\times d}, \mathcal{G}\in[K]^d \\ \phi_R\in\mathbb{R}^{K^2}, \nu_R\in\mathbb{R}^K}} \sum_{t=1}^T&\sum_{i=1}^d \left( Y_{i,t}-\sum_{j=1}^d\phi_{g_ig_j}\frac{a_{ij}}{n_i}Y_{j,t-1}-\nu_{g_i} Y_{i,t-1} \right)^2.   
\end{align}
As with $a_{ii}^*$, we assume above that $a_{ii}=0$, $i\in[d]$. For theoretical developments, we shall restrict the set of candidate solutions in \eqref{fusion_estimator_regression} to
\begin{equation}\label{Theta_set}
    \Theta(K^*,s_\natural^*):=\left\{(A,\mathcal{G},\phi_R,\nu_R):\,n_i\leq n_i^*,\ i\in[d],\ K=K^*,\ L_-\xi_-^*\leq\xi_-\leq\xi_+\leq L_+\xi_+^*\right\}.
\end{equation}
By Assumption~\ref{assumption_xis}, the true parameter belongs to $\Theta(K^*,s_\natural^*)$. We shall sometimes write $(A, \mathcal{G}, \phi_R, \nu_R)\in\Theta(K^*, s_\natural^*)$ as $B\in\Theta(K^*, s_\natural^*)$ or $\beta\in\Theta(K^*, s_\natural^*)$, or even $\mathbb{G}\in\Theta(K^*, s_\natural^*)$, since the conditions in \eqref{Theta_set} concern $(\mathcal{G}, A)=\mathbb{G}$ only. With this notation and that of \eqref{eqn:regression-form} and \eqref{eqn:homogeneity-fusion}, the problem \eqref{fusion_estimator_regression} becomes 
\begin{equation}\label{fusion_estimator_regression_eqivalent}
    \argmin_{\beta\in\Theta(K^*, s_\natural^*)}\|Y-Z\beta\|_2^2=\|Y-Z_{\mathbb{G}}\beta_R\|_2^2.
\end{equation}

We refer to a solution of \eqref{fusion_estimator_regression_eqivalent} as the \textit{homogeneity fusion estimator} $\widehat{\beta}_{\text{hf}}$ and denote its components by $\widehat{A}_{\text{hf}}, \widehat{\mathcal{G}}_{\text{hf}}, \widehat{\phi}_{R, \text{hf}}, \widehat{\nu}_{R, \text{hf}}$, as well as write $\widehat{\mathbb{G}}_{\text{hf}}=(\widehat{\mathcal{G}}_{\text{hf}}, \widehat{A}_{\text{hf}})$. Note that, in principle, the fusion optimization problem does not have a unique solution, as, for instance, permutations of the labels can yield different solutions.

Throughout Section~\ref{Section.Theory}, we also impose the sample-size condition
\begin{equation}\label{sample-size-condition}
    T\geq\ell\frac{\mathcal M^2(f_Y)}{m^2(f_Y)}d,
\end{equation}
for an absolute constant $\ell>0$, where the quantities $\mathcal M(f_Y)$ and $m(f_Y)$ are defined in \eqref{M_cal}.

\subsection{Network-grouping sensitivity coefficient}\label{subsection.networkgroupingsensitivity}
For two network-grouping parameters $\mathbb{G}$ and $\mathbb{G}^*$, we wish to define a dissimilarity measure that captures the number of nodes in different groups as well as the number of different edges present. In view of Proposition \ref{prop-difference-of-Ms}, we define
\begin{align}\label{distance_rho}
    \rho(\mathbb{G}, \mathbb{G}^*) &= \rho_e(A, A^*)+\min\limits_{\pi\in\Pi_K}\left(\rho_g(\pi(\mathcal{G}), \mathcal{G}^*)+\rho_{e,g}(\pi(\mathbb{G}), \mathbb{G}^*)\right) \nonumber \\[5pt] &=
    \sum_{i,j=1}^d1_{\{a_{ij}\neq a_{ij}^*\}}+\min\limits_{\pi\in\Pi_K}\left(\sum_{i=1}^d1_{\{\pi(g_i)\neq g_i^*\}}+\sum_{i,j=1}^d1_{\{a_{ij}=a_{ij}^*=1\}}1_{\{(\pi(g_i), \pi(g_j))\neq(g_i^*, g_j^*)\}}\right),
\end{align}
where $\Pi_K$ is the set of all permutations of the set $[K]$ and $\pi(\mathbb{G})$ is to be interpreted as $(\pi(\mathcal{G}), A)$. 

Following \cite{wang2024supervised}, we introduce the \textit{network-grouping sensitivity coefficient}, defined as
\begin{equation}\label{grouping_sensitivity}
    \alpha_{\min}=\inf\limits_{\substack{\beta\in\Theta(K^*,\, s_\natural^*)\\\mathbb{G}\nsim\mathbb{G}^*}}\frac{\|Z(\beta-\beta^*)\|_2^2}{T \rho(\mathbb{G}, \mathbb{G}^*)},
\end{equation}
where $\mathbb{G}\nsim\mathbb{G}^*$ indicates that there is no permutation $\pi\in\Pi_K$ for which $\pi(\mathbb{G})=\mathbb{G}^*$, and $\Theta(K^*, s_\natural^*)$ appears in \eqref{Theta_set}. The quantity $\alpha_{\min}$ expresses the minimal increase of the mean squared error incurred from a misspecification of $\mathbb{G}^*$. Smaller values of $\alpha_{\min}$ make the task of simultaneous group and network recovery harder. As in \cite{wang2024supervised}, an equivalent formulation of the network-grouping sensitivity coefficient that will be useful is the following:
\begin{equation}\label{grouping_sensitivity_projectionmatrix}
    \alpha_{\min}=\inf\limits_{\substack{\mathbb{G}\in\Theta(K^*, s_\natural^*) \\\mathbb{G}\nsim\mathbb{G}^*}}\frac{\|(I-P_{\mathbb{G}})Z\beta^*\|_2^2}{T \rho(\mathbb{G}, \mathbb{G}^*)},
\end{equation}
where
\begin{equation}\label{projection_matrix_definition}
    P_{\mathbb{G}}=Z_{\mathbb{G}}(Z'_{\mathbb{G}}Z_{\mathbb{G}})^{-1}Z'_{\mathbb{G}}
\end{equation}
is the projection matrix based on $\mathbb{G}$. To see why \eqref{grouping_sensitivity} and \eqref{grouping_sensitivity_projectionmatrix} are equal, note that we can express $Z(\beta-\beta^*)=Z_{\mathbb{G}}\beta_R-Z\beta^*$. Minimizing $\|Z_{\mathbb{G}}\beta_R-Z\beta^*\|_2$ with respect to $\beta_R$, we obtain 
\[ \widetilde{\beta}_{R,\mathbb{G}}=(Z'_{\mathbb{G}}Z_{\mathbb{G}})^{-1}Z'_{\mathbb{G}}Z\beta^*. \]
Plugging this back into the expression $Z_{\mathbb{G}}\beta_R-Z\beta^*$ for $\beta_R$, we get \eqref{grouping_sensitivity_projectionmatrix}.

\medskip
In order to further understand the network-grouping sensitivity coefficient \eqref{grouping_sensitivity}, we will relate it to the following quantities concerning model coefficients:\begin{equation}\label{gamma_min_defn}
\begin{aligned}
    \gamma_{\min}^{(1)} &= \min_{\substack{i,j\in[d]\\ b_{ij}^*\neq0}}|b_{ij}^*|,\quad\gamma_{\phi}=\min_{\substack{k,l,k',l'\in[K]\\\phi_{kl}^*\neq\phi_{k'l'}^*}}|\phi_{kl}^*-\phi_{k'l'}^*|, \\
    \gamma_{\nu} &=\min_{k\neq l}|\nu_k^*-\nu_l^*|,\quad\gamma_{\min}^{(2)}=\gamma_{\phi}\wedge\gamma_{\nu},
    \quad\gamma_{\min}=\gamma_{\min}^{(1)}\wedge\gamma_{\min}^{(2)}.
\end{aligned}
\end{equation}
Note that the quantities $\gamma_{\min}^{(1)}$ and hence $\gamma_{\min}$ concern $b^*$ and not just $\phi^*$, so they incorporate the network structure as well. Intuitively, the larger the \textit{minimum gap} $\gamma_{\min}$ is, the easier it is to recover the true network-grouping parameter in the homogeneous fusion estimation.

Next, we show that $\alpha_{\min}$ is lower bounded by a multiple of $\gamma_{\min}^2$ with high probability. Since $\alpha_{\min}$ depends on the random design, this bound allows us to replace it in the recovery analysis by a deterministic quantity expressed in terms of true model parameters. For this, we first need to define certain quantities, in the spirit of \cite{basumichailidis2015}.
For the autoregressive matrix $B^*$ of the VAR model \eqref{GNAR_model_VAR_form}, we define its characteristic polynomial $\mathcal{B}^*(z)=I_d-B^*z$. The stability condition for the VAR(1) model \eqref{GNAR_model_VAR_form} is $\det(\mathcal{B}^*(z))\neq0$ on $\{z\in\mathbb{C}:\,|z|\leq1\}$. Define the spectral density
\begin{equation}\label{spectral_density_general}
    f_Y(\theta)=\frac{1}{2\pi}\sum_{l=-\infty}^\infty\mathbb{E}[Y_{t+l}Y'_t] e^{-il\theta}, \qquad\theta\in[-\pi, \pi],
\end{equation}
following the convention of, e.g., \cite{brockwell2009time}. In the VAR(1) case, the spectral density admits the explicit representation
\begin{equation}\label{spectral_density_VAR}
    f_Y(\theta) = \frac{1}{2\pi} \big(\mathcal{B}^{*-1}(e^{-i\theta})\big) \Sigma_\varepsilon \big(\mathcal{B}^{*-1}(e^{-i\theta})\big)^\dag, \qquad \theta \in [-\pi, \pi],
\end{equation}
where the $\dag$ notation denotes the Hermitian transpose. We define
\begin{equation}\label{defn-M(fY,s)}
    \mathcal{M}(f_Y, s)=\max\limits_{J\subseteq[d],|J|\leq s}\esssup\limits_{\theta\in[-\pi,\pi]}\lambda_{\max}(f_{Y(J)}(\theta)),
\end{equation}
where $Y(J)$ refers to the $J$-vector series $\{Y_{j,t}: j\in J\}_{t\in\mathbb{Z}}$, and
\begin{equation}\label{defn-M(fY,s_dag}
    \mathcal{M}(f_Y, s_\natural)=\max\limits_{i\in[d]}\mathcal{M}(f_Y, n_i),
\end{equation}
for given non-sparsity levels $s_\natural=(n_1,\dots,n_d)$. Additionally, we define the matrix
\begin{equation}\label{Gamma_0}
    \Gamma_0=\mathbb{E}\left[ \frac{X'X}{T} \right],
\end{equation}
where $X$ is the matrix introduced in \eqref{regression-main_quantities1}.
The following result holds.

\begin{prop}\label{prop.cmin_lower_bounded_by_gammamin}
    With $r_i^*=\min\{2n_i^*+1,d\}$, $r_\natural^*=(r_1^*,\ldots,r_d^*)$, and $\zeta_4=\frac{\lambda_{\min}\left(\Gamma_0\right)}{4\pi\mathcal{M}(f_Y, r_\natural^*)}$, we have 
    \begin{equation}\label{eqn:cmin_and_gammamin}
        \mathbb{P}\left( \alpha_{\min}\geq\frac{\lambda_{\min}(\Gamma_0)}{24(d\vee s^*)}\gamma_{\min}^2\right)\geq 1-2e^{-cT(\zeta_4\wedge\zeta_4^2)+\log d+\max\limits_{i\in[d]}\left\{r_i^*\left(\log d\wedge\log\left(\frac{21ed}{r_i^*}\right)\right)\right\}},
    \end{equation}
    for some absolute constant $c>0$.
\end{prop}

The proof of this proposition is given in Appendix \ref{appendix_homogfusionestimation}.
The lower bound inside the probability in \eqref{eqn:cmin_and_gammamin} depends on the order of the non-sparsity parameter $s^*$. For sparser models, the bound yields larger values of the network-grouping sensitivity coefficient, while as the model becomes denser, the bound deteriorates.

To shed more light on the bound in Proposition~\ref{prop.cmin_lower_bounded_by_gammamin} and better understand why the normalization $T\rho(\mathbb{G},\mathbb{G}^*)$ was used in \eqref{grouping_sensitivity_projectionmatrix}, we present an example with $K=2$ groups in which the network is correctly specified. In this case, $\rho(\mathbb{G},\mathbb{G}^*)$ can be computed exactly rather than bounded crudely, and the resulting lower bound on $\alpha_{\min}$ no longer has the term $d\vee s^*$ present in Proposition~\ref{prop.cmin_lower_bounded_by_gammamin}: the lower bound is $O(1)$ whenever the true groups are balanced. 

In the case of a known network, we work with the sensitivity coefficient 
\begin{equation}\label{grouping_sensitivity_known_network}
    \alpha_{\min}^{A^*}=\inf_{\substack{\beta\in\Theta_{A^*}(K^*,s_\natural^*)\\\mathcal G\nsim\mathcal G^*}}\frac{\|Z(\beta-\beta^*)\|_2^2}{T\rho(\mathbb G,\mathbb G^*)},
\end{equation}
where $\Theta_{A^*}(K^*,s_\natural^*)=\{\beta\in\Theta(K^*,s_\natural^*):A=A^*\}$.

\begin{example}\label{example-alphamin-known-network}
    Suppose $K=K^*=2$ and the network is known, $A=A^*$. Assume that its maximum in-degree and maximum out-degree are bounded by a fixed integer $q$, and that $|G_1^*|\wedge|G_2^*|\geq\kappa d$, for some absolute constant $\kappa\in(0,1/2]$. Suppose also that all candidate groupings in $\Theta_{A^*}(K^*,s_\natural^*)$ have two nonempty groups and that $\gamma_\nu=|\nu_1^*-\nu_2^*|>0$. Set $\zeta_q=\frac{\lambda_{\min}(\Gamma_0)}{4\pi\mathcal M(f_Y,q+1)}$. Then,
    \begin{align*}
        &\mathbb P\left(\alpha_{\min}^{A^*}\geq\frac{\kappa^2\lambda_{\min}(\Gamma_0)}{4(1+2q)}\gamma_{\min}^2\right)\geq1-2e^{-c'T(\zeta_q\wedge\zeta_q^2)+\log d+(q+1)\left\{\log d\wedge\log\left(\frac{21ed}{q+1}\right)\right\}},
    \end{align*}
    for some absolute constant $c'>0$. See Appendix~\ref{appendix_homogfusionestimation} for technical details. 
\end{example}

Example~\ref{example-alphamin-known-network} shows that the dimension-dependent penalty $d\vee s^*$ in Proposition~\ref{prop.cmin_lower_bounded_by_gammamin} is not always present. It reflects the cost of bounding $\rho(\mathbb{G},\mathbb{G}^*)$ uniformly over all $\mathbb{G}\nsim\mathbb{G}^*$ rather than an intrinsic feature of the relationship between $\alpha_{\min}$ and $\gamma_{\min}^2$.

\subsection{Network-grouping misspecification probability}
We first define the quantities that will appear in the theoretical result below. The quantities are expressed in terms of $\Gamma_0$ in \eqref{Gamma_0}, $\mathcal{M}(f_Y)$ in \eqref{M_cal}, $C^*$ in Proposition \ref{prop-stationarity}, $\phi_{\max}^*$, $\nu_{\max}^*$ and $n_{\max}^*$ in \eqref{phi_max_nu_max}, $\gamma_{\min}$ in \eqref{gamma_min_defn}, $\mathcal{M}(f_Y, s_\natural)$ in \eqref{defn-M(fY,s_dag}, $\xi_{-}^*$ and $\xi_{+}^*$ in \eqref{xi_minus_star_xi_plus_star}, $L_{-}$ and $L_{+}$ in Assumption \ref{assumption_xis}, constants $\delta_1,\delta_2,\delta_3>0$ defined below \eqref{p_1_p_2_p_3} satisfying $\delta_1+2\delta_2+2\delta_3=1$, and the constant $c$ appearing in Proposition \ref{prop.lambda_min_lower_bound} or Lemma \ref{lemma_epsilonZG_ineq}. We define
\begin{equation}\label{constants_etas}
    \eta_1=\frac{\lambda_{\min}(\Gamma_0)}{8\pi\mathcal{M}(f_Y)}, \quad\eta_2=\frac{\lambda_{\max}(\Gamma_0)}{4\pi\mathcal{M}(f_Y)},
\end{equation}
\begin{equation}\label{constants_psi_alpha}
    \psi=\frac{K}{1-C^*}\left(3K\phi_{\max}^*+2\nu_{\max}^*\right), \quad \alpha^*=\frac{\lambda_{\min}(\Gamma_0)}{24(d\vee s^*)}\gamma_{\min}^2,
\end{equation}
\begin{equation}\label{constants_zetas1-3}
    \zeta_1=\sqrt{\frac{\delta_1}{2d}L_{-}\xi_{-}^*\lambda_{\min}(\Gamma_0)\alpha^*},\quad\zeta_2=\frac{\delta_2\alpha^*}{\sigma^2\sqrt{d}\psi}, \quad\zeta_3=\frac{L_{-}\xi_{-}^*\delta_3\lambda_{\min}(\Gamma_0)\alpha^*}{8\lambda_{\max}(\Gamma_0)\sqrt{L_{+}\xi_{+}^*d}K}, \quad\zeta_4=\frac{\lambda_{\min}\left(\Gamma_0\right)}{4\pi\mathcal{M}(f_Y, r_\natural^*)},
\end{equation}
\begin{equation}\label{constants_Cs}
    C_{1/2} = \frac{c}{\sqrt{3}}\min\left\{ \zeta_1, \zeta_3 \right\}, \quad C_{1} = c\min\left\{ \zeta_1^2, \zeta_2, \zeta_3^2 \right\}, \quad C_{2}=c\zeta_2^2,
\end{equation}
\begin{equation}\label{constants5_etatilde_min_Ctilde}
    \widetilde{\eta}\wedge\widetilde{C}=\min\left\{ c(\eta_1\wedge\eta_1^2), c(\eta_2\wedge\eta_2^2), c(\zeta_4\wedge\zeta_4^2), C_{1/2}, C_{1}, C_{2} \right\}.
\end{equation}
The quantities in \eqref{constants_etas}--\eqref{constants5_etatilde_min_Ctilde} depend on the true model, including $d, s^*, K$, but not $T$.

We assume that the non-sparsity parameter $s^*$ satisfies $4s^*<d^2-d+1$. The next theorem provides a non-asymptotic bound on the network-grouping misspecification probability.
\begin{theorem}\label{thm-misspecification-probability}
    The misspecification probability is bounded as 
    \begin{align*}
        \mathbb{P}\left( \widehat{\mathbb{G}}_{\text{hf}}\nsim\mathbb{G}^* \right) &\leq 336\,\exp\bigg( -(\widetilde{\eta}\wedge\widetilde{C})T+(2K+\log(9K))d +(K+1)s^*+2\log K\\[5pt] &\hspace{5mm}+3\log\left(dKs^*\frac{d^2-d-2s^*+1}{d^2-d-4s^*+1}\binom{d^2-d}{2s^*}\right)+\max\limits_{i\in[d]}\left\{r_i^*\left(\log d\wedge\log\left(\frac{21ed}{r_i^*}\right)\right)\right\} \bigg),
    \end{align*}
    where $\widetilde{\eta}\wedge\widetilde{C}$ is defined in \eqref{constants5_etatilde_min_Ctilde}.
\end{theorem} 

The proof of Theorem \ref{thm-misspecification-probability} is presented in Appendix \ref{appendix_homogfusionestimation}.

\begin{remark}\label{rmk:main_theorem_scaling_T}
    Theorem \ref{thm-misspecification-probability} implies that if
    \begin{align}
        T &\geq \frac{\ell}{\widetilde{\eta}\wedge\widetilde{C}}\bigg( (2K+\log(9K))d +(K+1)s^*+2\log K \label{T_scaling_remark} \\[5pt] &\hspace{25mm}+3\log\left(dKs^*\frac{d^2-d-2s^*+1}{d^2-d-4s^*+1}\binom{d^2-d}{2s^*}\right)+\max\limits_{i\in[d]}\left\{r_i^*\left(\log d\wedge\log\left(\frac{21ed}{r_i^*}\right)\right)\right\} \bigg), \nonumber
    \end{align}
    for some constant $\ell>1$,
    then $\mathbb{P}( \widehat{\mathbb{G}}_{\text{hf}}\nsim\mathbb{G}^* )\to0$ as $d, T\to\infty$. To get a more explicit sense of the scaling of $T$ with respect to $d$ and $s^*$ that the above condition imposes, suppose that the quantities $$\lambda_{\min}(\Gamma_0), \lambda_{\max}(\Gamma_0), \mathcal{M}(f_Y), \mathcal{M}(f_Y, r_{\natural}^*), L_{-}, L_{+}, \sigma^2, C^*, K, n_{\max}^*, \gamma_{\min}$$ are bounded above and away from zero by absolute constants. Suppose also that the quantities $\xi_{-}^*$ and $\xi_{+}^*$ in Proposition \ref{prop-lamba_min_G(B)} grow, respectively, linearly with $s^*$ and $d$, namely, $\xi_{-}^*\asymp s^*$ and $\xi_{+}^*\asymp d$. Then, $\alpha^*\asymp\frac{1}{d\vee s^*}$, which implies
    \[ \zeta_1\asymp\frac{\sqrt{s^*}}{\sqrt{d(d\vee s^*)}}, \quad\zeta_2\asymp\frac{1}{\sqrt{d}(d\vee s^*)}, \quad\zeta_3\asymp\frac{s^*}{d(d\vee s^*)}. \]
    Using $\zeta_3=O(\zeta_1)$ and $\zeta_3^2=O(\zeta_2)$, we obtain
    \[ C_{1/2}\asymp\frac{s^*}{d(d\vee s^*)}, \quad C_1\asymp\frac{s^{*2}}{d^2(d\vee s^*)^2}, \quad C_2\asymp\frac{1}{d(d\vee s^*)^2}. \]
    Since $\eta_1, \eta_2, \zeta_4$ remain of constant order under the above assumptions, the dominating term in \eqref{constants5_etatilde_min_Ctilde} for large $d$ and $s^*$ is $C_1\wedge C_2$, and we obtain
    \[ \widetilde{\eta}\wedge\widetilde{C}\asymp\min\left\{\frac{s^{*2}}{d^2(d\vee s^*)^2},\frac{1}{d(d\vee s^*)^2}\right\}. \]
    On the other hand, the numerator in \eqref{T_scaling_remark} is of order $d+s^*\log d$. Therefore, Theorem \ref{thm-misspecification-probability} indicates that we need a scaling of 
    \[ T\geq\ell\,(d+s^*\log d)\,\max\left\{\frac{d^2}{s^{*2}}(d\vee s^*)^2,d(d\vee s^*)^2\right\},\qquad \ell>1, \]
    in order to have $\mathbb{P}( \widehat{\mathbb{G}}_{\text{hf}}\nsim\mathbb{G}^* )\to0$ as $d, T\to\infty$.
\end{remark}

\subsection{Estimation and prediction errors}\label{S.EstimationError}
In this section, we show that the estimation and prediction errors of the oracle estimator are asymptotically negligible. Together with Theorem \ref{thm-misspecification-probability}, this establishes that under suitable assumptions, the estimation and prediction errors of the fusion estimator converge to zero as the dimension and sample size increase. Let 
\begin{equation}\label{constants_zetas4-6}
    \zeta_5=\frac{\xi_{-}^*\lambda_{\min}(\Gamma_0)}{\sqrt{\xi_{+}^*}}, \quad\zeta_6=\frac{\xi_{-}^*\lambda_{\min}(\Gamma_0)}{2\sqrt{2\xi_{+}^*\lambda_{\max}(\Gamma_0)}}.
\end{equation}

\begin{theorem}\label{thm-estimation-error}
    We have, for any $t>0$,
    \[ \mathbb{P}\left(\| \widehat{\beta}_{\text{ol}}-\beta^* \|_2>t\right)\leq2e^{-cT(\eta_1\wedge\eta_1^2)+d\log 9}+2(K^2+K)e^{-c \min\left\{ t^2\zeta_5^2\frac{T}{d},\ t\zeta_5\frac{T}{\sqrt{d}} \right\}} \]
    and
    \begin{align*}
        \mathbb{P}\left( \frac{1}{\sqrt{T}}\| Z(\widehat{\beta}_{\text{ol}}-\beta^*) \|_2>t \right)&\leq2e^{-cT(\eta_1\wedge\eta_1^2)+d\log 9}+2e^{-cT(\eta_2\wedge\eta_2^2)+d\log 9} \\[5pt] &\hspace{25mm}+2(K^2+K)e^{-c \min\left\{ t^2\zeta_6^2\frac{T}{d},\ t\zeta_6\frac{T}{\sqrt{d}} \right\}},
    \end{align*}
    for some constant $c>0$, and with $\eta_1, \eta_2$ as in \eqref{constants_etas}, and $\zeta_5, \zeta_6$ as in \eqref{constants_zetas4-6}.
\end{theorem}

The proof of Theorem \ref{thm-estimation-error} can be found in Appendix \ref{appendix_homogfusionestimation}.

\section{Homogeneity fusion with estimated or known network}\label{sec:twostep}


Sections~\ref{S.GroupIdentificationNetworkRecovery} and~\ref{Section.Theory} consider joint estimation of the network, group memberships, and model parameters. Here, we study homogeneity fusion when the network is estimated separately or known a priori. We first analyze a two-step procedure that estimates the network by thresholded Lasso and then estimates the groups with the recovered network held fixed. We next consider a known network and bound the expected fraction of misgrouped nodes, allowing for a more direct comparison with existing group recovery results. Technical details, auxiliary results, and proofs are collected in Appendix~\ref{appendix_twostepprocedure}.

\subsection{Two-step estimation with an unknown network}\label{sec:twostep:estimated}
In the first step, we recover the underlying network with high probability using thresholded Lasso. Under Assumption~\ref{assumption_network_identifiability}, recovering the off-diagonal support of $B^*$ is equivalent to recovering $A^*$. We estimate $\beta^*$ by the Lasso
\begin{equation}\label{eq:lasso}
    \widehat\beta_L=\argmin_{\beta\in\mathbb{R}^{d^2}}\left\{\frac{1}{T}\|Y-Z\beta\|_2^2+\lambda_T\|\beta\|_1\right\},
\end{equation}
and estimate the network through $\widetilde A=(\widetilde a_{ij})_{i,j\in[d]}$, with
\begin{equation}\label{eq:threshold}
    \widetilde a_{ij}=\begin{cases}
        1, & \text{if } i\neq j \text{ and } |\widehat\beta_{L,(i-1)d+j}|>\tau_T,\\
        0, & \text{otherwise},
    \end{cases}
\end{equation}
where $\lambda_T>0$ is a penalty parameter and $\tau_T>0$ is a threshold. For the theoretical guarantee below, take $\lambda_T=4Q\sqrt{2(\log d)/T}$ and $Q$, $\alpha_{\mathrm{RE}}$, and $w$ as defined in \eqref{eq:Qdef} in Appendix~\ref{app:twostep:net}. The following result relies on \cite{basumichailidis2015}, and gives a sufficient sample-size and minimum-signal condition for exact network recovery. The constants $C_D$ and $C_{\mathrm{RE}}$ are specified in Lemma~\ref{lemma:BM_results} in that appendix.

\begin{prop}\label{prop:netrecov}
    Assume $T\geq C_0(w^2\vee1)\|\beta^*\|_0\log d$, where $C_0\geq\max\{C_D,C_{\mathrm{RE}},32\}$, and
    \begin{equation}\label{eq:gammanet}
        \frac{16\sqrt{\|\beta^*\|_0}\lambda_T}{\alpha_{\mathrm{RE}}}\leq\tau_T,\quad\gamma_{\min}^{(1)}>\tau_T+\frac{16\sqrt{\|\beta^*\|_0}\lambda_T}{\alpha_{\mathrm{RE}}}.
    \end{equation}
    Then, the thresholded Lasso estimator $\widetilde A$ defined above satisfies
    \begin{equation}\label{eq:netbound}
        \mathbb{P}(\widetilde A\neq A^*)\leq c\,d^{-c'},
    \end{equation}
    for constants $c,c'>0$ not depending on $d$ and $T$.
\end{prop}

We now turn to the second step, which estimates the groups with the recovered network held fixed. Throughout the group recovery analysis, we take $K=K^*\geq2$ and impose the assumptions collected at the beginning of Appendix~\ref{app:twostep:baseline}. For a fixed network $A$, let $\widehat{\mathcal G}(A)$ denote the homogeneity fusion grouping estimator over
\[ \mathcal H(A)=\{\mathcal G\in[K]^d:(\mathcal G, A)\in\Theta(K^*,s_\natural^*)\}. \]
If $\mathcal H(A)$ is empty, define $\widehat{\mathcal G}(A)$ to be an arbitrary fixed labeling. The two-step estimator and its known-network counterpart are, respectively, $\widehat{\mathbb G}^{\mathrm{hf}}=(\widehat{\mathcal G}(\widetilde A), \widetilde A)$ and $\widehat{\mathbb G}^{\,0}=(\widehat{\mathcal G}(A^*), A^*)$. On the event $\{\widetilde A=A^*\}$, these estimators coincide. Hence, a grouping error for the two-step estimator can occur only if the network is recovered incorrectly or the known-network estimator makes a grouping error. A union bound gives
\begin{equation}\label{eq:decomp}
    \mathbb{P}\bigl(\widehat{\mathbb G}^{\mathrm{hf}}\nsim\mathbb G^*\bigr)\leq\mathbb{P}\bigl(\widehat{\mathbb G}^{\,0}\nsim\mathbb G^*\bigr)+\mathbb{P}(\widetilde A\neq A^*).
\end{equation}
Proposition~\ref{prop:netrecov} controls the network recovery error. To bound the known-network grouping error, we apply Theorem~\ref{thm-misspecification-probability} with the network fixed at $A^*$, so that only candidate groupings need to be counted. Appendix~\ref{app:twostep:baseline} gives the resulting known-network bound~\eqref{eq:condbound} and two-step bound~\eqref{two-step-missp-bound_homogfusion}.

\subsection{Group recovery with a known network}\label{sec:twostep:known}
We now assume that the network $A^*$ is known. The global error probability considered above measures the chance of making any grouping error, regardless of how many nodes are misgrouped. Here, we instead study the expected fraction of misgrouped nodes, which distinguishes a small number of errors from errors affecting a substantial part of the network. This also allows us to relate our guarantee to the misgrouping measure studied by \citet{zhu2023simultaneous}.

We consider the fixed-network homogeneity fusion estimator defined in Section~4.1, evaluated at the true network $A^*$. Using the projection matrix in \eqref{projection_matrix_definition}, we can write
\begin{equation}\label{eq:pernode-estimator}
    \widehat{\mathcal G}_{\mathrm{hf}}=\widehat{\mathcal G}(A^*)\in\underset{\mathcal G\in\mathcal H(A^*)}{\arg\min}\left\|(I-P_{\mathbb G})Y\right\|_2^2,\qquad\mathbb G=(\mathcal G,A^*).
\end{equation}
To compare estimated and true labels, we use the optimal alignment 
\begin{equation}\label{pi_hat_twostage}
    \widehat\pi\in\argmin_{\pi\in\Pi_K}\left\{\rho_g\bigl(\pi(\widehat{\mathcal G}_{\mathrm{hf}}),\mathcal G^*\bigr)+\rho_{e,g}\bigl((\pi(\widehat{\mathcal G}_{\mathrm{hf}}),A^*),\mathbb G^*\bigr)\right\}.
\end{equation}
Node $i$ is misgrouped if $\widehat\pi(\widehat g_i)\neq g_i^*$. For brevity, we denote this event by $\{\widehat g_i\neq g_i^*\}$ in the probability bounds below.

Let $R_{d,T}$ be the concentration-error term defined in \eqref{eq:Ecomp}, and let $a_L$, $a_S$, and $\lambda_*$ be the rate constants defined in \eqref{eq:pernode-rates}, all in Appendix~\ref{app:twostep:refined}. The following result bounds the average misgrouping probability.

\begin{prop}\label{prop:twostep:clean}
    Suppose $A=A^*$ and that
    \begin{equation}\label{eq:pernode-sample-size}
        a_LT\geq\log((d-1)(K-1)),\qquad \frac{a_ST}{\sqrt2}\geq\log((d-1)(K-1)K^{d-2}).
    \end{equation}
    Then, the known-network estimator \eqref{eq:pernode-estimator} satisfies
    \begin{equation}\label{eq:pernode-clean}
        \frac1d\sum_{i=1}^d\mathbb{P}(\widehat g_i\neq g_i^*)\leq2R_{d,T}+CK^3e^{-\lambda_*T},
    \end{equation}
    for an absolute constant $C>0$.
\end{prop}

Under the alignment above, $\{\widehat{\mathbb G}^{\,0}\nsim\mathbb G^*\}=\bigcup_{i=1}^d\{\widehat g_i\neq g_i^*\}$, and hence
\[ \frac1d\sum_{i=1}^d\mathbb P(\widehat g_i\neq g_i^*)\leq\mathbb P(\widehat{\mathbb G}^{\,0}\nsim\mathbb G^*)\leq\sum_{i=1}^d\mathbb P(\widehat g_i\neq g_i^*). \]
Thus, \eqref{eq:condbound} also bounds the average misgrouping probability. 

\medskip
\citet{zhu2023simultaneous} propose a GNAR model with the same network-autoregressive structure as~\eqref{GNAR_model}, extended to include time-invariant node covariates $\mathbf z_i^\top\zeta_{g_i}$, and also derive theoretical guarantees for simultaneous group membership and parameter estimation under the assumption that the network $A^*$ is known. In the absence of covariates ($\zeta_g=0$) and with the network fixed at its true value, the two models are identical. \citet{zhu2023simultaneous} measure group recovery differently from \eqref{pi_hat_twostage} and \eqref{eq:pernode-clean}, namely, through the quantity
\begin{equation}\label{eq:rhohat}
    \widehat\varrho_{dT}=\frac1d\sum_{g=1}^K\sum_{i=1}^d1_{\{i:\widehat g_i=g,\ g_i^*\neq\chi(g)\}},
\end{equation}
where $\chi(g)=\arg\max_{g'\in[K^*]}\sum_{i=1}^d1_{\{i:\widehat g_i=g,\ g_i^*=g'\}}$ and $K$ is any fixed number of groups such that $K\geq K^*$ (allowing over-specification, unlike our Assumption~\ref{assumption_groups}). Under certain conditions, Theorem~1(a) in \cite{zhu2023simultaneous} asserts that
\begin{equation}\label{zhufan_eqn_thm1}
    \widehat\varrho_{dT}=O_P\left(\frac{(n^*_{up})^2(\bar n^*+\log d)^2}{T}\right)+O_P\bigl(d^{-1+\varepsilon_z}\bigr),
\end{equation}
where $\bar n^*=\sqrt{d^{-1}\sum_{i=1}^dn_i^{*2}}$ and $n^*_{up}\in[1,n^*_{\max}]$, with $n^*_{\max}$ as in~\eqref{phi_max_nu_max}. The term $O_P(d^{-1+\varepsilon_z})$ in \eqref{zhufan_eqn_thm1} concerns the covariate term $\zeta_g$, which is absent in the GNAR model~\eqref{GNAR_model} considered in this paper.

Defining $\widehat\varrho^{\,\pi}_{dT}=d^{-1}\sum_{i=1}^d1_{\{\widehat\pi(\widehat g_i)\neq g_i^*\}}$ for our known-network estimator and alignment $\widehat\pi$, the bound~\eqref{eq:pernode-clean} gives
\begin{equation}\label{eq:pernode-vs-zxf}
    \mathbb E\bigl[\widehat\varrho^{\,\pi}_{dT}\bigr]\leq2R_{d,T}+CK^3e^{-\lambda_*T},
\end{equation}
under \eqref{eq:pernode-sample-size}. For the same fitted labeling $\widehat{\mathcal G}_{\mathrm{hf}}$, with $K=K^*$, the two misgrouping measures satisfy
\begin{equation}\label{rho_ineqs}
    \widehat\varrho^{\,\chi}_{dT}\leq\min_{\pi\in\Pi_K}\frac1d\sum_{i=1}^d1_{\{\pi(\widehat g_i)\neq g_i^*\}}\leq\widehat\varrho^{\,\pi}_{dT},
\end{equation}
where $\widehat\varrho^{\,\chi}_{dT}$ denotes the majority-label error \eqref{eq:rhohat} evaluated on our known-network estimator. To see the first inequality in \eqref{rho_ineqs}, note that $\chi(g)$ is a most frequent true label within estimated group $g$ and therefore minimizes the number of misclassified nodes in that group. Thus, for every $\pi\in\Pi_K$,
\[ \sum_{i:\widehat g_i=g}1_{\{g_i^*\neq\chi(g)\}}\leq\sum_{i:\widehat g_i=g}1_{\{g_i^*\neq\pi(g)\}}. \]
Summing over $g$, dividing by $d$, and minimizing over $\pi$ gives the first inequality. The second in \eqref{rho_ineqs} follows from $\widehat\pi\in\Pi_K$.

The two analyses provide different types of guarantees. Theorem~1(a) of \citet{zhu2023simultaneous} gives an asymptotic bound in probability for a majority-label misgrouping measure and allows the number of groups to be over-specified. Our result assumes the correct number of groups and gives an explicit non-asymptotic bound on the expected fraction of misgrouped nodes under permutation alignment. When the maximum out-degree is bounded, their displayed growth condition reduces to $(\log d)^2/T\to0$, whereas our sufficient sample-size scale is $T\gtrsim d^2\log d$ under the bounded-parameter assumptions described above. Thus, their condition permits substantially smaller sample sizes relative to the dimension. Our contribution is an explicit non-asymptotic analysis of homogeneity fusion, together with recovery guarantees when the network is unknown. Despite our more restrictive sufficient sample-size conditions, the simulations in Section~\ref{SS.Simulations} (Tables~\ref{t:group-less sparse}--\ref{t:community-sparse}) show that our iterative homogeneity fusion procedures achieve lower group misclassification rates than the corresponding LS benchmarks adapted from \citet{zhu2023simultaneous} in the majority of the method comparisons.

\section{Computational implementation}\label{S.Implementation}
Mixed integer programming has emerged as a useful tool for statistical estimation, with \cite{bertsimas2016} adopting it to solve the classical best subset selection problem at scale, and \cite{wang2024supervised} extending these ideas to homogeneity fusion in regression. 
In our setting, the optimization problem \eqref{fusion_estimator_regression} is formulated as a MIP in \eqref{MIP_combined} below, but it is computationally challenging to solve for large $d$ due to an exceedingly large number of variables. We consider instead an iterative approach to \eqref{fusion_estimator_regression} based on lower-dimensional MIPs. We do not have theoretical guarantees for its convergence (see Remark \ref{remark_MIP_convergence} below for a related discussion), but it yields interesting results in practice, as discussed in the next section. Our procedure consists of the following steps:

\begin{steps}
    \item[\textit{Step 1. Initial network estimation:}] We estimate the adjacency matrix of the underlying network using the Sure Independence Screening (SIS) method of \cite{fan2008sure}, or the Best Subset (BS) selection as handled in \cite{hastie2020best}, or the Adaptive Lasso (AL) method of \cite{zou2006adaptive}. The essence of SIS is to obtain a vector of componentwise (marginal) regression estimates, rank its elements in decreasing order, and retain a fixed proportion of them. In our setting, we use the regression form \eqref{eqn:regression-form} of the GNAR model to get the marginal regression estimates
    \[ \widehat{\beta}=\left(\text{diag}(Z'Z)\right)^{-1}Z'Y\in\mathbb{R}^{d^2}. \]
    Let $\widehat{B}=(\widehat{b}_{ij})_{i,j\in[d]}$ denote the matrix representation of the vector $\widehat{\beta}$ following \eqref{GNAR_model_VAR_form}. The SIS estimate $\widehat{A}^{\text{SIS}}=(\widehat{a}_{ij}^{\text{SIS}})_{i,j\in[d]}$ keeps the $s$ largest off-diagonal absolute entries $|\widehat{b}_{ij}|$, namely,
    \[ \widehat{A}_{ij}^{\text{SIS}}=\begin{cases}
        1, \quad\text{if}\,\,i\neq j\,\,\text{and}\,\,|\widehat{b}_{ij}|\,\,\text{is among the top}\,\,s\,\,\text{values of}\,\,|\widehat{b}_{mn}|, \,m, n\in[d], \\[5pt]
        0, \quad\text{otherwise}.
    \end{cases} \]
    The resulting matrix $\widehat{A}^{\text{SIS}}=(\widehat{a}_{ij}^{\text{SIS}})_{i,j\in[d]}$ satisfies the sparsity constraint $\sum_{i,j=1}^d\widehat{a}_{ij}^{\text{SIS}}\leq s$ and serves as an initial estimate of the network structure. Alternatively, we obtain an initial estimate of the adjacency matrix using BS selection as in \cite{hastie2020best}, who directly solve a sparsity-constrained least-squares problem with the use of mixed integer programming in order to select the $s$ most relevant predictors. Finally, we also employ the AL method of \cite{zou2006adaptive}, which performs $\ell_1$-penalized regression with data-driven weights chosen appropriately, allowing different coefficients to be penalized at different rates. In our implementation, the adaptive weights are based on an initial Lasso fit with the tuning parameter chosen by five-fold cross-validation.
    \item[\textit{Step 2. Initial group and parameter estimation:}] Let $(a_{ij})_{i,j\in[d]}$ be one of the initial network estimators from Step 1, and as in \eqref{GNAR_model}, denote $n_i=\sum_{j=1}^da_{ij}$, $i\in[d]$. We estimate the group memberships and parameters by solving the following MIP:\begin{align}\label{MIO_formulation_alltogether_unknownA_2}
        \argmin_{\substack{B\in\mathbb{R}^{d\times d},\,\Omega\in\{0,1\}^{d\times K} \\ \phi_R\in\mathbb{R}^{K^2},\,\nu_R\in\mathbb{R}^K}} &\sum_{t=1}^T\sum_{i=1}^d \left( Y_{i,t}-\sum_{j=1}^d b_{ij}Y_{j,t-1} \right)^2 \\[5pt] 
        \text{s.t.} \quad & \omega_{ik}\in\{0, 1\}, \quad\sum_{k=1}^K\omega_{ik}=1, \quad i\in[d], k\in[K], \label{eqn1} \\[5pt]
        & -M(1-\omega_{ik})\leq b_{ii}-\nu_k\leq M(1-\omega_{ik}), \quad i\in[d], k\in[K], \label{eqn2} \\[5pt]
            & b_{ij}=0,\quad \text{for all } i,j\in[d]\text{ with }i\neq j\text{ and }a_{ij}=0, \label{eq:fixed-network-nonedges} \\[5pt]
        & -M(2-\omega_{ik}-\omega_{jl})\leq n_ib_{ij}-\phi_{kl}a_{ij}\leq M(2-\omega_{ik}-\omega_{jl}), \label{eqn3}  \\ &\hspace{59mm} i,j\in[d], i\neq j, \, k,l\in[K]. \nonumber
    \end{align}
    The MIP \eqref{MIO_formulation_alltogether_unknownA_2}--\eqref{eqn3} corresponds to \eqref{fusion_estimator_regression} for the case of a known network. Indeed, the variables $\omega_{ik}$ in \eqref{eqn1} play the role of group membership indicators. The diagonal constraints \eqref{eqn2} force $b_{ii}=\nu_k$ for any node $i$ with group label $k$ ($1-\omega_{ik}=0$). Constraint \eqref{eq:fixed-network-nonedges} sets $b_{ij}=0$ for every absent off-diagonal edge, including all $j\neq i$ when $n_i=0$. For each edge $i\to j$, constraint \eqref{eqn3} gives $b_{ij}=\phi_{kl}/n_i$ when nodes $i$ and $j$ have group labels $k$ and $l$, respectively ($2-\omega_{ik}-\omega_{jl}=0$). The constant $M$ is chosen large enough to relax the inequalities in \eqref{eqn2}--\eqref{eqn3} when the corresponding group label or pair of group labels is not selected.
    \item[\textit{Step 3. Network update:}] For given group memberships $\mathcal G$ and own-lag parameters $\nu_R$, we obtain a candidate network by solving a sparse regression with free off-diagonal coefficients $C$:
    \begin{align}\label{MIO_adj_update_BS}
        \argmin_{A\in\{0,1\}^{d\times d},\,C\in\mathbb{R}^{d\times d}} \sum_{t=1}^T &\sum_{i=1}^d \left( Y_{i,t}-\nu_{g_i}Y_{i,t-1}-\sum_{j=1}^d c_{ij}Y_{j,t-1} \right)^2 \\
        \text{s.t.} \quad & a_{ii}=c_{ii}=0, \quad i\in[d], \label{mip_adj_BS_eqn1} \\
        & -0.1a_{ij}\leq c_{ij}\leq a_{ij}, \quad i,j\in[d],\ i\neq j, \label{mip_adj_BS_eqn2} \\
        & \sum_{i,j=1}^d a_{ij}\leq s. \label{mip_adj_BS_eqn3}
    \end{align}
    The response is $Y_{i,t}-\nu_{g_i}Y_{i,t-1}$, and the regressors are the lagged observations $Y_{j,t-1}$. The coefficients $c_{ij}$ select the network support without imposing coefficient homogeneity in this step. Step 4 estimates the GNAR groups and parameters on the selected network. Remark~\ref{remark_degree_normalized_update} gives an alternative formulation that also imposes degree normalization during network estimation.
    \item[\textit{Step 4. Group and parameter update:}] We update parameters and groups as in Step 2 by using the network $(a_{ij})_{i,j\in[d]}$ obtained in Step 3.
    \item[\textit{Step 5. Iteration:}] We repeat Steps 3--4, retaining a proposed update when it sufficiently reduces the residual sum of squares. The procedure stops when a proposal is not accepted or the iteration limit is reached.
\end{steps}
\noindent We use the popular optimization software Gurobi \citep{gurobi2021} for the numerical implementation of the steps above.

\begin{remark}\label{remark_degree_normalized_update}
    For given parameters $\phi_R, \nu_R$ and group memberships $\mathcal{G}$, we can also use the following MIP to get an updated estimate of the network:
    \begin{align}\label{MIO_adj_update}
        \argmin_{\substack{A\in\{0,1\}^{d\times d}, C\in[0,1]^{d\times d}\\ \xi\in[0, 1]^d, z\in\{0,1\}^d}} \sum_{t=1}^T &\sum_{i=1}^d \left( Y_{i,t}-\nu_{g_i}Y_{i,t-1}-\sum_{j=1}^d c_{ij}\phi_{g_ig_j}Y_{j,t-1} \right)^2\\ 
        \text{s.t.} \quad & a_{ii}=0, \quad i\in[d], \label{mip_adj_eqn1} \\
        & 0\leq c_{ij}\leq a_{ij}, \quad i, j\in[d], \label{mip_adj_eqn2} \\
        & -M(1-a_{ij})\leq c_{ij}-\xi_i\leq M(1-a_{ij}), \quad i, j\in[d], \label{mip_adj_eqn3} \\ 
        & \sum_{j=1}^d c_{ij} = z_i, \quad i\in[d], \label{mip_adj_eqn4} \\
        & z_i\leq\sum_{j=1}^da_{ij}\leq(d-1)z_i, \quad i\in[d], \label{mip_adj_eqn5} \\
        & \sum_{i,j=1}^d a_{ij}\leq s \label{mip_adj_eqn6}.
    \end{align}
    To understand \eqref{MIO_adj_update}--\eqref{mip_adj_eqn6}, observe the following: the binary variables $a_{ij}$ indicate the presence or absence of a directed edge $i\to j$, with the constraint \eqref{mip_adj_eqn1} preventing self-loops. The variables $c_{ij}$ play the role of $\frac{a_{ij}}{n_i}$ in the GNAR model off-diagonal coefficients. The constraints \eqref{mip_adj_eqn2} and \eqref{mip_adj_eqn3} ensure that $c_{ij}=0$ whenever $a_{ij}=0$, and $c_{ij}=\xi_i$ whenever $a_{ij}=1$, which together with \eqref{mip_adj_eqn4} yields $c_{ij}=\frac{a_{ij}}{n_i}$. The binary variable $z_i$ indicates whether node $i$ has at least one outgoing edge: constraint \eqref{mip_adj_eqn5} enforces $z_i=1$ if, and only if, $n_i=\sum_{j=1}^da_{ij}\geq1$. When $z_i=1$, constraints \eqref{mip_adj_eqn2}--\eqref{mip_adj_eqn4} imply that $c_{ij}=\xi_i$ for all $j$ such that $a_{ij}=1$ and that $\sum_{j=1}^dc_{ij}=1$, yielding $\xi_i=\frac{1}{n_i}$. When $z_i=0$, all $a_{ij}$ and $c_{ij}$ are forced to zero, corresponding to an isolated node. The constraint \eqref{mip_adj_eqn6} ensures sparsity of the fitted network. The constant $M$ is chosen large enough so that all big-$M$ constraints become automatically satisfied when the corresponding binary variables are zero. The numerical studies in Section~\ref{S.NumericalStudies} use the network update in \eqref{MIO_adj_update_BS}--\eqref{mip_adj_BS_eqn3}. The alternative formulation \eqref{MIO_adj_update}--\eqref{mip_adj_eqn6} is included for completeness and is not used in the numerical studies.
\end{remark}

The steps above implement \eqref{fusion_estimator_regression} in an iterative manner. We can also adapt their ideas to formulate \eqref{fusion_estimator_regression} as a single MIP:

\begin{align}\label{MIP_combined}
    \argmin_{\substack{
    A\in\{0,1\}^{d\times d}, \Omega\in\{0,1\}^{d\times K},\\
    \phi_R\in\mathbb{R}^{K^2}, \nu_R\in\mathbb{R}^K, B\in\mathbb{R}^{d\times d},\\ C\in[0,1]^{d\times d},\ z\in\{0,1\}^d,\, \xi\in[0, 1]^d
    }}
    & \sum_{t=1}^T\sum_{i=1}^d \left( Y_{i,t}-\sum_{j=1}^d b_{ij}\,Y_{j,t-1} \right)^2 \\[2pt]
    \text{s.t.}\quad
    & a_{ii}=0, \qquad i\in[d], \label{mip_full_eqn1} \\[2pt]
    & \omega_{ik}\in\{0, 1\}, \quad\sum_{k=1}^K\omega_{ik}=1, \quad i\in[d], k\in[K], \label{mip_full_eqn2} \\[2pt]
    & \sum_{i,j=1}^d a_{ij}\leq s, \label{mip_full_eqn3} \\[2pt]
    & -M\,a_{ij}\ \leq b_{ij}\ \leq M\,a_{ij}, \qquad i,j\in[d], i\neq j, \label{mip_full_eqn4} \\[2pt]
    & 0\leq c_{ij}\leq a_{ij}, \qquad i,j\in[d], \label{mip_full_eqn5} \\[2pt]
    & -M(1-a_{ij}) \leq c_{ij}-\xi_i \leq M(1-a_{ij}), \qquad i,j\in[d], \label{mip_full_eqn6} \\
    & \sum_{j=1}^d c_{ij}=z_i, \qquad i\in[d], \label{mip_full_eqn7} \\
    & z_i\leq\sum_{j=1}^d a_{ij}\leq (d-1) z_i, \qquad i\in[d], \label{mip_full_eqn8} \\
    & -M(1-\omega_{ik})\leq b_{ii}-\nu_k\ \leq M(1-\omega_{ik}), \quad i\in[d], k\in[K], \label{mip_full_eqn9} \\[2pt]
    & -M\left(3-\omega_{ik}-\omega_{jl}-a_{ij}\right)\leq b_{ij}-\phi_{kl}\,c_{ij}\ \leq M\left(3-\omega_{ik}-\omega_{jl}-a_{ij}\right), \label{mip_full_eqn10} \\ &\hspace{59mm} i,j\in[d],\ i\neq j,\ k,l\in[K]. \nonumber
\end{align}
To see how the MIP \eqref{MIP_combined}--\eqref{mip_full_eqn10} encodes the fusion estimator \eqref{fusion_estimator_regression}, note the following: \eqref{mip_full_eqn1} prevents self-loops, while \eqref{mip_full_eqn2} assigns each node to a unique group; \eqref{mip_full_eqn3} enforces sparsity and \eqref{mip_full_eqn4} makes $b_{ij}$ zero when there is no edge $i\to j$; constraints \eqref{mip_full_eqn5}--\eqref{mip_full_eqn8} introduce auxiliary variables $c_{ij}$, $\xi_i$, and $z_i$ to encode degree normalization while allowing for isolated nodes. The role of the binary variable $z_i$ in \eqref{mip_full_eqn7}--\eqref{mip_full_eqn8} is the same as in Remark~\ref{remark_degree_normalized_update}. Finally, constraint \eqref{mip_full_eqn9} enforces the diagonal constraint $b_{ii}=\nu_k$ whenever $g_i=k$, while constraint \eqref{mip_full_eqn10} enforces the off-diagonal constraint $b_{ij}=\frac{\phi_{kl}}{n_i}$ whenever $g_i=k$, $g_j=l$, and $a_{ij}=1$. The constant $M$ is chosen large enough so that all big-$M$ constraints are satisfied when the corresponding binary variables are zero.

The MIP \eqref{MIP_combined}--\eqref{mip_full_eqn10} has $3d^2+(K+2)d+K^2+K$ variables, making it computationally prohibitive even for moderate $d$ and modern optimization solvers. The main difficulty, however, comes from \eqref{MIP_combined}--\eqref{mip_full_eqn10} being a mixed integer quadratically constrained program (MIQCP) due to the bilinear term $\phi_{kl}c_{ij}$ in \eqref{mip_full_eqn10}, making the feasible region nonconvex. Even though modern solvers like Gurobi can in principle handle MIQCPs, their performance deteriorates rapidly in high dimensions and in the presence of many binary variables. For this reason, we conduct our implementation via the iterative procedure in Steps 1--5.

\begin{remark}\label{remark_MIP_convergence}
    The procedure in Steps 1--5 alternates between a network update and a joint update of the groups and parameters, each formulated as a MIP. In the numerical implementation, a time limit may terminate a subproblem before optimality is certified. The acceptance rule in Step 5 makes the retained residual sums of squares nonincreasing, but it does not establish convergence of the estimates or certify a coordinatewise or global optimum. Standard convergence results for continuous block coordinate descent \citep{tseng2001convergence, razaviyayn2013unified, beck2013convergence} and purely discrete block methods \citep{jager2020blockwise} do not directly cover these mixed discrete--continuous updates.
\end{remark}

\section{Numerical studies}\label{S.NumericalStudies}
We assess the finite-sample performance of the method proposed in Section~\ref{S.Implementation} in simulations with varying network and group structures, and illustrate its use with an application to stock-index realized volatilities.

\subsection{Simulations}\label{SS.Simulations}
In the simulations, we compare our method with a least-squares (LS) approach based on \cite{zhu2023simultaneous}, where the network is assumed to be known. In our setting, we first obtain an initial coefficient matrix $\widehat B^{(0)}$ using SIS, BS or AL, as described in Section~\ref{S.Implementation}, and determine the corresponding network from its off-diagonal support. We then obtain initial group labels by applying the clustering procedure in Step~1 below to $\widehat B^{(0)}$. Given these labels and the estimated network, we fit the GNAR model by least squares, as described in Step~2, obtaining a fitted coefficient matrix $\widehat B^{(1)}$. Finally, we update the group labels by applying Step~1 to $\widehat B^{(1)}$. The estimated network remains fixed throughout this procedure. The group update and parameter estimation are described as follows:
\begin{enumerate}
    \item \textit{Group label estimation:} Given a coefficient matrix $\widehat B=(\widehat b_{ij})$, we construct the following features for each node:
        \begin{enumerate}
        \item Individual momentum parameters $\widehat{\nu}_i=\widehat b_{ii}$, $i\in[d]$.
        \item Individual fixed-effect estimates $\widehat f_1, \ldots, \widehat f_d$ with
        $$ \widehat f_i=\overline Y_i-\sum_{j\ne i}\widehat b_{ij}\overline Y_{j,\text{lag}}-\widehat\nu_i\overline Y_{i,\text{lag}},$$
        where $\overline Y_i$ and $\overline Y_{i,\text{lag}}$ are the response and lagged sample means, respectively.
        \item Network effects $\widetilde b_{(i)}^{\text{net}}=(\widetilde b_{i1},\dots,\widetilde b_{iK^2})'$, $i\in[d]$, calculated by
        $$\widetilde b_{il}=\frac{\sum_{j\in\mathcal I_{il}}\widehat b_{ij}}{|\mathcal I_{il}|},\qquad l\in[K^2],$$
        where $\mathcal I_{il}=\{j:\widehat b_{ij}\ne0,\ r_{ij}=l\}$ and $r_{ij}\in[K^2]$ are obtained by applying $k$-means clustering with $K^2$ clusters on the real line to the nonzero entries of $\widehat B$. An empty average is set to zero; these features are omitted if there are at most $K^2$ distinct nonzero entries.
    \end{enumerate}
    We combine the above features $(\widehat\nu_i,\widehat f_i,\widetilde b_{(i)}^{\text{net}})$, $i\in[d]$, and cluster them into $K$ groups to obtain the estimated group labels. The original LS algorithm of \cite{zhu2023simultaneous} applies separate clusterings to the three features; here we use them jointly.
    \item \textit{Parameter estimation:} For a fixed group structure, we then estimate the GNAR model parameters, $\phi_R$ and $\nu_R$. Using centered observations and the $T-1$ available lag pairs, the objective function of the optimization problem is written as
    {{\begin{align*}
        &\sum_{t=2}^T\sum_{i=1}^d\left( Y_{it}-\nu_{g_i}Y_{i,t-1}-\sum_{j=1}^dc_{ij}\phi_{g_ig_j}Y_{j,t-1} \right)^2 \\[5pt] &\hspace{5mm}=
        \sum_{k=1}^K\sum_{t=2}^T\sum_{i=1}^d\left( Y_{it}-\nu_{k}Y_{i,t-1}-\sum_{j=1}^dc_{ij}\phi_{kg_j}Y_{j,t-1} \right)^21_{\{g_i=k\}} \\[5pt] &\hspace{5mm}=
        \sum_{k=1}^K\sum_{t=2}^T\sum_{i=1}^d\left( Y_{it}-\nu_{k}Y_{i,t-1}-\sum_{j=1}^d\sum_{l=1}^Kc_{ij}\phi_{kl}Y_{j,t-1}1(g_j=l) \right)^21_{\{g_i=k\}} \\[5pt] &\hspace{5mm}=
        \sum_{k=1}^K\sum_{t=2}^T\sum_{i=1}^d\left( Y_{it}-\mathcal{X}'_{i(t-1)}\beta_k \right)^21_{\{g_i=k\}},
    \end{align*}}}
    where 
    \[ \mathcal{X}_{i(t-1)}=\left(\widetilde{Y}_{i(t-1), 1},\dots,\widetilde{Y}_{i(t-1), K}, Y_{i(t-1)} \right)'\in\mathbb{R}^{K+1} \quad\text{and}\quad \beta_k=(\phi'_k, \nu_k)'\in\mathbb{R}^{K+1}, \]
    for 
    \[ \widetilde{Y}_{i(t-1), l}=\sum_{j=1}^d c_{ij}Y_{j,t-1}1(g_j=l) \quad\text{and}\quad \phi_k=(\phi_{k1},\dots,\phi_{kK})', \quad k, l\in[K]. \]
    The idea now is that for a given group membership vector $\mathcal{G}=(g_1,\dots,g_d)'$, the parameters $\beta_1,\dots,\beta_K$ can be estimated separately using the least squares estimator
    \[ \widehat{\beta}_k=X_k^{\dagger} Y_k, \quad k\in[K], \]
    where 
    \[ X_k = \Big[ \mathcal{X}'_{i(t-1)}:\, g_i=k,\ 2\leq t\leq T \Big] \quad\text{and}\quad Y_k=\Big[ Y_{it}:\, g_i=k,\ 2\leq t\leq T \Big] \]
    are the stacked design matrix and stacked response vector, respectively, corresponding to group $k\in[K]$. Here $X_k^{\dagger}$ denotes the Moore--Penrose inverse, which yields the minimum-norm solution if the design is rank deficient. The LS coefficients are unconstrained.
\end{enumerate}

We compare six methods based on estimated networks and an oracle benchmark. The LS fits on the SIS, BS and AL initial networks are denoted by \texttt{SIS-LS}, \texttt{BS-LS}, and \texttt{AL-LS}. Applying the iterative MIP procedure in Section~\ref{S.Implementation} gives \texttt{SIS-MIP-it}, \texttt{BS-MIP-it}, and \texttt{AL-MIP-it}, respectively. We also report \texttt{Oracle-MIP}, which is supplied with the true adjacency matrix but estimates both the group labels and GNAR coefficients by MIP. It provides a benchmark for estimation with a known network.

The data generation models are GNAR(1) models with dimension fixed at $d = 50$, but a variety of network and group configurations are considered. The network adjacency matrix $A = (a_{ij})_{i,j\in[d]}$ is generated from a stochastic block model with two communities: nodes $1,\dots,d/2$ are assigned to community 1 and nodes $d/2+1,\dots,d$ to community 2. Conditionally on these community memberships, edges are drawn independently with probabilities specified by a $2\times 2$ block probability matrix $\mathcal B$. Eight such matrices are considered here. The first four correspond to relatively less sparse networks,
\[ \mathcal B_1=\begin{pmatrix} 0.5 & 0.1 \\ 0.1 & 0.2 \end{pmatrix}, \quad \mathcal B_2=\begin{pmatrix} 0.5 & 0.1 \\ 0.1 & 0.4 \end{pmatrix},
\quad  \mathcal B_3=\begin{pmatrix} 0.5 & 0.1 \\ 0.1 & 0.6 \end{pmatrix},
\quad \mathcal B_4=\begin{pmatrix} 0.5 & 0.1 \\ 0.1 & 0.8 \end{pmatrix}, \]
and we refer to these as \textit{less sparse} settings. To examine sparser networks, we also consider
\[
\mathcal B_5 = \begin{pmatrix} 0.2 & 0.05 \\ 0.05 & 0.1 \end{pmatrix},
\quad  \mathcal B_6 = \begin{pmatrix} 0.15 & 0.05 \\ 0.05 & 0.1 \end{pmatrix},
\quad  \mathcal B_7 = \begin{pmatrix} 0.1 & 0.05 \\ 0.05 & 0.1 \end{pmatrix},
\quad  \mathcal B_8 = \begin{pmatrix} 0.05 & 0.05 \\ 0.05 & 0.1 \end{pmatrix},
\]
which define increasingly sparse regimes.

The group structure is specified in two ways. In the first scenario, groups are perfectly aligned with communities: nodes $1,\dots,d/2$ form group 1 and nodes $d/2+1,\dots,d$ form group 2. In the second scenario, we deliberately misalign groups and communities to assess how this affects group detection. In this case, group 1 consists of nodes
\[ \{1,\dots, [d/3]\}\cup\{[5d/6]+1,\dots,d\}, \]
while group 2 consists of nodes
\[ \{[d/3]+1,\dots,[5d/6]\}. \]
The GNAR(1) process is generated with true parameter vector
\[ \beta_R^*=(0.7, 0.2, 0.2, 0.5, 0.10, 0.25), \]
and i.i.d. innovations $\varepsilon_t \sim \mathcal{N}(0, I_d)$. We consider three sample sizes, $T\in\{40, 100, 300\}$, which we interpret as challenging, small and moderate samples, respectively.

To evaluate performance, we report four accuracy measures.
First, we assess community recovery. The community structure is estimated by applying the blockbuster algorithm of \citet{gudhmundsson2021detecting} to the estimated GNAR(1) coefficient matrix $\widehat B$. Denoting by $c_i^*\in[K]$ and $\widehat c_i\in[K]$ the true and estimated community labels of node $i$, respectively, the community misclassification rate (after optimal label matching by permutation) is defined as
\[ \mathrm{MCR}_{\mathrm{comm}}=\frac{1}{d}\sum_{i=1}^d1_{\{c_i^*\ne\widehat c_i\}}. \]
Second, we analogously evaluate group recovery. Letting $g_i^*$ and $\widehat g_i$ denote the true and estimated group labels after optimal label matching, respectively, the group misclassification rate is given by
\[ \mathrm{MCR}_{\mathrm{group}}=\frac{1}{d}\sum_{i=1}^d1_{\{g_i^*\ne\widehat g_i\}}. \]
Third, we measure the accuracy of network recovery via the Hamming distance between the true adjacency matrix $A=(a_{ij})$ and its estimate $\widehat A=(\widehat a_{ij})$, namely,
\[ H(A,\widehat A)=\frac{1}{d^2}\sum_{i,j=1}^d(a_{ij}-\widehat a_{ij})^2, \]
which is the number of edge disagreements divided by $d^2$ when $a_{ij},\widehat a_{ij}\in\{0,1\}$. Finally, we quantify the parameter estimation error by
\[ L_\beta=\min_{\pi\in\Pi_K}\|\beta_R^*-P_\pi\widehat\beta_R\|_2, \]
where $\Pi_K$ is the set of label permutations and $P_\pi$ permutes both group indices of $\widehat\phi$ and the entries of $\widehat\nu$ accordingly. This error is minimized over label permutations independently of the matching used for group recovery.

We implement the MIP procedures using Gurobi v11.0.3, with a time limit of 200 seconds for each optimization and at most two refinement iterations. For the network updates in these simulations, we retain only the diagonal of the quadratic coefficient matrix in \eqref{MIO_adj_update_BS}. The subsequent group and parameter updates and the acceptance rule use the full residual sum of squares. All reported measures are averages over 100 independent replications per configuration. In each replication, we keep $\beta_R^*$ fixed, generate a new network and the corresponding GNAR coefficient matrix, and draw independent innovations. SIS and BS use the realized number of true edges, $s^*=\sum_{i\ne j}a_{ij}$, to set their initial network budgets. AL selects its penalty by five-fold cross-validation without using $s^*$. Network refinement uses the upper edge budget $s^*+0.1d$. Tables~\ref{t:group-less sparse}--\ref{t:community-sparse} separate the results by network sparsity and the alignment between communities and groups.

The gains are clearest in group recovery. The iterative procedures reduce group misclassification relative to their respective LS baselines in 136 of the 144 method--configuration comparisons. Averaged across initial methods and designs, the group error decreases from $0.3872$ to $0.3125$.
In the aligned designs of Tables~\ref{t:group-less sparse}--\ref{t:group-sparse}, all three iterative procedures improve on their LS baselines in every configuration. The gains are especially pronounced in the less sparse designs at $T=300$. Under $\mathcal B_4$, for example, the group error decreases from $0.184$ to $0.033$ for BS and from $0.418$ to $0.042$ for AL. The sample-size effect is also substantial. In this setting, the error of \texttt{BS-MIP-it} falls from $0.350$ at $T=40$ to $0.196$ at $T=100$ and $0.033$ at $T=300$. In the sparser aligned designs, AL reduces the group error from $0.392$ to $0.165$ under $\mathcal B_5$ at $T=300$.

Tables~\ref{t:community-less sparse}--\ref{t:community-sparse} show that the benefits extend to designs in which communities and groups differ. In the less sparse designs of Table~\ref{t:community-less sparse}, AL improves group recovery in all twelve configurations. Under $\mathcal B_4$ at $T=300$, its group error decreases from $0.436$ to $0.117$, while the BS error decreases from $0.181$ to $0.120$. The eight exceptions to the overall improvement pattern occur in this table, reflecting the remaining dependence on the initial method and design.
In the sparser misaligned designs of Table~\ref{t:community-sparse}, all three iterative procedures improve group recovery in every configuration. Averaging across the methods and configurations in this table, the error decreases from $0.4222$ to $0.3909$. The improvement is smaller than in the aligned designs, and substantial classification error remains. At $T=300$, for example, AL reduces the group error from $0.427$ to $0.332$ under $\mathcal B_5$.

The oracle comparison illustrates the remaining cost of estimating the network. At $T=300$, its mean group error across the four connectivity settings is $0.050$ in Table~\ref{t:group-less sparse}, compared with $0.056$--$0.065$ for the iterative procedures. In the sparse designs of Tables~\ref{t:group-sparse} and~\ref{t:community-sparse}, the corresponding oracle means are $0.005$ and $0.004$, compared with $0.244$--$0.258$ and $0.327$--$0.341$. These larger gaps are consistent with network estimation remaining an important limitation under sparsity.

Refinement also reduces the differences in mean group error across initial network methods. The range across SIS, BS and AL, averaged over the 48 designs, decreases from $0.0886$ for LS to $0.0121$ for the iterative procedures. This range narrows in all 24 less sparse designs and in 15 of the 16 designs at $T=300$. Thus, group recovery becomes less sensitive to the initial network method. AL is particularly consistent. Its initial network is selected by cross-validation without the true edge count, and its final group error improves on the LS baseline in all 48 designs, with the average falling from $0.4366$ to $0.3121$. The average absolute difference between the BS and AL group errors decreases from $0.0744$ to $0.0074$.

The sample-size effect is also consistent. Every iterative procedure has a smaller group error at $T=300$ than at $T=40$ under each connectivity setting, and 47 of the 48 sequences decrease at both sample-size increments. The label-matched coefficient error also decreases in 124 of the 144 comparisons, with its overall mean falling from $0.632$ to $0.497$. Community and edge recovery show a more mixed pattern across methods and designs.

Iterative MIP refinement improves group recovery and generally reduces sensitivity to the initial network method across a broad range of designs. The gains are particularly consistent under AL initialization, for which the initial network is selected without knowledge of the true edge count. These benefits extend to designs in which coefficient groups differ from network communities. Larger samples yield more accurate group estimates for all three initial methods.

\newgeometry{left=12mm,right=12mm,top=10mm,bottom=10mm,bindingoffset=0pt,ignorehead,ignorefoot}
\setlength{\footskip}{5mm}
\begin{landscape}
\begin{table}[p]
\centering
\footnotesize
\setlength{\tabcolsep}{6.5pt}
\renewcommand{\arraystretch}{1.2}
\begin{tabular}{cc|ccccccc|ccccccc}
\hline
\multirow{2}{*}{$T$} & \multirow{2}{*}{Connectivity} & \multicolumn{7}{c|}{Community detection error $\mathrm{MCR}_{\mathrm{comm}}$} & \multicolumn{7}{c}{Group detection error $\mathrm{MCR}_{\mathrm{group}}$} \\
 & & \texttt{Oracle-MIP} & \texttt{SIS-LS} & \texttt{BS-LS} & \texttt{AL-LS} & \texttt{SIS-MIP-it} & \texttt{BS-MIP-it} & \texttt{AL-MIP-it} & \texttt{Oracle-MIP} & \texttt{SIS-LS} & \texttt{BS-LS} & \texttt{AL-LS} & \texttt{SIS-MIP-it} & \texttt{BS-MIP-it} & \texttt{AL-MIP-it} \\ \hline
40 & $\mathcal B_{1}$ & 0.012 & 0.426 & 0.439 & 0.474 & 0.430 & 0.423 & 0.432 & 0.335 & 0.438 & 0.447 & 0.435 & 0.370 & 0.367 & 0.370 \\
 & $\mathcal B_{2}$ & 0.000 & 0.429 & 0.444 & 0.470 & 0.420 & 0.430 & 0.426 & 0.341 & 0.431 & 0.439 & 0.441 & 0.354 & 0.352 & 0.359 \\
 & $\mathcal B_{3}$ & 0.000 & 0.437 & 0.442 & 0.471 & 0.423 & 0.427 & 0.432 & 0.342 & 0.396 & 0.432 & 0.437 & 0.351 & 0.345 & 0.355 \\
 & $\mathcal B_{4}$ & 0.000 & 0.425 & 0.433 & 0.474 & 0.441 & 0.436 & 0.443 & 0.343 & 0.386 & 0.436 & 0.437 & 0.360 & 0.350 & 0.351 \\
\hline
100 & $\mathcal B_{1}$ & 0.010 & 0.397 & 0.442 & 0.455 & 0.400 & 0.410 & 0.402 & 0.195 & 0.398 & 0.296 & 0.441 & 0.287 & 0.277 & 0.279 \\
 & $\mathcal B_{2}$ & 0.000 & 0.407 & 0.435 & 0.458 & 0.405 & 0.413 & 0.416 & 0.219 & 0.379 & 0.290 & 0.442 & 0.264 & 0.248 & 0.264 \\
 & $\mathcal B_{3}$ & 0.000 & 0.392 & 0.439 & 0.462 & 0.391 & 0.409 & 0.408 & 0.235 & 0.363 & 0.293 & 0.445 & 0.221 & 0.208 & 0.227 \\
 & $\mathcal B_{4}$ & 0.000 & 0.393 & 0.431 & 0.453 & 0.395 & 0.403 & 0.402 & 0.228 & 0.336 & 0.299 & 0.438 & 0.219 & 0.196 & 0.210 \\
\hline
300 & $\mathcal B_{1}$ & 0.010 & 0.231 & 0.381 & 0.341 & 0.232 & 0.267 & 0.270 & 0.030 & 0.175 & 0.199 & 0.422 & 0.109 & 0.093 & 0.100 \\
 & $\mathcal B_{2}$ & 0.000 & 0.216 & 0.388 & 0.348 & 0.219 & 0.251 & 0.249 & 0.046 & 0.180 & 0.210 & 0.411 & 0.061 & 0.059 & 0.068 \\
 & $\mathcal B_{3}$ & 0.000 & 0.196 & 0.364 & 0.364 & 0.200 & 0.248 & 0.242 & 0.055 & 0.184 & 0.201 & 0.413 & 0.044 & 0.041 & 0.047 \\
 & $\mathcal B_{4}$ & 0.000 & 0.195 & 0.352 & 0.354 & 0.195 & 0.242 & 0.250 & 0.069 & 0.202 & 0.184 & 0.418 & 0.030 & 0.033 & 0.042 \\
\hline\hline
\multirow{2}{*}{$T$} & \multirow{2}{*}{Connectivity} & \multicolumn{7}{c|}{Adjacency Hamming error $H(A,\widehat A)$} & \multicolumn{7}{c}{Mean $\ell_2$ parameter error $L_\beta$} \\
 & & \texttt{Oracle-MIP} & \texttt{SIS-LS} & \texttt{BS-LS} & \texttt{AL-LS} & \texttt{SIS-MIP-it} & \texttt{BS-MIP-it} & \texttt{AL-MIP-it} & \texttt{Oracle-MIP} & \texttt{SIS-LS} & \texttt{BS-LS} & \texttt{AL-LS} & \texttt{SIS-MIP-it} & \texttt{BS-MIP-it} & \texttt{AL-MIP-it} \\ \hline
40 & $\mathcal B_{1}$ & 0.000 & 0.331 & 0.337 & 0.221 & 0.327 & 0.328 & 0.325 & 0.514 & 0.891 & 0.613 & 0.897 & 0.608 & 0.677 & 0.691 \\
 & $\mathcal B_{2}$ & 0.000 & 0.378 & 0.384 & 0.266 & 0.375 & 0.375 & 0.367 & 0.523 & 0.910 & 0.627 & 0.868 & 0.600 & 0.658 & 0.668 \\
 & $\mathcal B_{3}$ & 0.000 & 0.417 & 0.423 & 0.315 & 0.416 & 0.417 & 0.401 & 0.573 & 0.827 & 0.583 & 0.906 & 0.582 & 0.669 & 0.641 \\
 & $\mathcal B_{4}$ & 0.000 & 0.446 & 0.453 & 0.364 & 0.447 & 0.448 & 0.435 & 0.604 & 0.908 & 0.631 & 0.864 & 0.662 & 0.655 & 0.678 \\
\hline
100 & $\mathcal B_{1}$ & 0.000 & 0.312 & 0.328 & 0.219 & 0.312 & 0.312 & 0.307 & 0.323 & 0.587 & 0.484 & 0.763 & 0.477 & 0.430 & 0.472 \\
 & $\mathcal B_{2}$ & 0.000 & 0.363 & 0.379 & 0.267 & 0.363 & 0.364 & 0.357 & 0.407 & 0.592 & 0.486 & 0.783 & 0.460 & 0.440 & 0.469 \\
 & $\mathcal B_{3}$ & 0.000 & 0.401 & 0.418 & 0.314 & 0.401 & 0.405 & 0.397 & 0.415 & 0.611 & 0.420 & 0.836 & 0.463 & 0.409 & 0.450 \\
 & $\mathcal B_{4}$ & 0.000 & 0.429 & 0.445 & 0.361 & 0.429 & 0.434 & 0.428 & 0.452 & 0.667 & 0.442 & 0.790 & 0.522 & 0.489 & 0.516 \\
\hline
300 & $\mathcal B_{1}$ & 0.000 & 0.269 & 0.288 & 0.214 & 0.269 & 0.270 & 0.263 & 0.126 & 0.309 & 0.280 & 0.575 & 0.229 & 0.202 & 0.210 \\
 & $\mathcal B_{2}$ & 0.000 & 0.318 & 0.344 & 0.260 & 0.318 & 0.321 & 0.318 & 0.165 & 0.355 & 0.275 & 0.576 & 0.258 & 0.228 & 0.247 \\
 & $\mathcal B_{3}$ & 0.000 & 0.357 & 0.388 & 0.306 & 0.357 & 0.362 & 0.360 & 0.214 & 0.424 & 0.303 & 0.609 & 0.325 & 0.291 & 0.307 \\
 & $\mathcal B_{4}$ & 0.000 & 0.389 & 0.429 & 0.352 & 0.389 & 0.399 & 0.392 & 0.258 & 0.491 & 0.344 & 0.597 & 0.382 & 0.338 & 0.342 \\
\hline\hline
\end{tabular}
\caption{Less sparse networks with aligned community and group structure. Monte Carlo means over 100 independent replications; smaller values indicate more accurate recovery. Oracle-MIP uses the true network and estimates the groups and coefficients.}
\label{t:group-less sparse}
\end{table}
\end{landscape}

\begin{landscape}
\begin{table}[p]
\centering
\footnotesize
\setlength{\tabcolsep}{6.5pt}
\renewcommand{\arraystretch}{1.2}
\begin{tabular}{cc|ccccccc|ccccccc}
\hline
\multirow{2}{*}{$T$} & \multirow{2}{*}{Connectivity} & \multicolumn{7}{c|}{Community detection error $\mathrm{MCR}_{\mathrm{comm}}$} & \multicolumn{7}{c}{Group detection error $\mathrm{MCR}_{\mathrm{group}}$} \\
 & & \texttt{Oracle-MIP} & \texttt{SIS-LS} & \texttt{BS-LS} & \texttt{AL-LS} & \texttt{SIS-MIP-it} & \texttt{BS-MIP-it} & \texttt{AL-MIP-it} & \texttt{Oracle-MIP} & \texttt{SIS-LS} & \texttt{BS-LS} & \texttt{AL-LS} & \texttt{SIS-MIP-it} & \texttt{BS-MIP-it} & \texttt{AL-MIP-it} \\ \hline
40 & $\mathcal B_{5}$ & 0.192 & 0.427 & 0.441 & 0.455 & 0.405 & 0.400 & 0.403 & 0.318 & 0.447 & 0.437 & 0.442 & 0.413 & 0.405 & 0.396 \\
 & $\mathcal B_{6}$ & 0.240 & 0.422 & 0.436 & 0.451 & 0.404 & 0.407 & 0.402 & 0.297 & 0.444 & 0.442 & 0.443 & 0.412 & 0.408 & 0.416 \\
 & $\mathcal B_{7}$ & 0.322 & 0.424 & 0.438 & 0.438 & 0.416 & 0.414 & 0.411 & 0.278 & 0.448 & 0.446 & 0.440 & 0.425 & 0.424 & 0.424 \\
 & $\mathcal B_{8}$ & 0.429 & 0.440 & 0.435 & 0.435 & 0.428 & 0.422 & 0.427 & 0.298 & 0.448 & 0.453 & 0.447 & 0.427 & 0.424 & 0.420 \\
\hline
100 & $\mathcal B_{5}$ & 0.179 & 0.376 & 0.413 & 0.396 & 0.361 & 0.356 & 0.357 & 0.110 & 0.400 & 0.429 & 0.439 & 0.358 & 0.346 & 0.347 \\
 & $\mathcal B_{6}$ & 0.232 & 0.386 & 0.406 & 0.403 & 0.377 & 0.379 & 0.381 & 0.093 & 0.422 & 0.434 & 0.436 & 0.368 & 0.375 & 0.370 \\
 & $\mathcal B_{7}$ & 0.325 & 0.389 & 0.415 & 0.398 & 0.387 & 0.384 & 0.387 & 0.080 & 0.446 & 0.444 & 0.438 & 0.395 & 0.387 & 0.391 \\
 & $\mathcal B_{8}$ & 0.430 & 0.395 & 0.409 & 0.413 & 0.389 & 0.396 & 0.397 & 0.062 & 0.443 & 0.450 & 0.444 & 0.420 & 0.417 & 0.414 \\
\hline
300 & $\mathcal B_{5}$ & 0.200 & 0.219 & 0.282 & 0.287 & 0.226 & 0.232 & 0.252 & 0.007 & 0.313 & 0.320 & 0.392 & 0.208 & 0.199 & 0.165 \\
 & $\mathcal B_{6}$ & 0.245 & 0.217 & 0.291 & 0.305 & 0.225 & 0.259 & 0.256 & 0.005 & 0.350 & 0.372 & 0.421 & 0.217 & 0.204 & 0.202 \\
 & $\mathcal B_{7}$ & 0.300 & 0.269 & 0.329 & 0.339 & 0.272 & 0.302 & 0.304 & 0.004 & 0.399 & 0.406 & 0.422 & 0.280 & 0.286 & 0.263 \\
 & $\mathcal B_{8}$ & 0.436 & 0.354 & 0.370 & 0.396 & 0.349 & 0.364 & 0.373 & 0.005 & 0.401 & 0.408 & 0.440 & 0.326 & 0.338 & 0.346 \\
\hline\hline
\multirow{2}{*}{$T$} & \multirow{2}{*}{Connectivity} & \multicolumn{7}{c|}{Adjacency Hamming error $H(A,\widehat A)$} & \multicolumn{7}{c}{Mean $\ell_2$ parameter error $L_\beta$} \\
 & & \texttt{Oracle-MIP} & \texttt{SIS-LS} & \texttt{BS-LS} & \texttt{AL-LS} & \texttt{SIS-MIP-it} & \texttt{BS-MIP-it} & \texttt{AL-MIP-it} & \texttt{Oracle-MIP} & \texttt{SIS-LS} & \texttt{BS-LS} & \texttt{AL-LS} & \texttt{SIS-MIP-it} & \texttt{BS-MIP-it} & \texttt{AL-MIP-it} \\ \hline
40 & $\mathcal B_{5}$ & 0.000 & 0.161 & 0.167 & 0.103 & 0.153 & 0.153 & 0.153 & 0.442 & 0.741 & 0.756 & 0.788 & 0.775 & 0.791 & 0.776 \\
 & $\mathcal B_{6}$ & 0.000 & 0.141 & 0.146 & 0.091 & 0.133 & 0.133 & 0.133 & 0.389 & 0.747 & 0.822 & 0.775 & 0.774 & 0.792 & 0.821 \\
 & $\mathcal B_{7}$ & 0.000 & 0.121 & 0.125 & 0.082 & 0.115 & 0.115 & 0.115 & 0.351 & 0.777 & 0.747 & 0.714 & 0.799 & 0.804 & 0.815 \\
 & $\mathcal B_{8}$ & 0.000 & 0.101 & 0.103 & 0.073 & 0.097 & 0.097 & 0.097 & 0.369 & 0.846 & 0.779 & 0.687 & 0.817 & 0.817 & 0.806 \\
\hline
100 & $\mathcal B_{5}$ & 0.000 & 0.142 & 0.149 & 0.107 & 0.139 & 0.139 & 0.136 & 0.146 & 0.540 & 0.577 & 0.597 & 0.423 & 0.437 & 0.462 \\
 & $\mathcal B_{6}$ & 0.000 & 0.124 & 0.129 & 0.097 & 0.120 & 0.120 & 0.117 & 0.126 & 0.576 & 0.601 & 0.559 & 0.435 & 0.488 & 0.484 \\
 & $\mathcal B_{7}$ & 0.000 & 0.106 & 0.109 & 0.089 & 0.102 & 0.102 & 0.099 & 0.110 & 0.553 & 0.591 & 0.552 & 0.439 & 0.460 & 0.464 \\
 & $\mathcal B_{8}$ & 0.000 & 0.088 & 0.089 & 0.077 & 0.086 & 0.086 & 0.082 & 0.099 & 0.692 & 0.676 & 0.560 & 0.548 & 0.572 & 0.502 \\
\hline
300 & $\mathcal B_{5}$ & 0.000 & 0.103 & 0.106 & 0.123 & 0.103 & 0.103 & 0.106 & 0.060 & 0.383 & 0.416 & 0.432 & 0.252 & 0.241 & 0.219 \\
 & $\mathcal B_{6}$ & 0.000 & 0.090 & 0.091 & 0.118 & 0.090 & 0.090 & 0.096 & 0.052 & 0.440 & 0.427 & 0.456 & 0.241 & 0.248 & 0.230 \\
 & $\mathcal B_{7}$ & 0.000 & 0.075 & 0.074 & 0.102 & 0.075 & 0.074 & 0.081 & 0.047 & 0.498 & 0.507 & 0.459 & 0.283 & 0.329 & 0.312 \\
 & $\mathcal B_{8}$ & 0.000 & 0.066 & 0.064 & 0.092 & 0.066 & 0.064 & 0.077 & 0.042 & 0.499 & 0.531 & 0.500 & 0.339 & 0.391 & 0.388 \\
\hline\hline
\end{tabular}
\caption{Sparse networks with aligned community and group structure. Monte Carlo means over 100 independent replications; smaller values indicate more accurate recovery. Oracle-MIP uses the true network and estimates the groups and coefficients.}
\label{t:group-sparse}
\end{table}
\end{landscape}

\begin{landscape}
\begin{table}[p]
\centering
\footnotesize
\setlength{\tabcolsep}{6.5pt}
\renewcommand{\arraystretch}{1.2}
\begin{tabular}{cc|ccccccc|ccccccc}
\hline
\multirow{2}{*}{$T$} & \multirow{2}{*}{Connectivity} & \multicolumn{7}{c|}{Community detection error $\mathrm{MCR}_{\mathrm{comm}}$} & \multicolumn{7}{c}{Group detection error $\mathrm{MCR}_{\mathrm{group}}$} \\
 & & \texttt{Oracle-MIP} & \texttt{SIS-LS} & \texttt{BS-LS} & \texttt{AL-LS} & \texttt{SIS-MIP-it} & \texttt{BS-MIP-it} & \texttt{AL-MIP-it} & \texttt{Oracle-MIP} & \texttt{SIS-LS} & \texttt{BS-LS} & \texttt{AL-LS} & \texttt{SIS-MIP-it} & \texttt{BS-MIP-it} & \texttt{AL-MIP-it} \\ \hline
40 & $\mathcal B_{1}$ & 0.010 & 0.439 & 0.435 & 0.475 & 0.438 & 0.440 & 0.441 & 0.336 & 0.434 & 0.451 & 0.446 & 0.402 & 0.401 & 0.402 \\
 & $\mathcal B_{2}$ & 0.000 & 0.445 & 0.447 & 0.477 & 0.444 & 0.438 & 0.441 & 0.327 & 0.425 & 0.437 & 0.441 & 0.408 & 0.396 & 0.396 \\
 & $\mathcal B_{3}$ & 0.000 & 0.437 & 0.447 & 0.472 & 0.447 & 0.447 & 0.437 & 0.327 & 0.390 & 0.433 & 0.442 & 0.380 & 0.380 & 0.377 \\
 & $\mathcal B_{4}$ & 0.000 & 0.438 & 0.450 & 0.472 & 0.445 & 0.441 & 0.436 & 0.325 & 0.356 & 0.431 & 0.450 & 0.378 & 0.370 & 0.369 \\
\hline
100 & $\mathcal B_{1}$ & 0.009 & 0.446 & 0.447 & 0.472 & 0.446 & 0.444 & 0.439 & 0.180 & 0.409 & 0.306 & 0.443 & 0.366 & 0.352 & 0.355 \\
 & $\mathcal B_{2}$ & 0.000 & 0.431 & 0.436 & 0.468 & 0.432 & 0.433 & 0.435 & 0.204 & 0.350 & 0.300 & 0.448 & 0.346 & 0.342 & 0.345 \\
 & $\mathcal B_{3}$ & 0.000 & 0.435 & 0.442 & 0.474 & 0.436 & 0.437 & 0.432 & 0.207 & 0.289 & 0.290 & 0.441 & 0.303 & 0.304 & 0.316 \\
 & $\mathcal B_{4}$ & 0.000 & 0.444 & 0.435 & 0.472 & 0.443 & 0.446 & 0.440 & 0.207 & 0.270 & 0.293 & 0.442 & 0.291 & 0.285 & 0.283 \\
\hline
300 & $\mathcal B_{1}$ & 0.010 & 0.409 & 0.424 & 0.436 & 0.407 & 0.413 & 0.411 & 0.019 & 0.177 & 0.224 & 0.424 & 0.187 & 0.197 & 0.224 \\
 & $\mathcal B_{2}$ & 0.000 & 0.400 & 0.435 & 0.447 & 0.399 & 0.416 & 0.412 & 0.034 & 0.155 & 0.197 & 0.443 & 0.165 & 0.151 & 0.157 \\
 & $\mathcal B_{3}$ & 0.000 & 0.403 & 0.421 & 0.457 & 0.403 & 0.410 & 0.404 & 0.039 & 0.149 & 0.188 & 0.438 & 0.142 & 0.135 & 0.131 \\
 & $\mathcal B_{4}$ & 0.000 & 0.418 & 0.420 & 0.460 & 0.418 & 0.415 & 0.417 & 0.040 & 0.145 & 0.181 & 0.436 & 0.116 & 0.120 & 0.117 \\
\hline\hline
\multirow{2}{*}{$T$} & \multirow{2}{*}{Connectivity} & \multicolumn{7}{c|}{Adjacency Hamming error $H(A,\widehat A)$} & \multicolumn{7}{c}{Mean $\ell_2$ parameter error $L_\beta$} \\
 & & \texttt{Oracle-MIP} & \texttt{SIS-LS} & \texttt{BS-LS} & \texttt{AL-LS} & \texttt{SIS-MIP-it} & \texttt{BS-MIP-it} & \texttt{AL-MIP-it} & \texttt{Oracle-MIP} & \texttt{SIS-LS} & \texttt{BS-LS} & \texttt{AL-LS} & \texttt{SIS-MIP-it} & \texttt{BS-MIP-it} & \texttt{AL-MIP-it} \\ \hline
40 & $\mathcal B_{1}$ & 0.000 & 0.334 & 0.337 & 0.220 & 0.331 & 0.332 & 0.328 & 0.499 & 0.842 & 0.711 & 0.953 & 0.613 & 0.688 & 0.661 \\
 & $\mathcal B_{2}$ & 0.000 & 0.384 & 0.386 & 0.268 & 0.383 & 0.383 & 0.373 & 0.520 & 0.890 & 0.663 & 0.935 & 0.611 & 0.660 & 0.681 \\
 & $\mathcal B_{3}$ & 0.000 & 0.423 & 0.427 & 0.316 & 0.423 & 0.423 & 0.406 & 0.491 & 0.852 & 0.643 & 0.949 & 0.554 & 0.619 & 0.594 \\
 & $\mathcal B_{4}$ & 0.000 & 0.452 & 0.454 & 0.363 & 0.452 & 0.453 & 0.437 & 0.528 & 0.760 & 0.625 & 0.947 & 0.596 & 0.647 & 0.622 \\
\hline
100 & $\mathcal B_{1}$ & 0.000 & 0.325 & 0.333 & 0.220 & 0.324 & 0.325 & 0.314 & 0.244 & 0.562 & 0.630 & 0.801 & 0.470 & 0.505 & 0.481 \\
 & $\mathcal B_{2}$ & 0.000 & 0.373 & 0.381 & 0.266 & 0.373 & 0.374 & 0.365 & 0.294 & 0.548 & 0.618 & 0.862 & 0.468 & 0.462 & 0.474 \\
 & $\mathcal B_{3}$ & 0.000 & 0.415 & 0.420 & 0.314 & 0.416 & 0.417 & 0.410 & 0.309 & 0.535 & 0.619 & 0.857 & 0.454 & 0.461 & 0.500 \\
 & $\mathcal B_{4}$ & 0.000 & 0.446 & 0.447 & 0.361 & 0.446 & 0.447 & 0.438 & 0.327 & 0.511 & 0.606 & 0.896 & 0.433 & 0.423 & 0.461 \\
\hline
300 & $\mathcal B_{1}$ & 0.000 & 0.295 & 0.302 & 0.218 & 0.294 & 0.296 & 0.263 & 0.077 & 0.367 & 0.421 & 0.657 & 0.274 & 0.257 & 0.378 \\
 & $\mathcal B_{2}$ & 0.000 & 0.347 & 0.356 & 0.263 & 0.347 & 0.349 & 0.344 & 0.109 & 0.349 & 0.391 & 0.780 & 0.260 & 0.249 & 0.272 \\
 & $\mathcal B_{3}$ & 0.000 & 0.392 & 0.402 & 0.313 & 0.392 & 0.394 & 0.391 & 0.129 & 0.348 & 0.386 & 0.785 & 0.268 & 0.254 & 0.261 \\
 & $\mathcal B_{4}$ & 0.000 & 0.428 & 0.434 & 0.361 & 0.428 & 0.430 & 0.424 & 0.131 & 0.330 & 0.370 & 0.798 & 0.246 & 0.235 & 0.274 \\
\hline\hline
\end{tabular}
\caption{Less sparse networks with misaligned community and group structure. Monte Carlo means over 100 independent replications; smaller values indicate more accurate recovery. Oracle-MIP uses the true network and estimates the groups and coefficients.}
\label{t:community-less sparse}
\end{table}
\end{landscape}

\begin{landscape}
\begin{table}[p]
\centering
\footnotesize
\setlength{\tabcolsep}{6.5pt}
\renewcommand{\arraystretch}{1.2}
\begin{tabular}{cc|ccccccc|ccccccc}
\hline
\multirow{2}{*}{$T$} & \multirow{2}{*}{Connectivity} & \multicolumn{7}{c|}{Community detection error $\mathrm{MCR}_{\mathrm{comm}}$} & \multicolumn{7}{c}{Group detection error $\mathrm{MCR}_{\mathrm{group}}$} \\
 & & \texttt{Oracle-MIP} & \texttt{SIS-LS} & \texttt{BS-LS} & \texttt{AL-LS} & \texttt{SIS-MIP-it} & \texttt{BS-MIP-it} & \texttt{AL-MIP-it} & \texttt{Oracle-MIP} & \texttt{SIS-LS} & \texttt{BS-LS} & \texttt{AL-LS} & \texttt{SIS-MIP-it} & \texttt{BS-MIP-it} & \texttt{AL-MIP-it} \\ \hline
40 & $\mathcal B_{5}$ & 0.201 & 0.440 & 0.447 & 0.464 & 0.428 & 0.430 & 0.436 & 0.302 & 0.446 & 0.440 & 0.453 & 0.430 & 0.436 & 0.436 \\
 & $\mathcal B_{6}$ & 0.246 & 0.440 & 0.440 & 0.457 & 0.440 & 0.434 & 0.435 & 0.299 & 0.452 & 0.453 & 0.450 & 0.438 & 0.435 & 0.425 \\
 & $\mathcal B_{7}$ & 0.306 & 0.444 & 0.440 & 0.451 & 0.436 & 0.436 & 0.435 & 0.270 & 0.447 & 0.449 & 0.435 & 0.429 & 0.434 & 0.423 \\
 & $\mathcal B_{8}$ & 0.432 & 0.445 & 0.434 & 0.455 & 0.443 & 0.445 & 0.450 & 0.295 & 0.452 & 0.450 & 0.451 & 0.421 & 0.423 & 0.423 \\
\hline
100 & $\mathcal B_{5}$ & 0.176 & 0.422 & 0.432 & 0.434 & 0.422 & 0.421 & 0.423 & 0.091 & 0.417 & 0.428 & 0.445 & 0.405 & 0.401 & 0.387 \\
 & $\mathcal B_{6}$ & 0.226 & 0.428 & 0.441 & 0.432 & 0.430 & 0.438 & 0.419 & 0.091 & 0.424 & 0.433 & 0.439 & 0.404 & 0.407 & 0.413 \\
 & $\mathcal B_{7}$ & 0.332 & 0.440 & 0.436 & 0.439 & 0.424 & 0.422 & 0.426 & 0.076 & 0.430 & 0.436 & 0.436 & 0.411 & 0.414 & 0.399 \\
 & $\mathcal B_{8}$ & 0.414 & 0.436 & 0.438 & 0.435 & 0.438 & 0.437 & 0.440 & 0.061 & 0.444 & 0.442 & 0.447 & 0.416 & 0.420 & 0.424 \\
\hline
300 & $\mathcal B_{5}$ & 0.188 & 0.404 & 0.407 & 0.409 & 0.406 & 0.400 & 0.401 & 0.006 & 0.322 & 0.339 & 0.427 & 0.310 & 0.332 & 0.332 \\
 & $\mathcal B_{6}$ & 0.225 & 0.403 & 0.410 & 0.404 & 0.404 & 0.405 & 0.402 & 0.004 & 0.358 & 0.372 & 0.429 & 0.322 & 0.323 & 0.326 \\
 & $\mathcal B_{7}$ & 0.321 & 0.415 & 0.421 & 0.422 & 0.417 & 0.422 & 0.427 & 0.003 & 0.361 & 0.371 & 0.441 & 0.316 & 0.334 & 0.334 \\
 & $\mathcal B_{8}$ & 0.433 & 0.423 & 0.438 & 0.433 & 0.425 & 0.436 & 0.433 & 0.004 & 0.364 & 0.391 & 0.427 & 0.360 & 0.374 & 0.358 \\
\hline\hline
\multirow{2}{*}{$T$} & \multirow{2}{*}{Connectivity} & \multicolumn{7}{c|}{Adjacency Hamming error $H(A,\widehat A)$} & \multicolumn{7}{c}{Mean $\ell_2$ parameter error $L_\beta$} \\
 & & \texttt{Oracle-MIP} & \texttt{SIS-LS} & \texttt{BS-LS} & \texttt{AL-LS} & \texttt{SIS-MIP-it} & \texttt{BS-MIP-it} & \texttt{AL-MIP-it} & \texttt{Oracle-MIP} & \texttt{SIS-LS} & \texttt{BS-LS} & \texttt{AL-LS} & \texttt{SIS-MIP-it} & \texttt{BS-MIP-it} & \texttt{AL-MIP-it} \\ \hline
40 & $\mathcal B_{5}$ & 0.000 & 0.165 & 0.169 & 0.100 & 0.159 & 0.159 & 0.159 & 0.381 & 0.793 & 0.784 & 0.790 & 0.756 & 0.787 & 0.790 \\
 & $\mathcal B_{6}$ & 0.000 & 0.145 & 0.148 & 0.090 & 0.139 & 0.139 & 0.139 & 0.345 & 0.808 & 0.800 & 0.777 & 0.770 & 0.786 & 0.791 \\
 & $\mathcal B_{7}$ & 0.000 & 0.125 & 0.129 & 0.080 & 0.120 & 0.120 & 0.120 & 0.343 & 0.845 & 0.837 & 0.773 & 0.785 & 0.787 & 0.796 \\
 & $\mathcal B_{8}$ & 0.000 & 0.105 & 0.107 & 0.071 & 0.100 & 0.100 & 0.100 & 0.331 & 0.889 & 0.786 & 0.760 & 0.804 & 0.802 & 0.797 \\
\hline
100 & $\mathcal B_{5}$ & 0.000 & 0.151 & 0.155 & 0.103 & 0.149 & 0.149 & 0.144 & 0.104 & 0.601 & 0.669 & 0.667 & 0.377 & 0.495 & 0.458 \\
 & $\mathcal B_{6}$ & 0.000 & 0.131 & 0.134 & 0.094 & 0.128 & 0.129 & 0.124 & 0.108 & 0.628 & 0.661 & 0.606 & 0.416 & 0.493 & 0.488 \\
 & $\mathcal B_{7}$ & 0.000 & 0.111 & 0.114 & 0.085 & 0.108 & 0.108 & 0.106 & 0.097 & 0.599 & 0.656 & 0.632 & 0.447 & 0.456 & 0.456 \\
 & $\mathcal B_{8}$ & 0.000 & 0.092 & 0.093 & 0.075 & 0.089 & 0.090 & 0.087 & 0.088 & 0.613 & 0.682 & 0.580 & 0.481 & 0.540 & 0.572 \\
\hline
300 & $\mathcal B_{5}$ & 0.000 & 0.122 & 0.123 & 0.116 & 0.122 & 0.123 & 0.115 & 0.053 & 0.455 & 0.502 & 0.488 & 0.286 & 0.381 & 0.403 \\
 & $\mathcal B_{6}$ & 0.000 & 0.104 & 0.104 & 0.108 & 0.104 & 0.104 & 0.103 & 0.049 & 0.502 & 0.519 & 0.481 & 0.328 & 0.356 & 0.355 \\
 & $\mathcal B_{7}$ & 0.000 & 0.089 & 0.088 & 0.100 & 0.089 & 0.088 & 0.094 & 0.049 & 0.482 & 0.506 & 0.490 & 0.349 & 0.446 & 0.410 \\
 & $\mathcal B_{8}$ & 0.000 & 0.070 & 0.068 & 0.091 & 0.070 & 0.069 & 0.081 & 0.045 & 0.546 & 0.553 & 0.478 & 0.388 & 0.453 & 0.394 \\
\hline\hline
\end{tabular}
\caption{Sparse networks with misaligned community and group structure. Monte Carlo means over 100 independent replications; smaller values indicate more accurate recovery. Oracle-MIP uses the true network and estimates the groups and coefficients.}
\label{t:community-sparse}
\end{table}
\end{landscape}
\restoregeometry

\subsection{Real data application}\label{SS.RealData}

We apply the GNAR model to the daily realized volatilities of 31 global equity indices. The data comprise 1,569 observations from January 4, 2016, to December 31, 2021. The equity indices are: AEX Index (nl.AEX), All Ordinaries (au.AORD), BEL 20 Index (be.BFX), S\&P BSE Sensex (in.BSESN), PSI All-Share Index (pt.BVLG), BVSP BOVESPA Index (br.BVSP), Dow Jones Industrial Average (us.DJI), CAC 40 (fr.FCHI), FTSE MIB (it.FTMIB), FTSE 100 (uk.FTSE), DAX (de.GDAXI), S\&P/TSX Composite Index (ca.GSPTSE), Hang Seng Index (hk.HSI), IBEX 35 Index (es.IBEX), Nasdaq 100 (us.IXIC), Korea Composite Stock Price Index (KOSPI, kr.KS11), Karachi SE 100 Index (pk.KSE), IPC Mexico (mx.MXX), Nikkei 225 (jp.N225), NIFTY 50 (in.NSEI), OMX Copenhagen 20 Index (dk.OMXC20), OMX Helsinki All-Share Index (fi.OMXHPI), OMX Stockholm All-Share Index (se.OMXSPI), Oslo Exchange All-Share Index (no.OSEAX), Russell 2000 (us.RUT), Madrid General Index (es.SMSI), S\&P 500 Index (us.SPX), Shanghai Composite Index (cn.SSEC), Swiss Stock Market Index (ch.SSMI), Straits Times Index (sg.STI), and EURO STOXX 50 (eu.STOXX50E). The original realized volatility series were obtained from the \href{https://oxford-man.ox.ac.uk/}{Oxford-Man Institute of Quantitative Finance}. To align the trading calendars, we fill missing observations by linear interpolation between adjacent values. We then use the local Whittle procedure of \citet{baekpipiras2014} to remove trends and obtain approximately stationary series.

We set $K=2$ and consider three sparsity specifications, RV10, RV15, and RV20. Thresholds of 0.10, 0.15, and 0.20 on the absolute marginal VAR(1) regression coefficients give network-update budgets of $s=655$, $446$, and $259$, respectively. We compare \texttt{MIP-it} fits initialized by \texttt{SIS}, \texttt{BS}, and \texttt{AL}. When fitting groups and parameters with the network held fixed, we constrain each entry of $\phi_R$ and $\nu_R$ to lie in $[0.05,1]$. The \texttt{AL} support is selected by five-fold cross-validation, and the \texttt{LS} initialization uses the Moore--Penrose inverse. Gurobi~11.0.3 is run with a 200-second limit per MIP and 60 solver threads. All nine final networks attain their respective edge budgets, and their VAR matrices have spectral radii between 0.515 and 0.547.

\begin{figure}[t!]
\centering
\includegraphics[width=\linewidth]{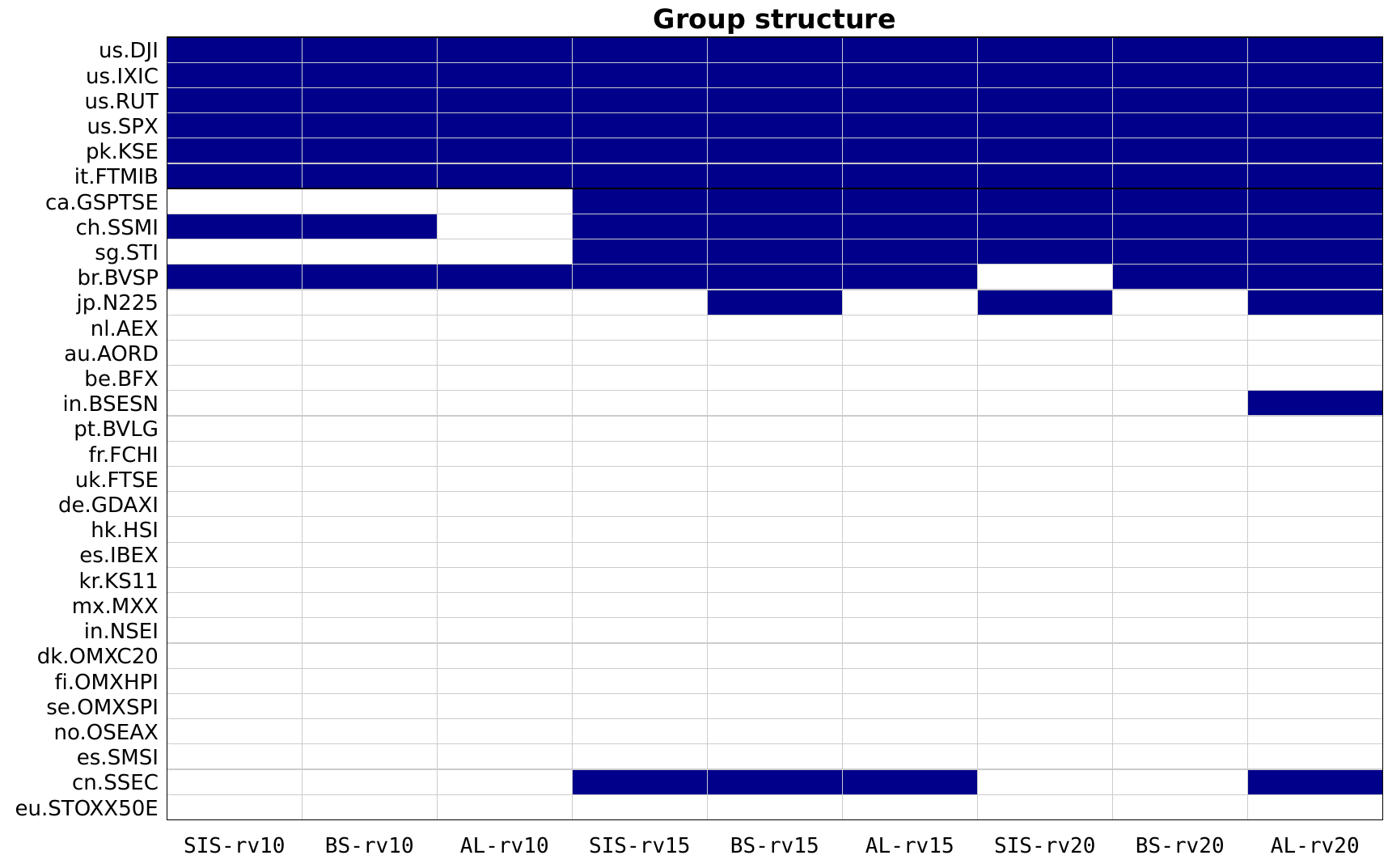}
\caption{Estimated groups under \texttt{SIS-MIP-it}, \texttt{BS-MIP-it}, and \texttt{AL-MIP-it}. Dark blue denotes Group 1 and white Group 2. Group 1 contains us.SPX. The horizontal line separates its six stable members from the other markets. Both figures use the same market and specification order. Columns identify the initialization method and RV threshold.}
\label{fig:RV_estimated_group}
\end{figure}

Figure~\ref{fig:RV_estimated_group} reveals a stable U.S.-anchored group. The four U.S. indices, us.DJI, us.IXIC, us.RUT, and us.SPX, together with it.FTMIB and pk.KSE, belong to the same group in every specification. We label the group containing us.SPX as Group 1 and permute the coefficients accordingly. Group 1 contains seven to thirteen indices, and Group 2 contains the remaining 18--24.

The variation concerns the markets surrounding this core. The Brazilian and Swiss indices belong to Group 1 in eight fits each, and the Singaporean and Canadian indices in six each. The Chinese index appears in four fits, jp.N225 in three, and in.BSESN in one. At RV10, \texttt{SIS} and \texttt{BS} give identical groupings, while \texttt{AL} differs for one index. At RV15, \texttt{SIS} and \texttt{AL} agree, and \texttt{BS} differs for one index. At RV20, pairwise group assignments differ for two or three indices.

\begin{figure}[t!]
\centering
\includegraphics[width=\linewidth]{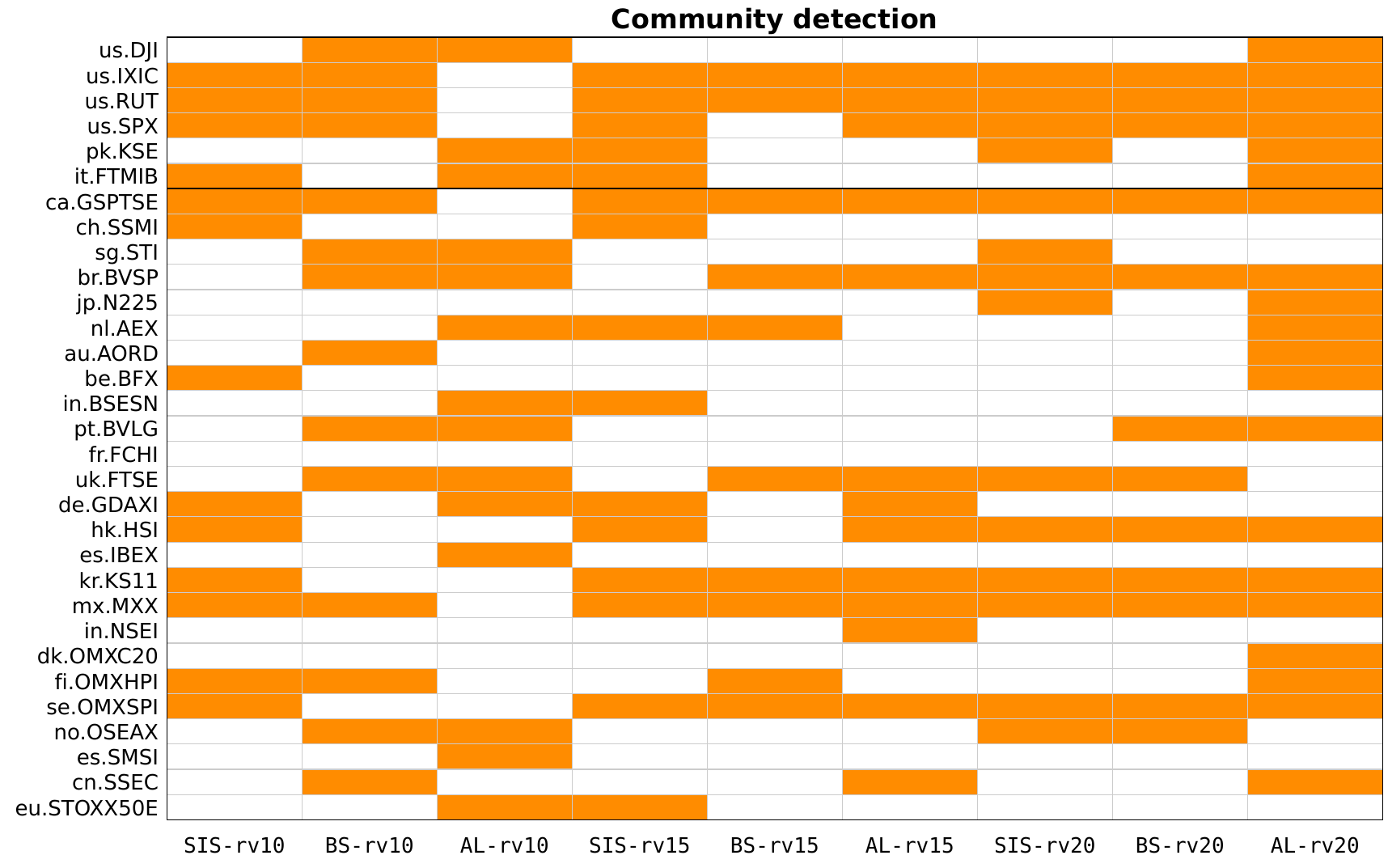}
\caption{Communities obtained by applying Blockbuster to the binary support of the reported VAR coefficient matrix, including its diagonal. Orange denotes Community 1 and white Community 2. Labels are aligned within each specification to maximize agreement with the MIP-based groups. The horizontal line marks the six stable Group 1 members from Figure~\ref{fig:RV_estimated_group}.}
\label{fig:RV_estimated_community}
\end{figure}

To compare these groups with network communities, we apply the spectral clustering Blockbuster algorithm of \citet{gudhmundsson2021detecting} to the binary matrix $H_{ij}=1_{\{|\widehat b_{ij}|>0\}}$, including the diagonal. Figure~\ref{fig:RV_estimated_community} shows the resulting two communities. The MIP-based groups pool markets with common GNAR coefficients, whereas Blockbuster partitions the coefficient-support graph. The off-diagonal support of $\widehat B$ equals $\widehat A$ in every reported fit. After label alignment, groups and communities differ for 10--14 indices, and their normalized mutual information is below 0.092 in every specification. Community assignments vary more across initializations: within a sparsity specification, pairwise differences range from 4 to 15 indices after pairwise label alignment. Coefficient homogeneity and network connectivity therefore identify substantially different partitions.

Table~\ref{tab:G_C_2x2} gives the cross-classification for \texttt{AL-MIP-it} at RV20. Ten of the thirteen Group 1 indices belong to Community 1 and three to Community 2; the eighteen Group 2 indices are split ten and eight. The partitions differ for thirteen indices, with normalized mutual information 0.0375. All four U.S. indices belong to Community 1 in this specification. The distinction between groups and communities is also apparent at RV10: \texttt{SIS} and \texttt{BS} identify identical groups, but their community partitions differ for fifteen indices after pairwise label alignment.

\begin{table}[!t]
\centering\small
\renewcommand{\arraystretch}{1.18}
\begin{tabular}{l >{\raggedright\arraybackslash}p{0.35\linewidth} >{\raggedright\arraybackslash}p{0.41\linewidth}}
\toprule
 & Group 1 & Group 2 \\
\midrule
Community 1 & \leavevmode \textbf{10 indices.} br.BVSP, ca.GSPTSE, cn.SSEC, it.FTMIB, jp.N225, pk.KSE, us.DJI, us.IXIC, us.RUT, us.SPX & \leavevmode \textbf{10 indices.} au.AORD, be.BFX, dk.OMXC20, fi.OMXHPI, hk.HSI, kr.KS11, mx.MXX, nl.AEX, pt.BVLG, se.OMXSPI \\[0.35em]
Community 2 & \leavevmode \textbf{3 indices.} ch.SSMI, in.BSESN, sg.STI & \leavevmode \textbf{8 indices.} de.GDAXI, es.IBEX, es.SMSI, eu.STOXX50E, fr.FCHI, in.NSEI, no.OSEAX, uk.FTSE \\
\bottomrule
\end{tabular}
\caption{Cross-classification of the 31 stock indices by MIP-based groups and communities under \texttt{AL-MIP-it} at RV20. Community labels are aligned to maximize agreement with group labels.}
\label{tab:G_C_2x2}
\end{table}

\begin{table}[!t]
\centering\small
\setlength{\tabcolsep}{4.6pt}
\renewcommand{\arraystretch}{1.12}
\begin{tabular}{llrr*{6}{r}}
\toprule
Specification & Method & $|G_1|$ & $|G_2|$ & $\widehat\phi_{11}$ & $\widehat\phi_{12}$ & $\widehat\phi_{21}$ & $\widehat\phi_{22}$ & $\widehat\nu_1$ & $\widehat\nu_2$ \\
\midrule
RV10 & \texttt{SIS} & 8 & 23 & 0.454 & 0.091 & 0.811 & 0.100 & 0.372 & 0.166 \\
RV10 & \texttt{BS} & 8 & 23 & 0.512 & 0.058 & 0.815 & 0.104 & 0.366 & 0.166 \\
RV10 & \texttt{AL} & 7 & 24 & 0.378 & 0.131 & 0.851 & 0.124 & 0.380 & 0.170 \\
\addlinespace[2pt]
RV15 & \texttt{SIS} & 11 & 20 & 0.407 & 0.055 & 0.717 & 0.082 & 0.329 & 0.157 \\
RV15 & \texttt{BS} & 12 & 19 & 0.459 & $0.050^{\dagger}$ & 0.682 & 0.053 & 0.313 & 0.155 \\
RV15 & \texttt{AL} & 11 & 20 & 0.404 & $0.050^{\dagger}$ & 0.731 & 0.067 & 0.328 & 0.162 \\
\addlinespace[2pt]
RV20 & \texttt{SIS} & 10 & 21 & 0.447 & 0.054 & 0.574 & $0.050^{\dagger}$ & 0.318 & 0.166 \\
RV20 & \texttt{BS} & 10 & 21 & 0.362 & 0.065 & 0.560 & 0.083 & 0.336 & 0.162 \\
RV20 & \texttt{AL} & 13 & 18 & 0.335 & 0.069 & 0.567 & $0.050^{\dagger}$ & 0.302 & 0.149 \\
\bottomrule
\end{tabular}
\caption{Final group sizes and GNAR coefficients. \texttt{SIS}, \texttt{BS}, and \texttt{AL} identify the initial network construction. In $\phi_{rs}$, $r$ is the receiving group and $s$ the lagged source group. The dagger marks the lower bound 0.05.}
\label{tab:RV_coefficients}
\end{table}

The coefficients in Table~\ref{tab:RV_coefficients} describe the dynamic differences between the groups. Group 1 has the larger own-lag coefficient in every specification. The estimates $\widehat\nu_1$ range from 0.302 to 0.380, compared with 0.149 to 0.170 for $\widehat\nu_2$. The network coefficients also satisfy $\widehat\phi_{11}>\widehat\phi_{22}$ and $\widehat\phi_{21}>\widehat\phi_{12}$ throughout. Since the first subscript denotes the receiving group, the latter inequality gives a larger coefficient for lagged network exposure from Group 1 to Group 2 than for the reverse direction.

\begin{table}[!t]
\centering\small
\renewcommand{\arraystretch}{1.12}
\begin{tabular}{llrrrrr}
\toprule
Specification & Method & $E_{11}$ & $E_{12}$ & $E_{21}$ & $E_{22}$ & $E_{21}-E_{12}$ \\
\midrule
RV10 & \texttt{SIS} & 0.1168 & 0.0673 & 0.2451 & 0.0700 & 0.1778 \\
RV10 & \texttt{BS} & 0.1409 & 0.0424 & 0.2449 & 0.0728 & 0.2025 \\
RV10 & \texttt{AL} & 0.0907 & 0.0994 & 0.2139 & 0.0925 & 0.1145 \\
\addlinespace[2pt]
RV15 & \texttt{SIS} & 0.1804 & 0.0309 & 0.2928 & 0.0483 & 0.2618 \\
RV15 & \texttt{BS} & 0.2061 & 0.0276 & 0.2964 & 0.0299 & 0.2689 \\
RV15 & \texttt{AL} & 0.1810 & 0.0276 & 0.2781 & 0.0418 & 0.2505 \\
\addlinespace[2pt]
RV20 & \texttt{SIS} & 0.2058 & 0.0293 & 0.2462 & 0.0286 & 0.2170 \\
RV20 & \texttt{BS} & 0.1711 & 0.0342 & 0.2626 & 0.0442 & 0.2284 \\
RV20 & \texttt{AL} & 0.1924 & 0.0293 & 0.2989 & 0.0236 & 0.2696 \\
\bottomrule
\end{tabular}
\caption{Connectivity-weighted network effects for the nine empirical specifications. The first subscript denotes the receiving group and the second the lagged source group, so $E_{21}$ is the effect from Group 1 to Group 2. Own-lag terms are excluded. Group 1 contains us.SPX.}
\label{tab:RV_effective_block}
\end{table}

The size of a network effect depends on both the coefficient and the allocation of neighbors. For the estimated groups $G_r$ and $G_s$, we summarize the resulting dependence by
\begin{equation}\label{eq:empirical_block_effect}
    E_{rs}=\frac{1}{|G_r|}\sum_{i\in G_r}\sum_{\substack{j\in G_s\\j\ne i}}\widehat b_{ij}.
\end{equation}
This is the average off-diagonal row sum from source group $s$ to receiving group $r$. Own-lag terms are excluded. Table~\ref{tab:RV_effective_block} reports these connectivity-weighted effects for all nine specifications.

The direction of cross-group dependence is consistent across the specifications. We find $E_{21}>E_{12}$ in all nine fits, with $E_{21}$ ranging from 0.2139 to 0.2989 and $E_{12}$ from 0.0276 to 0.0994. Within a specification, the effect from Group 1 to Group 2 is 2.15--10.76 times the reverse effect. We also find $E_{21}>E_{22}$ throughout, so Group 2 receives a larger average network contribution from Group 1 than from its own group. These comparisons describe lagged dependence in the fitted model, not causal responses to shocks.
Within-group effects satisfy $E_{11}>E_{22}$ in eight of the nine fits. The exception is \texttt{AL} at RV10, where $E_{11}=0.0907$ and $E_{22}=0.0925$. Taken together, the stable core, larger own-lag coefficient, and asymmetric cross-group effects distinguish the two coefficient groups, while the community results show that these shared dynamics do not require the markets to belong to the same connectivity-based community.

\FloatBarrier

\section{Conclusions}
We studied the problem of simultaneous network, grouping, and parameter estimation for the GNAR time series. Central to our approach is recasting the inferential task as an $\ell_2$-minimization problem with fusion constraints, bringing ideas from homogeneity fusion into our network time series setting. Contrary to classical homogeneity fusion problems with deterministic designs, temporal dependence here induces a stochastic regression design with dependent rows and nontrivial dependence on the regression errors, which poses additional technical challenges. To support the theoretical analysis, we introduced quantities like the network--grouping identification matrix, a model-based dissimilarity measure, and the network--grouping sensitivity coefficient. Using these quantities, we derived non-asymptotic bounds on the misspecification probability, the estimation error, and the prediction error, which characterize the regimes in which simultaneous network and grouping recovery is feasible as a function of the sample size, sparsity, and dimension.

For computation, we use alternating network and group MIPs to obtain approximate estimates. The simulations show substantial gains in group recovery relative to the least-squares benchmarks that hold the initially estimated network fixed. These gains are particularly pronounced for adaptive Lasso initialization, which does not require knowledge of the true edge count. Iterative refinement reduces the differences in group recovery performance across the three initial methods, and every iterative method improves between the smallest and largest sample sizes in all designs. The empirical analysis identifies a stable six-market core, larger own-lag coefficients in this group, and stronger connectivity-weighted effects from this group to the other group than in the reverse direction. Within-group network effects are also larger for this group in eight of the nine specifications. These findings distinguish coefficient homogeneity from network communities and illustrate the role of grouped dynamics in summarizing network dependence.

\vspace{.5cm}
\noindent\textbf{Acknowledgements.} We would like to thank Nikos Dimou and Gabor Pataki for helpful discussions on mixed integer programming for Section \ref{S.Implementation}. The second author was supported by the National Research Foundation of Korea grant funded by the Korea government (MSIT) (RS-2025-00519717). The third author was supported in part by the NSF grants DMS--2113662 and DMS--2134107. All authors contributed equally to this work.

\vspace{.5cm}
\noindent\textbf{Code availability.} The R code for the empirical analysis in
Section~\ref{SS.RealData} is available at \url{https://github.com/crbaek/HF-GNAR}.

\vspace{.5cm}
\noindent\textbf{Statement of AI use.} The large language model GPT-6 was used to audit the completed manuscript for mathematical errors, several of which were found and then corrected by the authors. It also assisted with the code for Sections~\ref{SS.Simulations} and~\ref{SS.RealData} and with revisions to the exposition in selected sections. The authors take full responsibility for the content and accuracy of the paper.

\bibliographystyle{apalike}

\small
\bibliography{references_GNAR}

@article{zhu2017network,
author = {Xuening Zhu and Rui Pan and Guodong Li and Yuewen Liu and Hansheng Wang},
title = {{Network vector autoregression}},
volume = {45},
journal = {The Annals of Statistics},
number = {3},
publisher = {Institute of Mathematical Statistics},
pages = {1096 -- 1123},
year = {2017}
}

@article{baekpipiras2014,
  title={On distinguishing multiple changes in mean and long-range dependence using local {W}hittle estimation},
  author={Changryong Baek and Vladas Pipiras},
  journal={Electronic Journal of Statistics},
  volume={8},
  number={1},
  pages={931--964},
  year={2014}
}

@article{liu2020identification,
  title={Identification and estimation in panel models with overspecified number of groups},
  author={Liu, Ruiqi and Shang, Zuofeng and Zhang, Yonghui and Zhou, Qiankun},
  journal={Journal of Econometrics},
  volume={215},
  number={2},
  pages={574--590},
  year={2020},
  publisher={Elsevier}
}

@article{zhu2020grouped,
  title={Grouped network vector autoregression},
  author={Zhu, Xuening and Pan, Rui},
  journal={Statistica Sinica},
  volume={30},
  number={3},
  pages={1437--1462},
  year={2020},
  publisher={JSTOR}
}

@article{tang2021network,
  title={Network vector autoregression with individual effects},
  author={Tang, Yiming and Bai, Yang and Huang, Tao},
  journal={Metrika},
  volume={84},
  number={6},
  pages={875--893},
  year={2021},
  publisher={Springer}
}

@article{zhu2023simultaneous,
title = {Simultaneous estimation and group identification for network vector autoregressive model with heterogeneous nodes},
author = {Xuening Zhu and Ganggang Xu and Jianqing Fan},
journal = {Journal of Econometrics},
volume = {249},
pages = {105564},
year = {2025},
issn = {0304-4076},
doi = {https://doi.org/10.1016/j.jeconom.2023.105564},
url = {https://www.sciencedirect.com/science/article/pii/S0304407623002804}
}

@article{chen2023community,
  title={Community network auto-regression for high-dimensional time series},
  author={Chen, Elynn Y and Fan, Jianqing and Zhu, Xuening},
  journal={Journal of Econometrics},
  volume={235},
  number={2},
  pages={1239--1256},
  year={2023},
  publisher={Elsevier}
}

@article{armillotta2023nonlinear,
  title={Nonlinear network autoregression},
  author={Armillotta, Mirko and Fokianos, Konstantinos},
  journal={The Annals of Statistics},
  volume={51},
  number={6},
  pages={2526--2552},
  year={2023},
  publisher={Institute of Mathematical Statistics}
}

@article{knight2020generalized,
  title={Generalized network autoregressive processes and the {GNAR} package},
  author={Knight, Marina and Leeming, Kathryn and Nason, Guy and Nunes, Matthew},
  journal={Journal of Statistical Software},
  volume={96},
  pages={1--36},
  year={2020}
}

@article{nason2025generalized,
  title={Generalized network autoregressive modelling of longitudinal networks with application to presidential elections in the {USA}},
  author={Nason, Guy and Salnikov, Daniel and Cortina-Borja, Mario},
  journal={arXiv preprint arXiv:2503.10433},
  year={2025}
}

@article{gudhmundsson2021detecting,
  title={Detecting groups in large vector autoregressions},
  author={Gudhmundsson, Gudhmundur Stef{\'a}n and Brownlees, Christian},
  journal={Journal of Econometrics},
  volume={225},
  number={1},
  pages={2--26},
  year={2021},
  publisher={Elsevier}
}

@article{basumichailidis2015,
author = {Sumanta Basu and George Michailidis},
title = {{Regularized estimation in sparse high-dimensional time series models}},
volume = {43},
journal = {The Annals of Statistics},
number = {4},
publisher = {Institute of Mathematical Statistics},
pages = {1535 -- 1567},
year = {2015},
doi = {10.1214/15-AOS1315},
URL = {https://doi.org/10.1214/15-AOS1315}
}

@article{martin2024nirvar,
  title={{NIRVAR}: Network informed restricted vector autoregression},
  author={Martin, Brendan and Passino, Francesco Sanna and Cucuringu, Mihai and Luati, Alessandra},
  journal={arXiv preprint arXiv:2407.13314},
  year={2024}
}

@article{fan2018discoveries,
  title={Are discoveries spurious? {D}istributions of maximum spurious correlations and their applications},
  author={Fan, Jianqing and Shao, Qi-Man and Zhou, Wen-Xin},
  journal={The Annals of Statistics},
  volume={46},
  number={3},
  pages={989},
  year={2018},
  publisher={NIH Public Access}
}

@article{guo2020best,
  title={Best subset selection is robust against design dependence},
  author={Guo, Yongyi and Zhu, Ziwei and Fan, Jianqing},
  journal={arXiv preprint arXiv:2007.01478},
  year={2020}
}

@article{roy2022high,
  title={High-dimensional variable selection with heterogeneous signals: A precise asymptotic perspective},
  author={Roy, Saptarshi and Tewari, Ambuj and Zhu, Ziwei},
  journal={Bernoulli},
  volume={31},
  number={2},
  pages={1206--1229},
  year={2025},
  publisher={Bernoulli Society for Mathematical Statistics and Probability}
}

@article{brownlees2018realized,
  title={Realized networks},
  author={Brownlees, Christian and Nualart, Eulalia and Sun, Yucheng},
  journal={Journal of Applied Econometrics},
  volume={33},
  number={7},
  pages={986--1006},
  year={2018},
  publisher={Wiley Online Library}
}

@article{barigozzi2019nets,
  title={Nets: Network estimation for time series},
  author={Barigozzi, Matteo and Brownlees, Christian},
  journal={Journal of Applied Econometrics},
  volume={34},
  number={3},
  pages={347--364},
  year={2019},
  publisher={Wiley Online Library}
}

@article{barigozzi2024fnets,
  title={{FNETS}: Factor-adjusted network estimation and forecasting for high-dimensional time series},
  author={Barigozzi, Matteo and Cho, Haeran and Owens, Dom},
  journal={Journal of Business \& Economic Statistics},
  volume={42},
  number={3},
  pages={890--902},
  year={2024},
  publisher={Taylor \& Francis}
}

@article{hastie2020best,
  title={Best subset, forward stepwise or lasso? {A}nalysis and recommendations based on extensive comparisons},
  author={Hastie, Trevor and Tibshirani, Robert and Tibshirani, Ryan},
  journal={Statistical Science},
  volume={35},
  number={4},
  pages={579--592},
  year={2020},
  publisher={JSTOR}
}

@article{fan2008sure,
  title={Sure independence screening for ultrahigh dimensional feature space},
  author={Fan, Jianqing and Lv, Jinchi},
  journal={Journal of the Royal Statistical Society Series B: Statistical Methodology},
  volume={70},
  number={5},
  pages={849--911},
  year={2008},
  publisher={Oxford University Press}
}

@article{zou2006adaptive,
  title={The adaptive lasso and its oracle properties},
  author={Zou, Hui},
  journal={Journal of the American Statistical Association},
  volume={101},
  number={476},
  pages={1418--1429},
  year={2006},
  publisher={Taylor \& Francis}
}

@article{basu2015network,
  title={Network {G}ranger causality with inherent grouping structure},
  author={Basu, Sumanta and Shojaie, Ali and Michailidis, George},
  journal={The Journal of Machine Learning Research},
  volume={16},
  number={1},
  pages={417--453},
  year={2015},
  publisher={JMLR. org}
}

@article{basu2019low,
  title={Low rank and structured modeling of high-dimensional vector autoregressions},
  author={Basu, Sumanta and Li, Xianqi and Michailidis, George},
  journal={IEEE Transactions on Signal Processing},
  volume={67},
  number={5},
  pages={1207--1222},
  year={2019},
  publisher={IEEE}
}

@article{wang2024supervised,
  title={Supervised homogeneity fusion: a combinatorial approach},
  author={Wang, Wen and Wu, Shihao and Zhu, Ziwei and Zhou, Ling and Song, Peter X-K},
  journal={The Annals of Statistics},
  volume={52},
  number={1},
  pages={285--310},
  year={2024},
  publisher={Institute of Mathematical Statistics}
}

@article{su2016identifying,
  title={Identifying latent structures in panel data},
  author={Su, Liangjun and Shi, Zhentao and Phillips, Peter CB},
  journal={Econometrica},
  volume={84},
  number={6},
  pages={2215--2264},
  year={2016},
  publisher={Wiley Online Library}
}

@article{wang2018homogeneity,
  title={Homogeneity pursuit in panel data models: Theory and application},
  author={Wang, Wuyi and Phillips, Peter CB and Su, Liangjun},
  journal={Journal of Applied Econometrics},
  volume={33},
  number={6},
  pages={797--815},
  year={2018},
  publisher={Wiley Online Library}
}

@article{bertsimas2016,
author = {Dimitris Bertsimas and Angela King and Rahul Mazumder},
title = {Best subset selection via a modern optimization lens},
volume = {44},
journal = {The Annals of Statistics},
pages = {813-852},
year = {2016}
}

@article{shen2010grouping,
  title={Grouping pursuit through a regularization solution surface},
  author={Shen, Xiaotong and Huang, Hsin-Cheng},
  journal={Journal of the American Statistical Association},
  volume={105},
  number={490},
  pages={727--739},
  year={2010},
  publisher={Taylor \& Francis}
}

@article{shen2013constrained,
  title={On constrained and regularized high-dimensional regression},
  author={Shen, Xiaotong and Pan, Wei and Zhu, Yunzhang and Zhou, Hui},
  journal={Annals of the Institute of Statistical Mathematics},
  volume={65},
  number={5},
  pages={807--832},
  year={2013},
  publisher={Springer}
}

@article{zhu2013simultaneous,
  title={Simultaneous grouping pursuit and feature selection over an undirected graph},
  author={Zhu, Yunzhang and Shen, Xiaotong and Pan, Wei},
  journal={Journal of the American Statistical Association},
  volume={108},
  number={502},
  pages={713--725},
  year={2013},
  publisher={Taylor \& Francis}
}

@article{ke2015homogeneity,
  title={Homogeneity pursuit},
  author={Ke, Zheng Tracy and Fan, Jianqing and Wu, Yichao},
  journal={Journal of the American Statistical Association},
  volume={110},
  number={509},
  pages={175--194},
  year={2015},
  publisher={Taylor \& Francis}
}

@book{vershynin2018high,
  title={High-Dimensional Probability: An Introduction with Applications in Data Science},
  author={Vershynin, Roman},
  volume={47},
  year={2018},
  publisher={Cambridge University Press}
}

@article{rudelson2013vershynin,
author = {Mark Rudelson and Roman Vershynin},
title = {{Hanson-Wright inequality and sub-{G}aussian concentration}},
volume = {18},
journal = {Electronic Communications in Probability},
number = {none},
publisher = {Institute of Mathematical Statistics and Bernoulli Society},
pages = {1--9},
year = {2013},
doi = {10.1214/ECP.v18-2865},
URL = {https://doi.org/10.1214/ECP.v18-2865}
}

@article{davis2016sparse,
  title={Sparse vector autoregressive modeling},
  author={Davis, Richard A and Zang, Pengfei and Zheng, Tian},
  journal={Journal of Computational and Graphical Statistics},
  volume={25},
  number={4},
  pages={1077--1096},
  year={2016},
  publisher={Taylor \& Francis}
}

@book{lutkepohl2005new,
  title={New Introduction to Multiple Time Series analysis},
  author={L{\"u}tkepohl, Helmut},
  year={2005},
  publisher={Springer Science \& Business Media}
}

@article{beck2013convergence,
  title={On the convergence of block coordinate descent type methods},
  author={Beck, Amir and Tetruashvili, Luba},
  journal={SIAM Journal on Optimization},
  volume={23},
  number={4},
  pages={2037--2060},
  year={2013},
  publisher={SIAM}
}

@article{tseng2001convergence,
  title={Convergence of a block coordinate descent method for nondifferentiable minimization},
  author={Tseng, Paul},
  journal={Journal of Optimization Theory and Applications},
  volume={109},
  number={3},
  pages={475--494},
  year={2001},
  publisher={Springer}
}

@article{razaviyayn2013unified,
  title={A unified convergence analysis of block successive minimization methods for nonsmooth optimization},
  author={Razaviyayn, Meisam and Hong, Mingyi and Luo, Zhi-Quan},
  journal={SIAM Journal on Optimization},
  volume={23},
  number={2},
  pages={1126--1153},
  year={2013},
  publisher={SIAM}
}

@article{jager2020blockwise,
  title={The blockwise coordinate descent method for integer programs},
  author={J{\"a}ger, Sven and Sch{\"o}bel, Anita},
  journal={Mathematical Methods of Operations Research},
  volume={91},
  number={2},
  pages={357--381},
  year={2020},
  publisher={Springer}
}

@book{horn2012matrix,
  title={Matrix Analysis},
  author={Horn, Roger A and Johnson, Charles R},
  year={2012},
  publisher={Cambridge University Press}
}

@book{gradshteyn2014table,
  title={Table of Integrals, Series, and Products},
  author={Gradshteyn, Izrail Solomonovich and Ryzhik, Iosif Moiseevich},
  year={2014},
  publisher={Academic Press}
}

@book{brockwell2009time,
  title={Time Series: Theory and Methods},
  author={Brockwell, Peter J and Davis, Richard A},
  year={2009},
  publisher={Springer Science \& Business Media}
}

@manual{gurobi2021,
  title        = {Gurobi Optimizer Reference Manual},
  author       = {{Gurobi Optimization, LLC}},
  year         = {2021},
  note         = {Available at \url{https://www.gurobi.com}},
}

@inproceedings{huang2012learning,
  title={Learning bi-clustered vector autoregressive models},
  author={Huang, Tzu-Kuo and Schneider, Jeff},
  booktitle={Joint European Conference on Machine Learning and Knowledge Discovery in Databases},
  pages={741--756},
  year={2012},
  organization={Springer}
}

@article{martin2026spectral,
  title={Spectral clustering of network time series via the sample covariance matrix},
  author={Martin, Brendan and Agterberg, Joshua and Cucuringu, Mihai and Luati, Alessandra and Passino, Francesco Sanna},
  journal={arXiv preprint arXiv:2608.02922},
  year={2026}
}

@article{kim2026latent,
  title={Latent Community Paths in VAR-Type Models via Dynamic Directed Spectral Co-Clustering},
  author={Kim, Younghoon and Baek, Changryong},
  journal={Journal of Time Series Analysis},
  year={2026},
  publisher={Wiley Online Library}
}

@article{yin2023general,
  title={A general modeling framework for network autoregressive processes},
  author={Yin, Hang and Safikhani, Abolfazl and Michailidis, George},
  journal={Technometrics},
  volume={65},
  number={4},
  pages={579--589},
  year={2023},
  publisher={Taylor \& Francis}
}

@article{yin2026functional,
  author = {Yin, Hang and Safikhani, Abolfazl and Michailidis, George},
  title = {A Functional Coefficients Network Autoregressive Model},
  journal = {Statistica Sinica},
  year = {2026},
  volume = {36},
  number = {1},
  pages = {305--329},
  doi = {10.5705/ss.202022.0402}
}

@article{li2026estimation,
  title={Estimation of grouped time-varying network vector autoregressive models},
  author={Li, Degui and Peng, Bin and Tang, Songqiao and Wu, Weibiao},
  journal={The Annals of Statistics},
  volume={54},
  number={2},
  pages={621--646},
  year={2026},
  publisher={Institute of Mathematical Statistics}
}

@article{zakiyeva2025large,
  title={Large-scale functional network time series model solved with mathematical programming approach},
  author={Zakiyeva, Nazgul and Petkovic, Milena},
  journal={Econometrics and Statistics},
  year={2025},
  publisher={Elsevier}
}

@unpublished{andreou2026homogeneityfactors,
  author = {Andreou, Panagiotis and Baek, Changryong and Pipiras, Vladas},
  title  = {Homogeneity Fusion for Weak Factor Models},
  year   = {2026},
  note   = {Working paper}
}

\normalsize
\appendix
\section{Proofs}\label{appendix_proofs}

This appendix collects the proofs of the main technical results presented in Sections \ref{S.GroupIdentificationNetworkRecovery} and \ref{S.EstimationError}. The proofs of certain technical lemmas are postponed to Appendix \ref{appendix_technical_lemmas}.

\subsection{Stationarity}\label{appendix_stationarity}
\begin{proof}[Proof of Proposition \ref{prop-stationarity}:]
    We show that $\rho(B^*)<1$, which means by definition that the VAR model \eqref{GNAR_model_VAR_form} is stable, and thus stationary according to Proposition 2.1 in \cite{lutkepohl2005new}. 
    Fix $i\in[d]$ and observe that
    \begin{align*}
        \sum_{j=1}^d|b_{ij}^*| &=
        \frac{1}{n_i^*}\sum_{j:\, a_{ij}^*=1}|\phi_{g_i^*g_j^*}^*|+|\nu_{g_i^*}^*| = 
        \frac{1}{n_i^*}\sum_{k=1}^Kd_{i,k}^*|\phi_{g_i^*k}^*|+|\nu_{g_i^*}^*| \\ &\leq
        \max_{k\in[K]}|\phi_{g_i^*k}^*|+|\nu_{g_i^*}^*| \leq\max_{l\in [K]}\left(\max_{k\in[K]}|\phi_{lk}^*|+|\nu_l^*|\right),
    \end{align*}
    where $d_{i,k}^*=|\{ j\in[d]:\, a_{ij}^*=1, g_j^*=k \}|$ and we used the fact that $\sum_{k=1}^Kd_{i,k}^*=n_i^*$. Combining this with the assumption of the proposition, we get
    \[ \rho(B^*)\leq\|B^*\|_\infty=\max_{i\in[d]}\sum_{j=1}^d|b_{ij}^*|\leq\max_{l\in [K]}\left(\max_{k\in[K]}|\phi_{lk}^*|+|\nu_l^*|\right)<1, \]
    where the first inequality can be found in \cite{horn2012matrix} (Theorem 5.6.9, p. 347). 
    If we denote $C^*=\max_{l\in [K]}\left(\max_{k\in[K]}|\phi_{lk}^*|+|\nu_l^*|\right)$, then $C^*\in(0, 1)$ and the above shows that $\sum_{j=1}^d|b_{ij}^*|\leq C^*$ for any $i\in[d]$.
\end{proof}

\subsection{Group identification and network recovery}\label{appendix_group_recovery}
In this section, we prove Propositions \ref{prop-lamba_min_G(B)}, \ref{prop-difference-of-Ms}, \ref{prop-Frobenius_Spectral_norm_bounds}. 

\begin{proof}[Proof of Proposition \ref{prop-lamba_min_G(B)}:]
By construction, each row of $N_{\mathbb{G}}$ has at most one positive entry, and all other entries are equal to 0. Therefore, the columns of $N_{\mathbb{G}}$ are orthogonal, so the matrix $N'_{\mathbb{G}}N_{\mathbb{G}}$ is diagonal with
\[ \text{diag}(N'_{\mathbb{G}}N_{\mathbb{G}})=\left( \text{diag}\left(\left(N_{\mathbb{G}}^{\text{off}}\right)'N_{\mathbb{G}}^{\text{off}}\right),\,\,\text{diag}\left(\left(N_{\mathbb{G}}^{\text{diag}}\right)'N_{\mathbb{G}}^{\text{diag}}\right) \right). \]
The resulting bounds follow upon observing that
\[ \text{diag}\left(\left(N_{\mathbb{G}}^{\text{off}}\right)'N_{\mathbb{G}}^{\text{off}}\right)_{(l-1)K+k}=\sum_{(i,j)\in I_{kl}}\frac{1}{n_i^{2}} \]
and
\[ \text{diag}\left(\left(N_{\mathbb{G}}^{\text{diag}}\right)'N_{\mathbb{G}}^{\text{diag}}\right)_{k}=|\{i\in[d]:\,g_i=k\}|=d_k, \]
for $k, l\in[K]$.
\end{proof}

\vspace{0.3cm}
\begin{proof}[Proof of Proposition \ref{prop-difference-of-Ms}:]
    For the spectral norm, we use the representation
    \[ \|N_{\mathbb{G}}-N_{\mathbb{G}^*}\|=\sup\limits_{x\in\mathbb{R}^{K^2+K}:\,\|x\|_2=1}\|(N_{\mathbb{G}}-N_{\mathbb{G}^*})x\|_2. \]
    Fix $x=(z_1,\dots,z_{K^2}, y_1,\dots,y_K)'=:(z', y')'\in\mathbb{R}^{K^2+K}$ such that $\|x\|_2=1$. Then,
    \[ \|(N_{\mathbb{G}}-N_{\mathbb{G}^*})x\|_2^2=\sum_{m=1}^{d^2}\left| (N_{\mathbb{G}}-N_{\mathbb{G}^*})_{m,\cdot}x \right|^2. \]
    For fixed $m\in[d^2]$, either there exists a unique $i\in[d]$ for which $m=(i-1)d+i$, or there exists a unique pair $(i, j)\in[d]^2, i\neq j,$ such that $m=(i-1)d+j$. The former case refers to the matrix $N_{\mathbb{G}}^{\text{diag}}$, while the latter to $N_{\mathbb{G}}^{\text{off}}$ in \eqref{matrix_N_G}. In the latter case, the $m$-th row of $N_{\mathbb{G}}^{\text{off}}$ has at most one nonzero element, in column $(g_j-1)K+g_i$, and interacts with the $z$-part of the vector $x$. Therefore, for $m=(i-1)d+j$,
    \[
    (N_{\mathbb{G}}^{\text{off}}-N_{\mathbb{G}^*}^{\text{off}})_{m,\cdot}z=
    \begin{cases}
        \frac{1}{n_i}z_{(g_j-1)K+g_i}, & \text{if } a_{ij}=1,\ a_{ij}^*=0, \\[5pt]
        -\frac{1}{n_i^*}z_{(g_j^*-1)K+g_i^*}, & \text{if } a_{ij}=0,\ a_{ij}^*=1, \\[5pt]
        \frac{1}{n_i}z_{(g_j-1)K+g_i}-\frac{1}{n_i^*}z_{(g_j^*-1)K+g_i^*}, & \text{if } a_{ij}=a_{ij}^*=1,\ (g_i,g_j)\neq(g_i^*,g_j^*), \\[5pt]
        \left(\frac{1}{n_i}-\frac{1}{n_i^*}\right)z_{(g_j-1)K+g_i}, & \text{if } a_{ij}=a_{ij}^*=1,\ (g_i,g_j)=(g_i^*,g_j^*), \\[5pt]
        0, & \text{if } a_{ij}=a_{ij}^*=0.
    \end{cases}
    \]
    Since $\|z\|_2\leq1$, a changed edge contributes at most $1$ to the squared expression. For a common edge with different endpoint labels, the two coordinates of $z$ are distinct, so the Cauchy--Schwarz inequality bounds its contribution by $2$. Consequently,
    \begin{align*}
        \left|(N_{\mathbb{G}}^{\text{off}}-N_{\mathbb{G}^*}^{\text{off}})_{m,\cdot}z\right|^2
        &\leq 1_{\{a_{ij}\neq a_{ij}^*\}}+2\,1_{\{a_{ij}=a_{ij}^*=1\}}1_{\{(g_i,g_j)\neq(g_i^*,g_j^*)\}} \\
        &\quad+\left(\frac{1}{n_i}-\frac{1}{n_i^*}\right)^2 1_{\{a_{ij}=a_{ij}^*=1\}}1_{\{(g_i,g_j)=(g_i^*,g_j^*)\}},
    \end{align*}
    where reciprocals of zero degrees are interpreted as zero under our zero-degree convention. For the diagonal part, a similar argument gives: for $m=(i-1)d+i$,
    \[ \left| (N_{\mathbb{G}}^{\text{diag}}-N_{\mathbb{G}^*}^{\text{diag}})_{m,\cdot}y \right|^2\leq2\big(y_{g_i}^2+y_{g_i^*}^2\big)1_{\{g_i\neq g_i^*\}}. \]
    For a row with $n_i,n_i^*\geq1$, the total contribution of common edges with matching endpoint labels is bounded by
    \[ \sum_{\substack{j\neq i:\,a_{ij}=a_{ij}^*=1\\(g_i,g_j)=(g_i^*,g_j^*)}}\left(\frac{1}{n_i}-\frac{1}{n_i^*}\right)^2\leq\min(n_i,n_i^*)\left(\frac{1}{n_i}-\frac{1}{n_i^*}\right)^2\leq|n_i-n_i^*|. \]
    If either degree is zero, there are no common edges and their contribution is zero. Moreover,
    \[ \sum_{i=1}^d|n_i-n_i^*|\leq\sum_{i\neq j}|a_{ij}-a_{ij}^*|=\rho_e(A,A^*). \]
    For the diagonal contribution, $y_{g_i}^2+y_{g_i^*}^2\leq1$ whenever $g_i\neq g_i^*$, since $\|y\|_2\leq1$. Combining everything, we get
    \begin{align*}
        \sum_{m=1}^{d^2}\left|(N_{\mathbb{G}}-N_{\mathbb{G}^*})_{m,\cdot}x\right|^2
        &=\sum_{i\neq j}\left|(N_{\mathbb{G}}^{\mathrm{off}}-N_{\mathbb{G}^*}^{\mathrm{off}})_{(i-1)d+j,\cdot}z\right|^2
        +\sum_{i=1}^d\left|(N_{\mathbb{G}}^{\mathrm{diag}}-N_{\mathbb{G}^*}^{\mathrm{diag}})_{(i-1)d+i,\cdot}y\right|^2 \\[5pt]
        &\leq\sum_{i\neq j}1_{\{a_{ij}\neq a_{ij}^*\}}
        +2\sum_{i\neq j}1_{\{a_{ij}=a_{ij}^*=1\}}1_{\{(g_i,g_j)\neq(g_i^*,g_j^*)\}} \\
        &\quad+\sum_{i\neq j}\left(\frac{1}{n_i}-\frac{1}{n_i^*}\right)^2
        1_{\{a_{ij}=a_{ij}^*=1\}}1_{\{(g_i,g_j)=(g_i^*,g_j^*)\}}+2\sum_{i=1}^d\bigl(y_{g_i}^2+y_{g_i^*}^2\bigr)1_{\{g_i\neq g_i^*\}} \\[5pt]
        &\leq\rho_e(A,A^*)+2\rho_{e,g}(\mathbb{G},\mathbb{G}^*)
        +\sum_{i=1}^d|n_i-n_i^*|+2\rho_g(\mathcal{G},\mathcal{G}^*) \\[5pt]
        &\leq4\bigl(\rho_e(A,A^*)+\rho_g(\mathcal{G},\mathcal{G}^*)+\rho_{e,g}(\mathbb{G},\mathbb{G}^*)\bigr).
    \end{align*}
    Taking the supremum over $\|x\|_2=1$ proves the stated spectral-norm bound.
\end{proof}

\vspace{0.3cm}
The following linear algebra result will assist with the proof of Proposition \ref{prop-Frobenius_Spectral_norm_bounds}.

\begin{lemma}\label{lemma_spectral_norm_stacked}
    If $M\in\mathbb{R}^{dT\times m}$ is a matrix consisting of vertical blocks $M_i\in\mathbb{R}^{T\times m}$, $i\in[d]$, then $\|M\|^2\leq\sum_{i=1}^d\|M_i\|^2$ and $\|M\|_F^2=\sum_{i=1}^d\|M_i\|_F^2$.
\end{lemma}

\begin{proof}
    For the spectral norm, let $x\in\mathbb{R}^m$, $x\neq0$. Then, the result follows from $\|Mx\|_2^2=\sum_{i=1}^d\|M_ix\|_2^2\leq\sum_{i=1}^d\|M_i\|^2\|x\|_2^2.$
    The corresponding result on the Frobenius norm follows directly from the block structure of $M$. 
\end{proof}

\begin{proof}[Proof of Proposition \ref{prop-Frobenius_Spectral_norm_bounds}:]
    We want to bound the norms $\|\Psi_i\|_F$ and $\|\Psi_i\|$, for $i\in[d]$. Since $\Psi_i=\bar{\Psi}_i P$, with $\bar{\Psi}_i$ defined in \eqref{Y_and_epsilon_j}, and $P$ is a permutation matrix, we have $\|\Psi_i\|_F=\|\bar{\Psi}_i\|_F$ and $\|\Psi_i\|=\|\bar{\Psi}_i\|$. Therefore, it suffices to study the norms of $\bar{\Psi}_i$, a task that is simpler due to the block structure of $\bar{\Psi}_i$. 

    We first bound the Frobenius norm. Recall from Proposition \ref{prop-stationarity} that $\|B^*\|_\infty\leq C^*$. Denote the $r$-th power of the matrix $|B^*|:=(|b_{ij}^*|)_{i,j\in[d]}$ by $|B^*|^r$.
    Using the special block structure of the $T\times dT$ matrix $\bar{\Psi}_i$, the observation $\sum_{j=1}^d(|B^*|^r)_{ij}^2\leq( \sum_{j=1}^d(|B^*|^r)_{ij} )^2\leq\||B^*|^r\|_\infty^2$, $i\in[d]$, $r\in\mathbb{N}$, and the submultiplicativity of the infinity norm $\|\cdot\|_\infty$, we get 
    \begin{align}
        \|\bar{\Psi}_i\|_F^2 &\leq 1+\left( \sum_{j=1}^d(b_{ij}^*)^2+1 \right)+\left( \sum_{j=1}^d(|B^*|^2)_{ij}^2+\sum_{j=1}^d(b_{ij}^*)^2+1 \right) \nonumber \\[3pt] &\hspace{7mm}+\dots+\left( \sum_{j=1}^d(|B^*|^{T-1})_{ij}^2+\sum_{j=1}^d(|B^*|^{T-2})_{ij}^2 +\dots+\sum_{j=1}^d(b_{ij}^*)^2+1 \right) \nonumber \\[5pt] &\leq
        1+\left( \|B^*\|_\infty^2+1 \right)+\left( \||B^*|^2\|_\infty^2+\|B^*\|_\infty^2+1 \right) \nonumber \\[3pt] &\hspace{7mm}+\dots+\left( \||B^*|^{T-1}\|_\infty^2+\||B^*|^{T-2}\|_\infty^2+\dots+\|B^*\|_\infty^2+1 \right) \nonumber \\[5pt] &\leq
        1+(C^{*2}+1)+(C^{*4}+C^{*2}+1)+\dots+(C^{*2(T-1)}+C^{*2(T-2)}+\dots+C^{*2}+1) \label{psi_bar_F_ineq_2} \\[5pt] &=
        \sum_{h=0}^{T-1}(T-h)C^{*2h}\leq T\sum_{h=0}^{\infty}C^{*2h}=\frac{T}{1-C^{*2}}. \nonumber
    \end{align}
    Therefore, 
    \[ \|\Psi_i\|_F=\|\bar{\Psi}_i\|_F\leq\sqrt{\frac{T}{1-C^{*2}}}. \]

    We now turn to the spectral norm $\|\bar{\Psi}_i\|=\|\Psi_i\|$, for $i\in[d]$. Let $x=(x'_1,\dots,x'_T)'\in\mathbb{R}^{dT}$, where each $x_t\in\mathbb{R}^d$, $t\in[T]$. Then, we can write 
    \begin{equation}\label{eqn:psi_bar_times_x}
        \bar{\Psi}_ix=\begin{pmatrix}
    I_{i,\cdot} & 0_{i,\cdot} & 0_{i,\cdot} & \cdots & 0_{i,\cdot} \\ 
    B_{i,\cdot}^* & I_{i,\cdot} & 0_{i,\cdot} & \cdots & 0_{i,\cdot} \\ 
    (B^{*2})_{i,\cdot} & B_{i,\cdot}^* & I_{i,\cdot} & \cdots & 0_{i,\cdot} \\ 
    \vdots & \vdots & \vdots & \ddots & \vdots \\
    (B^{*T-1})_{i,\cdot} & (B^{*T-2})_{i,\cdot} & (B^{*T-3})_{i,\cdot} & \cdots & I_{i,\cdot}
    \end{pmatrix}\begin{pmatrix}
        x_1 \\ x_2 \\ x_3 \\ \vdots \\ x_T
    \end{pmatrix}=\sum_{t=1}^TM_{i,t}x,
    \end{equation}
    where 
    \[ M_{i,1}=\begin{pmatrix}
    I_{i,\cdot} & 0_{i,\cdot} & 0_{i,\cdot} & \cdots & 0_{i,\cdot} \\ 
    0_{i,\cdot} & I_{i,\cdot} & 0_{i,\cdot} & \cdots & 0_{i,\cdot} \\ 
    0_{i,\cdot} & 0_{i,\cdot} & I_{i,\cdot} & \cdots & 0_{i,\cdot} \\ 
    \vdots & \vdots & \vdots & \ddots & \vdots \\
    0_{i,\cdot} & 0_{i,\cdot} & 0_{i,\cdot} & \cdots & I_{i,\cdot}
\end{pmatrix}, \quad M_{i,2}=
\begin{pmatrix}
0_{i,\cdot}   & 0_{i,\cdot}   & \cdots & 0_{i,\cdot}   & 0_{i,\cdot} \\
B_{i,\cdot}^* & 0_{i,\cdot}   & \cdots & 0_{i,\cdot}   & 0_{i,\cdot} \\
0_{i,\cdot}   & B_{i,\cdot}^* & \cdots & 0_{i,\cdot}   & 0_{i,\cdot} \\
\vdots        & \vdots        & \ddots & \vdots        & \vdots \\
0_{i,\cdot}   & 0_{i,\cdot}   & \cdots & B_{i,\cdot}^* & 0_{i,\cdot}
\end{pmatrix}, \]
and in general, $M_{i,t}$ includes $(B^{*t-1})_{i,\cdot}$ in the positions $(t,1), (t+1, 2), \dots, (T, T-t+1)$, for $t\in[T]$, and 0 everywhere else. In order to control the spectral norms of the matrices $M_{i,t}$, note that, as for \eqref{psi_bar_F_ineq_2},
\begin{align*}
    \|M_{i,t}x\|_2^2 &= \sum_{s=1}^{T-t+1}\left((B^{*(t-1)})_{i,\cdot}x_s\right)^2\leq\|(B^{*(t-1)})_{i,\cdot}\|_2^2\sum_{s=1}^{T-t+1}\|x_s\|_2^2 \\ &\leq
    C^{*2(t-1)}\sum_{s=1}^{T-t+1}\|x_s\|_2^2\leq C^{*2(t-1)}\|x\|_2^2,
\end{align*}
where we used
\[ \|(B^{*(t-1)})_{i,\cdot}\|_2\leq\|(B^{*(t-1)})_{i,\cdot}\|_1\leq\||B^*|^{t-1}\|_\infty\leq\|B^*\|_\infty^{t-1}\leq C^{*t-1}. \]
Hence, from \eqref{eqn:psi_bar_times_x} and the triangle inequality, we get
\[ \|\bar{\Psi}_ix\|_2\leq\sum_{t=1}^T\|M_{i,t}x\|_2\leq\sum_{t=1}^TC^{*t-1}\|x\|_2\leq\frac{\|x\|_2}{1-C^*}. \]
Taking the supremum over all $x\in\mathbb{R}^{dT}$ satisfying $\|x\|_2=1$, we conclude that $\|\Psi_i\|=\|\bar{\Psi}_i\|\leq\frac{1}{1-C^*}$.
    
We turn to the matrix $\Psi_{\mathbb{G}}$ and start with the Frobenius norm. To bound $\|\Psi_{\mathbb{G}}\|_F$, note that $\Psi_{\mathbb{G}}$ consists of terms of the forms
\begin{equation}\label{elements_of_Psi_G}
    \frac{\phi_{kl}^*}{n_i^*}\sum\limits_{j\in I_{i,kl}^*}\Psi_j-\frac{\phi_{kl}^*}{n_i}\sum\limits_{j\in I_{i,kl}}\Psi_j, \quad \nu_k^*\left(1_{\{g_i^*=k\}}-1_{\{g_i=k\}}\right)\Psi_i,
\end{equation}
for $i\in[d]$ and $k, l\in[K]$. If $n_i^*=0$, then $n_i=0$ by Assumption~\ref{assumption_sparsities}, and both $I_{i,kl}$ and $I_{i,kl}^*$ are empty. Hence, both network averages below are zero and the desired bound holds trivially. If $n_i^*\geq1$ but $n_i=0$, then $I_{i,kl}=\emptyset$ and, using the convention $\frac{1}{n_i}=0$, we get
\[ \left\|\frac{\phi_{kl}^*}{n_i}\sum_{j\in I_{i,kl}}\Psi_j-\frac{\phi_{kl}^*}{n_i^*}\sum_{j\in I_{i,kl}^*}\Psi_j\right\|_F\leq\phi_{\max}^*\frac{|I_{i,kl}^*|}{n_i^*}\sqrt{\frac{T}{1-C^{*2}}}\leq\phi_{\max}^*\sqrt{\frac{T}{1-C^{*2}}}, \]
because $|I_{i,kl}^*|\leq n_i^*$. Thus, it remains only to consider the case $1\leq n_i\leq n_i^*$, for which
\begin{align*}
    \left\|\frac{\phi_{kl}^*}{n_i}\sum\limits_{j\in I_{i,kl}}\Psi_j-\frac{\phi_{kl}^*}{n_i^*}\sum\limits_{j\in I_{i,kl}^*}\Psi_j\right\|_F &= \left\|\left(\frac{\phi_{kl}^*}{n_i}-\frac{\phi_{kl}^*}{n_i^*}\right)\sum\limits_{j\in I_{i,kl}}\Psi_j+\frac{\phi_{kl}^*}{n_i^*}\left(\sum\limits_{j\in I_{i,kl}}\Psi_j-\sum\limits_{j\in I_{i,kl}^*}\Psi_j\right)\right\|_F \\[5pt] &\leq
    \left|\frac{\phi_{kl}^*}{n_i}-\frac{\phi_{kl}^*}{n_i^*}\right|\left\|\sum\limits_{j\in I_{i,kl}}\Psi_j\right\|_F+\frac{\phi_{\max}^*}{n_i^*}\left\|\sum\limits_{j\in I_{i,kl}}\Psi_j-\sum\limits_{j\in I_{i,kl}^*}\Psi_j\right\|_F \\[5pt] &\leq
    \phi_{\max}^*\left|\frac{1}{n_i}-\frac{1}{n_i^*}\right||I_{i,kl}|\sqrt{\frac{T}{1-C^{*2}}}+\phi_{\max}^*\frac{|I_{i,kl}\triangle I_{i,kl}^*|}{n_i^*}\sqrt{\frac{T}{1-C^{*2}}} \\[5pt] &\leq
    \phi_{\max}^*\left|1-\frac{n_i}{n_i^*}\right|\sqrt{\frac{T}{1-C^{*2}}}+\phi_{\max}^*\frac{n_i+n_i^*}{n_i^*}\sqrt{\frac{T}{1-C^{*2}}} \\[5pt] &\leq
    3\phi_{\max}^*\sqrt{\frac{T}{1-C^{*2}}},
\end{align*}
where we used $|I_{i,kl}|\leq n_i$ and Assumption~\ref{assumption_sparsities}.

For the second term in \eqref{elements_of_Psi_G}, we have
\begin{align*}
    \left\| \nu_k^*\left(1_{\{g_i^*=k\}}-1_{\{g_i=k\}}\right)\Psi_i \right\|_F &= |\nu_k^*|\left\| \left(1_{\{g_i^*=k\}}-1_{\{g_i=k\}}\right)\Psi_i \right\|_F\leq2\nu_{\max}^*\|\Psi_i\|_F\leq2\nu_{\max}^*\sqrt{\frac{T}{1-C^{*2}}}.
\end{align*}
Observe next that
\[ \|\Psi_{\mathbb{G}}\|_F^2=\sum_{i=1}^d\|(\Psi_{\mathbb{G}})_{i\bullet}\|_F^2, \]
where $(\Psi_{\mathbb{G}})_{i\bullet}$ denotes the $i$-th block of the matrix $\Psi_{\mathbb{G}}$, namely, 
\[ (\Psi_{\mathbb{G}})_{i\bullet}=\sum_{k,l=1}^K\left( \frac{\phi_{kl}^*}{n_i^*}\sum_{j\in I_{i,kl}^*}\Psi_j-\frac{\phi_{kl}^*}{n_i}\sum_{j\in I_{i,kl}}\Psi_j \right)+\dots+\sum_{k=1}^K\nu_k^*\left(1_{\{g_i^*=k\}}-1_{\{g_i=k\}}\right)\Psi_i. \]
The triangle inequality together with the previous bounds shows that
\begin{align*}
    \|(\Psi_{\mathbb{G}})_{i\bullet}\|_F &\leq\sum_{k,l=1}^K\left\| \frac{\phi_{kl}^*}{n_i^*}\sum_{j\in I_{i,kl}^*}\Psi_j-\frac{\phi_{kl}^*}{n_i}\sum_{j\in I_{i,kl}}\Psi_j \right\|_F+\sum_{k=1}^K\left\| \nu_k^*\left(1_{\{g_i^*=k\}}-1_{\{g_i=k\}}\right)\Psi_i \right\|_F \\[5pt] &\leq
    \sum_{k,l=1}^K3\phi_{\max}^*\sqrt{\frac{T}{1-C^{*2}}}+\sum_{k=1}^K2\nu_{\max}^*\sqrt{\frac{T}{1-C^{*2}}}      \\[5pt] &=
    K\left( 3K\phi_{\max}^*+2\nu_{\max}^* \right)\sqrt{\frac{T}{1-C^{*2}}}.
\end{align*}
Since the bound does not depend on $i\in[d]$, using Lemma \ref{lemma_spectral_norm_stacked} we get
\begin{align}\label{bound_on_PsiG_F_proof}
    \|\Psi_{\mathbb{G}}\|_F^2 &= \sum_{i=1}^d\|(\Psi_{\mathbb{G}})_{i\bullet}\|_F^2 \leq
    \frac{dTK^2}{1-C^{*2}}\left(3K\phi_{\max}^*+2\nu_{\max}^*\right)^2.
\end{align}
For the spectral norm of $\Psi_{\mathbb{G}}$, we repeat the previous arguments with the only difference that now we have $\|\Psi_i\|\leq\frac{1}{1-C^*}$ instead of $\|\Psi_i\|_F\leq\sqrt{\frac{T}{1-C^{*2}}}$, for $i\in[d]$. Therefore, we get
\begin{align}\label{bound_on_PsiG_spectral_proof}
    \|\Psi_{\mathbb{G}}\|&\leq\frac{\sqrt{d}}{1-C^*}K\left(3K\phi_{\max}^*+2\nu_{\max}^*\right).
\end{align}
Since $\sqrt{1-C^{*2}}\geq1-C^*$, the inequalities \eqref{bound_on_PsiG_F_proof} and \eqref{bound_on_PsiG_spectral_proof} yield \eqref{lemma_FrobSpec_ineq_Psi_G_spectral_Frob}.

We now turn to the matrices $\widetilde{\Psi}_{\mathbb{G},kl}$, for $k, l\in[K]$. Let $\frac{1}{n_i}\sum_{j\in I_{i,kl}}\Psi_j$ denote an element of $\widetilde{\Psi}_{\mathbb{G},kl}$, for some $i\in[d]$. If $n_i=0$, then this element is zero by convention. Suppose, therefore, that $n_i\geq1$. Then, using $|I_{i,kl}|\leq n_i$ and $\|\Psi_j\|_F\leq\sqrt{\frac{T}{1-C^{*2}}}$, we get
\[ \left\| \frac{1}{n_i}\sum_{j\in I_{i,kl}}\Psi_j \right\|_F\leq\frac{|I_{i,kl}|}{n_i}\sqrt{\frac{T}{1-C^{*2}}}\leq\sqrt{\frac{T}{1-C^{*2}}}. \]
Lemma \ref{lemma_spectral_norm_stacked} now immediately yields $\|\widetilde{\Psi}_{\mathbb{G},kl}\|_F^2\leq\frac{dT}{1-C^{*2}}$.
By using $\|\Psi_j\|\leq\frac{1}{1-C^*}$, we get similarly $\|\widetilde{\Psi}_{\mathbb{G},kl}\|\leq\frac{\sqrt{d}}{1-C^*}$.
Using $\sqrt{1-C^{*2}}\geq1-C^*$, we derive \eqref{lemma_FrobSpec_ineq_Psi_tilda_kl}.
Finally, the bounds on the norms of $\widetilde{\Psi}_{\mathbb{G},k}$ are identical to the ones for $\widetilde{\Psi}_{\mathbb{G},kl}$, since $|1_{\{g_i=k\}}|\leq1$ for every $i\in[d]$ and $k\in[K]$.
\end{proof}

\subsection{Homogeneity fusion estimation}\label{appendix_homogfusionestimation}

The following lemma will be used to lower bound $\alpha_{\min}$ with high probability in Proposition \ref{prop.cmin_lower_bounded_by_gammamin}.

\begin{lemma}\label{concentration_lemma_VAR}
    For $u\in\mathbb{R}^{d^2}$, set $u=(u'_1,\dots,u'_d)'\in\mathbb{R}^{d^2}$ such that $u_i\in\mathbb{R}^d$ for $i\in[d]$. Then, for any $\eta>0$ and any $r_1,\dots,r_d\in[d]$,
    \begin{align}\label{eqn:concentration_lemma_VAR}
        &\mathbb{P}\left( \inf\limits_{u\neq0,\,\|u_i\|_0\leq r_i,\, i\in[d]} \frac{u'Z'Zu}{T\|u\|_2^2}\geq \lambda_{\min}\left( \Gamma_0\right)-2\pi\mathcal{M}(f_Y, r_{\natural})\eta \right) \geq \nonumber \\[5pt] &\hspace{10mm} 1-2\exp\left( -cT(\eta\wedge\eta^2)+\log d+\max\limits_{i\in[d]}\left\{r_i\left(\log d\wedge\log\left(\frac{21ed}{r_i}\right)\right)\right\} \right),
    \end{align}
    for some absolute constant $c>0$, where $\mathcal{M}(f_Y, r_{\natural})$ is defined as in \eqref{defn-M(fY,s_dag}.
\end{lemma}

\begin{proof}
    Observe that
    \begin{align*}
        u'\frac{Z'Z}{T}u &= \sum_{i=1}^du'_i\frac{X'X}{T}u_i = \sum_{i=1}^du'_i\left( \frac{X'X}{T}-\mathbb{E}\left[ \frac{X'X}{T} \right] \right)u_i+\sum_{i=1}^du'_i\mathbb{E}\left[ \frac{X'X}{T} \right]u_i \\[5pt]
        &\geq \sum_{i=1}^du'_i\left( \frac{X'X}{T}-\mathbb{E}\left[ \frac{X'X}{T} \right] \right)u_i+\lambda_{\min}\left(\mathbb{E}\left[ \frac{X'X}{T} \right]\right)\sum_{i=1}^d\|u_i\|_2^2 \\[5pt]
        &= \sum_{i=1}^du'_i\left( \frac{X'X}{T}-\Gamma_0 \right)u_i+\lambda_{\min}\left(\Gamma_0\right)\|u\|_2^2.
    \end{align*}
    For each $i\in[d]$, define
    \[ S_i=\sup_{\|v\|_2=1,\,\|v\|_0\leq r_i}\left|v'\left(\frac{X'X}{T}-\Gamma_0\right)v\right|. \]
    For every admissible $u\neq0$, the definition of $S_i$ gives $u_i'(X'X/T-\Gamma_0)u_i\geq-S_i\|u_i\|_2^2$ for each $i$, by applying it to $u_i/\|u_i\|_2$ when $u_i\neq0$ and using equality when $u_i=0$. Substituting these bounds into the lower bound for $u'Z'Zu/T$ above and dividing by $\|u\|_2^2$, we obtain
    \[ \frac{u'Z'Zu}{T\|u\|_2^2}\geq\lambda_{\min}(\Gamma_0)-\sum_{i=1}^d S_i\frac{\|u_i\|_2^2}{\|u\|_2^2}\geq\lambda_{\min}(\Gamma_0)-\max_{i\in[d]}S_i, \]
    where in the last inequality we used that the weights are nonnegative and sum to one. Taking the infimum gives
    \begin{equation}\label{ineq:lemma_inf_lower_bound}
        \inf_{\substack{u\neq0\\\|u_i\|_0\leq r_i,\ i\in[d]}}\frac{u'Z'Zu}{T\|u\|_2^2}\geq\lambda_{\min}(\Gamma_0)-\max_{i\in[d]}S_i.
    \end{equation}
    Using Proposition 2.4(a) in \cite{basumichailidis2015}, we get for any $\eta>0$, $i\in[d]$, and fixed $v$ with $\|v\|_2=1$ and $\|v\|_0\leq r_i$,
    \begin{equation}\label{ineq:BasuMich_Prop2.4.}
        \mathbb{P}\left( \left|v'\left(\frac{X'X}{T}-\Gamma_0\right)v\right|\geq2\pi\mathcal{M}(f_Y,r_i)\eta \right)\leq 2e^{-cT(\eta\wedge\eta^2)},
    \end{equation}
    for some absolute constant $c>0$. Lemma F.2 in the supplement to \cite{basumichailidis2015} yields
    \begin{equation}\label{ineq:BasuMich_Prop2.4._sup_pereqn}
        \mathbb{P}\left( S_i\geq2\pi\mathcal{M}(f_Y,r_i)\eta \right)\leq2\exp\left(-cT(\eta\wedge\eta^2)+r_i\left(\log d\wedge\log\left(\frac{21ed}{r_i}\right)\right)\right).
    \end{equation}
    On the event that $S_i<2\pi\mathcal{M}(f_Y,r_i)\eta$ for every $i\in[d]$, we have $\max_{i\in[d]}S_i\leq2\pi\mathcal{M}(f_Y,r_\natural)\eta$ by \eqref{defn-M(fY,s_dag}. Thus, \eqref{ineq:lemma_inf_lower_bound} gives the desired lower bound on the infimum. By the union bound and \eqref{ineq:BasuMich_Prop2.4._sup_pereqn}, the probability of the complement of this event is at most
    \begin{align*}
        &2\sum_{i=1}^d\exp\left(-cT(\eta\wedge\eta^2)+r_i\left(\log d\wedge\log\left(\frac{21ed}{r_i}\right)\right)\right)\\[5pt]
        &\hspace{5mm}\leq2\exp\left(-cT(\eta\wedge\eta^2)+\log d+\max\limits_{i\in[d]}\left\{r_i\left(\log d\wedge\log\left(\frac{21ed}{r_i}\right)\right)\right\}\right).
    \end{align*}
    This proves \eqref{eqn:concentration_lemma_VAR}.
\end{proof}

\begin{remark}\label{remark-pereqn_vs_overall}
    Lemma \ref{concentration_lemma_VAR} adopts a ``per-equation'' point of view by considering $\|u_i\|_0\leq r_i$, $i\in[d]$. To compare this with an ``altogether'' formulation, set $r_{\Sigma}=\sum_{i=1}^d r_i$. Then,
    \[ \left\{u\neq0:\|u_i\|_0\leq r_i,\ i\in[d]\right\}\subseteq\left\{u\neq0:\|u\|_0\leq r_{\Sigma}\right\}. \]
    For a fixed $u$ satisfying $\|u\|_0\leq r_{\Sigma}$, Proposition 2.4(a) of \cite{basumichailidis2015}, monotonicity of $\mathcal{M}(f_Y,\cdot)$, and a union bound over the $d$ equations give
    \begin{align}\label{ineq:BasuMich_Prop2.4.union_bound}
        &\mathbb{P}\left(\left|\sum_{i=1}^du_i'\left(\frac{X'X}{T}-\Gamma_0\right)u_i\right|\geq2\pi\mathcal{M}(f_Y,r_{\Sigma})\eta\|u\|_2^2\right) \nonumber \\[5pt]
        &\hspace{5mm}\leq\mathbb{P}\left(\sum_{i=1}^d\left|u_i'\left(\frac{X'X}{T}-\Gamma_0\right)u_i\right|\geq2\pi\mathcal{M}(f_Y,r_{\Sigma})\eta\sum_{i=1}^d\|u_i\|_2^2\right) \nonumber \\[5pt]
        &\hspace{5mm}\leq2d e^{-cT(\eta\wedge\eta^2)}=2e^{-cT(\eta\wedge\eta^2)+\log d}.
    \end{align}
    Arguing as in the proof of Lemma \ref{concentration_lemma_VAR}, the event
    \[ \inf_{\substack{u\neq0\\\|u\|_0\leq r_{\Sigma}}}\frac{u'Z'Zu}{T\|u\|_2^2}\geq\lambda_{\min}(\Gamma_0)-2\pi\mathcal{M}(f_Y,r_{\Sigma})\eta \]
    takes place with probability at least
    \[ 1-2\exp\left(-cT(\eta\wedge\eta^2)+\log d+r_{\Sigma}\min\left\{2\log d,\,\log\left(\frac{21ed^2}{r_{\Sigma}}\right)\right\}\right). \]
    Thus, the per-equation formulation is sharper in two respects:
    \[ \mathcal{M}(f_Y,r_\natural)\leq\mathcal{M}(f_Y,r_{\Sigma}) \]
    and
    \[ \max_{i\in[d]}r_i\left(\log d\wedge\log\frac{21ed}{r_i}\right)\leq r_{\Sigma}\left(2\log d\wedge\log\frac{21ed^2}{r_{\Sigma}}\right). \]
\end{remark}

\vspace{0.3cm}
\begin{proof}[Proof of Proposition \ref{prop.cmin_lower_bounded_by_gammamin}:]
    For every $B\in\Theta(K^*,s_\natural^*)$, Assumption~\ref{assumption_sparsities} implies that $\|(\beta-\beta^*)_i\|_0\leq n_i+n_i^*+1\leq 2n_i^*+1$. Consequently, $\|(\beta-\beta^*)_i\|_0\leq r_i^*$, $i\in[d]$. Applying Lemma~\ref{concentration_lemma_VAR} with $u=\beta-\beta^*$ and $\zeta_4=\frac{\lambda_{\min}(\Gamma_0)}{4\pi\mathcal{M}(f_Y,r_\natural^*)}$, we obtain that
    \[ \frac{\|Z(\beta-\beta^*)\|_2^2}{T}=(\beta-\beta^*)'\frac{Z'Z}{T}(\beta-\beta^*)\geq\frac{\lambda_{\min}(\Gamma_0)}{2}\|\beta-\beta^*\|_2^2 \]
    with probability at least 
    \begin{equation}\label{probability_in_Prop2.4}
        1-2\exp\left( -cT(\zeta_4\wedge\zeta_4^2)+\log d + \max\limits_{i\in[d]}\left\{r_i^*\left(\log d\wedge\log\left(\frac{21ed}{r_i^*}\right)\right)\right\} \right).
    \end{equation}
    Since $\rho(\mathbb{G}, \mathbb{G}^*)\leq d-\lceil{\frac{d}{K}\rceil}+2s^*\leq3(d\vee s^*)$ from Lemma \ref{lemma_rho-upperbound}, the probability
    \begin{align}\label{c_min-ineq}
        &\mathbb{P}\left( \alpha_{\min}\geq\frac{\lambda_{\min}(\Gamma_0)}{6(d\vee s^*)}\inf\limits_{\substack{B\in\Theta(K^*,\, s_\natural^*) \\ \mathbb{G}\nsim\mathbb{G}^*}}\|\beta-\beta^*\|_2^2 \right) 
    \end{align}
    is lower bounded by \eqref{probability_in_Prop2.4}.
    
    Now, for $B\in\Theta(K^*,s_\natural^*)$ satisfying $\mathbb{G}\nsim\mathbb{G}^*$, consider separately the cases (i) $A\neq A^*$ and (ii) $A=A^*$. In case (i), the restriction $n_i\leq n_i^*$ implies that there must exist at least one pair $(i,j)$ such that $a_{ij}^*=1$ and $a_{ij}=0$. Indeed, if every true edge were retained, then $n_i\geq n_i^*$ for every $i$; together with $n_i\leq n_i^*$, this would imply that no true edge was removed and no additional edge was introduced, contradicting $A\neq A^*$. For such a missing true edge, we get $|b_{ij}-b_{ij}^*|=|b_{ij}^*|\geq\gamma_{\min}^{(1)}\geq\gamma_{\min}$, and thus, $\|\beta-\beta^*\|_2^2\geq\gamma_{\min}^2$. In case (ii), $A=A^*$ and hence $\mathcal{G}\nsim\mathcal{G}^*$. Since the fitted and true partitions both have $K=K^*$ groups, there must exist two nodes $i,i'\in[d]$ such that $g_i=g_{i'}$ but $g_i^*\neq g_{i'}^*$. Indeed, if no fitted group contained nodes from two different true groups, the two partitions would coincide up to a permutation of their labels. Because $g_i=g_{i'}$, we have $b_{ii}=\nu_{g_i}=\nu_{g_{i'}}=b_{i'i'}$. Therefore,
    \begin{align*}
        \max\left\{|b_{ii}-b_{ii}^*|, |b_{i'i'}-b_{i'i'}^*| \right\} &\geq\frac12|b_{ii}^*-b_{i'i'}^*|=\frac12|\nu_{g_i^*}^*-\nu_{g_{i'}^*}^*|\geq\frac{\gamma_\nu}{2}\geq\frac{\gamma_{\min}^{(2)}}{2}\geq\frac{\gamma_{\min}}{2}.
    \end{align*}
    Hence, $\|\beta-\beta^*\|_2^2\geq\frac{\gamma_{\min}^2}{4}$.
    
    Combining cases (i) and (ii), we obtain
    \[ \inf_{\substack{B\in\Theta(K^*,s_\natural^*)\\\mathbb{G}\nsim\mathbb{G}^*}}\|\beta-\beta^*\|_2^2\geq\frac{\gamma_{\min}^2}{4}. \]
    Together with \eqref{c_min-ineq}, this shows that
    \[ \mathbb{P}\left(\alpha_{\min}\geq\frac{\lambda_{\min}(\Gamma_0)}{24(d\vee s^*)}\gamma_{\min}^2\right) \]
    is lower bounded by \eqref{probability_in_Prop2.4}. 
\end{proof}

\begin{remark}
    The quantity $\eta=\frac{\lambda_{\min}(\Gamma_0)}{4\pi\mathcal{M}(f_Y, r_\natural^*)}$ appears in the probability bound \eqref{eqn:cmin_and_gammamin} and will carry over to the main results of the paper. It does not depend on $T$ but potentially does so on $d$ through the underlying model. To understand the order of $\eta$, consider its components $\lambda_{\min}(\Gamma_0)$ and $\mathcal{M}(f_Y, r_\natural^*)$. An observation on p.\ 1543 of \cite{basumichailidis2015} gives
    \begin{equation}\label{ineq_littlem_bigM}
        m(f_Y)\leq\mathcal{M}(f_Y, 1)\leq\mathcal{M}(f_Y, r_\natural^*)\leq\mathcal{M}(f_Y),
    \end{equation}
    where $m(f_Y)$ and $\mathcal{M}(f_Y)$ are defined in \eqref{M_cal}. Relation (2.6) and Proposition 2.3 in \cite{basumichailidis2015} yield 
    \begin{equation}\label{ineq_lambdaminGamma}
        \frac{\lambda_{\min}(\Sigma_\varepsilon)}{\mu_{\max}(\mathcal{B}^*)}\leq2\pi m(f_Y)\leq\lambda_{\min}(\Gamma_0)\leq2\pi\mathcal{M}(f_Y)\leq\frac{\lambda_{\max}(\Sigma_\varepsilon)}{\mu_{\min}(\mathcal{B}^*)},
    \end{equation}
    where $\mu_{\min}(\mathcal{B}^*)$ and $\mu_{\max}(\mathcal{B}^*)$ are defined in \eqref{M_max_M_min}. In our case, $\lambda_{\min}(\Sigma_\varepsilon)=\lambda_{\max}(\Sigma_\varepsilon)=\sigma^2$. Inequalities \eqref{ineq_littlem_bigM} and \eqref{ineq_lambdaminGamma} imply
    \begin{equation}\label{ineq_on_eta}
        \frac{\mu_{\min}(\mathcal{B}^*)}{2\mu_{\max}(\mathcal{B}^*)}\leq\eta=\frac{\lambda_{\min}(\Gamma_0)}{4\pi\mathcal{M}(f_Y, r_\natural^*)}\leq\frac{\mu_{\max}(\mathcal{B}^*)}{2\mu_{\min}(\mathcal{B}^*)}.
    \end{equation}
    To bound $\mu_{\min}(\mathcal{B}^*)$ and $\mu_{\max}(\mathcal{B}^*)$ in \eqref{ineq_on_eta}, if $B^*$ is diagonalizable, we can use Proposition 2.2 of \cite{basumichailidis2015} to write 
    \begin{equation}\label{ineq_BasuMich_Prop2.2}
         \frac{(1-\rho(B^*))^2}{\|P\|^2\|P^{-1}\|^2}\leq\mu_{\min}(\mathcal{B}^*)\leq\mu_{\max}(\mathcal{B}^*)\leq\left(1+\frac{\|B^*\|_\infty+\|B^*\|_1}{2}\right)^2\leq Cs^{*2},
     \end{equation}
     where $P$ is the matrix consisting of eigenvectors of $B^*$. For example, for symmetric $B^*$, $P$ consists of orthonormal vectors and $P^{-1}=P^*$, so that $\|P\|=\|P^{-1}\|=1$. The last bound in \eqref{ineq_BasuMich_Prop2.2} for a constant $C>0$ follows from the following observations: we have $\|B^*\|_\infty\leq C^*$ from Proposition \ref{prop-stationarity} and recalling the definition of $\nu_{\max}^*$ and $\phi_{\max}^*$ from \eqref{phi_max_nu_max}, $\|B^*\|_1=\max_{j\in[d]}\sum_{i=1}^d|b_{ij}^*|\leq\max_{j\in[d]}(\nu_{\max}^*+\phi_{\max}^*\sum_{i=1}^da_{ij}^*/n_i^*)\leq\nu_{\max}^*+\phi_{\max}^*s^*$, where we used $a_{ij}^*/n_i^*\leq a_{ij}^*$ under our zero-degree convention, and $\sum_{i=1}^da_{ij}^*\leq s^*$. The bounds \eqref{ineq_on_eta} and \eqref{ineq_BasuMich_Prop2.2} can now be combined to shed light on the order of $\eta$.
\end{remark}

\vspace{0.3cm}
\noindent\textit{Technical details of Example~\ref{example-alphamin-known-network}:} Fix $\mathcal G\nsim\mathcal G^*$ and relabel its two groups so as to minimize the number of misclassified nodes. Denote $a=|G_1\cap G_1^*|$, $b=|G_1\cap G_2^*|$,
$r=|G_2\cap G_1^*|$, and $e=|G_2\cap G_2^*|$, and let
$m=b+r$. Since the labels are optimally aligned, we have $1\leq m\leq d/2$.
    
We first compare the coefficient vectors. The contribution of the diagonal coefficients to $\|\beta-\beta^*\|_2^2$ is bounded below by
\begin{align}\label{eq:known-network-diagonal-signal}
    &\inf_{\nu_1,\nu_2\in\mathbb R}\Big[a(\nu_1-\nu_1^*)^2+b(\nu_1-\nu_2^*)^2+r(\nu_2-\nu_1^*)^2+e(\nu_2-\nu_2^*)^2\Big] \nonumber \\[3pt] &\hspace{5mm}
    =\inf_{\nu_1\in\mathbb R}\Big[a(\nu_1-\nu_1^*)^2+b(\nu_1-\nu_2^*)^2\Big]+\inf_{\nu_2\in\mathbb R}\Big[r(\nu_2-\nu_1^*)^2+e(\nu_2-\nu_2^*)^2\Big]
    \nonumber \\[3pt] &\hspace{5mm}=\left(\frac{ab}{a+b}+\frac{re}{r+e}\right)(\nu_1^*-\nu_2^*)^2,
\end{align}
where we used that the function $x\mapsto a(x-u)^2+b(x-v)^2$ is minimized at $x=\frac{au+bv}{a+b}$, with minimum value $\frac{ab}{a+b}(u-v)^2$. We claim that
\begin{equation}\label{abre_ineq}
    \frac{ab}{a+b}+\frac{re}{r+e}\geq\frac{\kappa^2}{2}m.
\end{equation}
To see this, first suppose that $r\leq\frac{|G_1^*|}{2}$ and $b\leq\frac{|G_2^*|}{2}$. Then, $a=|G_1^*|-r\geq\frac{|G_1^*|}{2}\geq\frac{\kappa d}{2}$ and $e=|G_2^*|-b\geq\frac{|G_2^*|}{2}\geq\frac{\kappa d}{2}$, and, since $a+b\leq d$ and $r+e\leq d$, we have
\[ \frac{ab}{a+b}+\frac{re}{r+e}\geq\frac{ab+re}{d}\geq\frac{\kappa}{2}(b+r)=\frac{\kappa}{2}m\geq\frac{\kappa^2}{2}m, \]
since $0<\kappa<1$. If instead $r>\frac{|G_1^*|}{2}$, then $b\leq\frac{|G_2^*|}{2}$, since otherwise we would have $m=b+r>d/2$, contradicting our assumption at the beginning of the proof. Consequently, $e=|G_2^*|-b\geq\frac{|G_2^*|}{2}\geq\frac{\kappa d}{2}$ and $r>\frac{|G_1^*|}{2}\geq\frac{\kappa d}{2}\geq\kappa m$, and hence, $\frac{re}{r+e}\geq\frac{re}{d}\geq\frac{\kappa^2}{2}m$. If $b>\frac{|G_2^*|}{2}$ and $r\leq\frac{|G_1^*|}{2}$, then $a=|G_1^*|-r\geq\frac{|G_1^*|}{2}\geq\frac{\kappa d}{2}$ and $b>\frac{|G_2^*|}{2}\geq\frac{\kappa d}{2}\geq\kappa m$, so symmetrically we get $\frac{ab}{a+b}\geq\frac{ab}{d}\geq\frac{\kappa^2}{2}m$.
    
Combining \eqref{eq:known-network-diagonal-signal} with \eqref{abre_ineq} and $\gamma_\nu\geq\gamma_{\min}$, we obtain
\begin{equation}\label{eq:known-network-beta-signal}
    \inf_{\beta:\,\mathbb G(\beta)=\mathbb G}\|\beta-\beta^*\|_2^2\geq\frac{\kappa^2}{2}m\gamma_\nu^2\geq\frac{\kappa^2}{2}m\gamma_{\min}^2.
\end{equation}
    
Next, recall the definition of $\rho(\mathbb G,\mathbb G^*)$ in \eqref{distance_rho}. In our case, the network term equals zero. Under the chosen label alignment, the group-mismatch component is $m$. An edge can contribute to the group-pair mismatch component only if at least one of its endpoints is among the $m$ misclassified nodes. Since both the maximum in-degree and the maximum out-degree are at most $q$, the number of such directed edges is at most $2qm$. Therefore,
\begin{equation}\label{eq:known-network-rho-upper}
    \rho(\mathbb G,\mathbb G^*)\leq(1+2q)m.
\end{equation}
Combining \eqref{eq:known-network-beta-signal} and \eqref{eq:known-network-rho-upper}, we obtain
\begin{equation}\label{eq:known-network-normalized-signal}
    \inf_{\beta:\,\mathbb G(\beta)=\mathbb G}\frac{\|\beta-\beta^*\|_2^2}{\rho(\mathbb G,\mathbb G^*)}\geq\frac{\kappa^2}{2(1+2q)}\gamma_{\min}^2.
\end{equation}
    
Because $A=A^*$, every row of $\beta-\beta^*$ has at most $q+1$ nonzero entries: at most $q$ off-diagonal network coefficients and one diagonal coefficient. Lemma~\ref{concentration_lemma_VAR}, applied with $n_i=q+1$ for every $i\in[d]$ and $\eta=\frac{\lambda_{\min}(\Gamma_0)}{4\pi\mathcal M(f_Y,q+1)}$, therefore gives, with the probability stated in Example~\ref{example-alphamin-known-network},
\begin{equation}\label{lower_bound_example_lemma_use}
    \frac{u'Z'Zu}{T\|u\|_2^2}\geq\frac12\lambda_{\min}(\Gamma_0)
\end{equation}
uniformly over all non-zero vectors $u=(u'_1,\dots,u'_d)'$ satisfying $\|u_i\|_0\leq q+1$, $i\in[d]$. On the event \eqref{lower_bound_example_lemma_use}, using \eqref{eq:known-network-normalized-signal}, we obtain 
\begin{equation}\label{ratio_lower_bound_example_proof}
    \frac{\inf_{\beta:\,\mathbb{G}(\beta)=\mathbb{G}}\|Z(\beta-\beta^*)\|_2^2}{T\rho(\mathbb G,\mathbb G^*)}\geq\frac12\lambda_{\min}(\Gamma_0)\inf_{\beta:\,\mathbb G(\beta)=\mathbb G}\frac{\|\beta-\beta^*\|_2^2}{\rho(\mathbb G,\mathbb G^*)}\geq\frac{\kappa^2}{4(1+2q)}\lambda_{\min}(\Gamma_0)\gamma_{\min}^2.
\end{equation}
Taking the infimum in \eqref{ratio_lower_bound_example_proof} over all admissible misspecified groupings proves the result.
\qed

\vspace{0.3cm}
Before we prove Theorem \ref{thm-misspecification-probability}, we introduce some important quantities and prove an intermediate result.
First, for the VAR model \eqref{GNAR_model_VAR_form} we define the polynomial $\mathcal{B}^*(z)=I-B^*z$, as well as
\begin{align}
\mathcal{M}(f_Y) &= \esssup_{\theta \in [-\pi, \pi]} \lambda_{\max}(f_Y(\theta)), \quad m(f_Y) = \essinf_{\theta \in [-\pi, \pi]} \lambda_{\min}(f_Y(\theta)), \label{M_cal} \\
\mu_{\max}(\mathcal{B}^*) &= \max_{|z|=1} \lambda_{\max}\left(\mathcal{B}^{*\dag}(z) \mathcal{B}^*(z)\right), \quad \mu_{\min}(\mathcal{B}^*) = \min_{|z|=1} \lambda_{\min}\left(\mathcal{B}^{*\dag}(z) \mathcal{B}^*(z)\right),\label{M_max_M_min} 
\end{align}
where the $\dag$ notation denotes the Hermitian transpose.
Relation (2.6) in \cite{basumichailidis2015}, p.\ 1544, gives
\[ \frac{\lambda_{\min}(\Sigma_\varepsilon)}{2\pi\mu_{\max}(\mathcal{B}^*)}\leq m(f_Y)\leq\mathcal{M}(f_Y) \leq \frac{\lambda_{\max}(\Sigma_\varepsilon)}{2\pi\mu_{\min}(\mathcal{B}^*)}. \]
Following the proof of Proposition 3 in \cite{basu2019low}, we establish the following high-probability bounds.

\begin{prop}\label{prop.lambda_min_lower_bound}
    For any $T\geq1$ and $\eta>0$,
    \[ \mathbb{P}\left( \lambda_{\min}\left(\frac{Z'Z}{T}\right)>\lambda_{\min}(\Gamma_0)-4\pi\eta\mathcal{M}(f_Y) \right)\geq1-2e^{-cT(\eta\wedge\eta^2)+d\log 9} \]
    and
    \[ \mathbb{P}\left( \lambda_{\max}\left(\frac{Z'Z}{T}\right)<\lambda_{\max}(\Gamma_0)+4\pi\eta\mathcal{M}(f_Y) \right)\geq1-2e^{-cT(\eta\wedge\eta^2)+d\log 9}, \]
    for some absolute constant $c>0$.
\end{prop}

\begin{proof}
    Since $Z=I_d\otimes X$, we have 
    \[ \lambda_{\min}\left( \frac{Z'Z}{T} \right)=\lambda_{\min}\left( \frac{X'X}{T} \right)=\inf_{v\in\mathbb{S}^{d-1}}v'\frac{X'X}{T}v, \]
    and similarly for $\lambda_{\max}$ and $\sup_{v\in\mathbb{S}^{d-1}}$.
    For fixed $v\in\mathbb{S}^{d-1}$ and $\eta>0$, Proposition 2.4(a) in \cite{basumichailidis2015} yields
    \[ \mathbb{P}\left( \left| v'\left(\frac{X'X}{T}-\Gamma_0\right)v \right|>2\pi\eta\mathcal{M}(f_Y) \right)\leq2e^{-cT(\eta\wedge\eta^2)}, \]
    for some constant $c>0$. Employing the discretization technique via nets shown in Exercise 4.4.3(b) of \cite{vershynin2018high}, we discretize the unit sphere $\mathbb{S}^{d-1}$ using a $\frac{1}{4}$-net of cardinality at most $9^d$ to get
    \[ \mathbb{P}\left( \sup_{v\in\mathbb{S}^{d-1}} \left| v'\left(\frac{X'X}{T}-\Gamma_0\right)v \right|>4\pi\eta\mathcal{M}(f_Y) \right)\leq2e^{-cT(\eta\wedge\eta^2)+d\log9}. \]
    Therefore,
    \[ \lambda_{\min}\left( \frac{X'X}{T} \right) = \inf_{v\in\mathbb{S}^{d-1}}\left[ v'\Gamma_0v+v'\left( \frac{X'X}{T}-\Gamma_0 \right)v \right] \geq \lambda_{\min}(\Gamma_0)-4\pi\eta\mathcal{M}(f_Y) \]
    and
    \[ \lambda_{\max}\left( \frac{X'X}{T} \right) = \sup_{v\in\mathbb{S}^{d-1}}\left[ v'\Gamma_0v+v'\left( \frac{X'X}{T}-\Gamma_0 \right)v \right] \leq \lambda_{\max}(\Gamma_0)+4\pi\eta\mathcal{M}(f_Y) \]
    with probability at least $1-2e^{-cT(\eta\wedge\eta^2)+d\log 9}$.
\end{proof}

The following linear algebra result will assist with the proof of Theorem \ref{thm-misspecification-probability}.

\begin{lemma}\label{lemma-min-eigenvalue-of-product}
    For two matrices $A\in\mathbb{R}^{n\times m}$ and $B\in\mathbb{R}^{m\times k}$, $n, m, k\in\mathbb{N}$, we have 
    \[ \lambda_{\min}(B'A'AB)\geq\lambda_{\min}(A'A)\lambda_{\min}(B'B). \]
\end{lemma}

\begin{proof}
    For $x\in\mathbb{R}^k$, we have
    \[ x'B'A'ABx=\|ABx\|_2^2\geq\lambda_{\min}(A'A)\|Bx\|_2^2\geq\lambda_{\min}(A'A)\lambda_{\min}(B'B)\|x\|_2^2, \]
    which implies the result.
\end{proof}



\vspace{0.1cm}
\begin{proof}[Proof of Theorem \ref{thm-misspecification-probability}:]
Denote the oracle estimator of $\beta$ associated with the true network-grouping parameter $\mathbb{G}^*$ by $\widehat{\beta}_{\text{ol}}=N_{\mathbb{G}^*}\widehat{\beta}_{R,\text{ol}}$, with $\widehat{\beta}_{R,\text{ol}}=(Z'_{\mathbb{G}^*}Z_{\mathbb{G}^*})^{-1}Z'_{\mathbb{G}^*}Y$. Recall also the notation $\mathbb{G}\nsim\mathbb{G}^*$ defined following \eqref{grouping_sensitivity}. A union bound yields
\begin{align}\label{proof-unionbound}
    \mathbb{P}\left( \widehat{\mathbb{G}}_{\text{hf}}\nsim \mathbb{G}^* \right) &= \mathbb{P}\left( \widehat{\beta}_{\text{hf}}\neq\widehat{\beta}_{\text{ol}} \right) \nonumber \\[5pt] &\hspace{0mm}\leq
    \sum\limits_{[\mathbb{G}]:\,\mathbb{G}\in\Theta(K^*,\,s_\natural^*),\, \mathbb{G}\nsim\mathbb{G}^*}\mathbb{P}\left( \min\limits_{\substack{\widetilde{\beta}\in\Theta(K^*,\,s_\natural^*),\,\widetilde{\mathbb{G}}\in[\mathbb{G}]}}\|Y-Z\widetilde{\beta}\|_2^2 < \|Y-Z\widehat{\beta}_{\text{ol}}\|_2^2 \right),
\end{align}
where the notation $[\mathbb{G}]$ indicates that the sum is taken over a single representative of each network-grouping parameter $\mathbb{G}$ up to permutation of group labels, ensuring that groupings differing only by relabeling are counted once. The minimum in the probability in \eqref{proof-unionbound} is taken over $\widetilde{\beta}_R$ in $\widetilde{\beta}=N_{\widetilde{\mathbb{G}}}\widetilde{\beta}_R$ for fixed $\widetilde{\mathbb{G}}$. Note that the minimum is the same for any $\widetilde{\mathbb{G}}\in[\mathbb{G}]$, since the values of $\widetilde{\beta}$ are agnostic to how the different groups are labeled. That is, we could consider $\widetilde{\mathbb{G}}=\pi(\mathbb{G})$ for any permutation $\pi$ and $\mathbb{G}\in[\mathbb{G}]$. For subsequent analysis, it will be convenient to work with a particular permutation $\widetilde{\pi}$, namely, $\widetilde{\mathbb{G}}=\widetilde{\pi}(\mathbb{G})$ such that 
\begin{equation}\label{ineq_normofN_leq_rho}
    \|N_{\widetilde{\pi}(\mathbb{G})}-N_{\mathbb{G}^*}\|^2=\min\limits_{\pi\in\Pi_K}\|N_{\pi(\mathbb{G})}-N_{\mathbb{G}^*}\|^2\leq4\rho(\mathbb{G}, \mathbb{G}^*),
\end{equation}
where the last inequality follows from Proposition \ref{prop-difference-of-Ms} and \eqref{distance_rho}. For notational simplicity, we shall write $\mathbb{G}$ for $\widetilde{\mathbb{G}}$ so that we aim to bound the probability 
\begin{equation}\label{probability-of-interest}
    \mathbb{P}\left( \min\limits_{\beta\in\Theta(K^*, s_\natural^*)}\|Y-Z\beta\|_2^2<\|Y-Z\widehat{\beta}_{\text{ol}}\|_2^2 \right)=\mathbb{P}\left( \|Y-Z\widehat{\beta}\|_2^2 < \|Y-Z\widehat{\beta}_{\text{ol}}\|_2^2 \right),
\end{equation}
where $\widehat{\beta}=N_{\mathbb{G}}\widehat{\beta}_R$ with $\widehat{\beta}_R=(Z'_{\mathbb{G}}Z_{\mathbb{G}})^{-1}Z'_{\mathbb{G}}Y$ and $\mathbb{G}$ satisfies
\begin{equation}\label{ineq_normofN_leq_rho_shorter}
    \|N_{\mathbb{G}}-N_{\mathbb{G}^*}\|^2\leq4\rho(\mathbb{G}, \mathbb{G}^*).
\end{equation}

We analyze each norm of \eqref{probability-of-interest} separately, using the projection matrix \eqref{projection_matrix_definition} corresponding to the grouping incurred by each estimator. For the oracle estimator $\widehat{\beta}_{\text{ol}}$, we have 
\begin{align}\label{l_2-error-oracle}
    \|Y-Z\widehat{\beta}_{\text{ol}}\|_2^2 &= \|Y-Z_{\mathbb{G}^*}\widehat{\beta}_{R,\text{ol}}\|_2^2 = \| (I-P_{\mathbb{G}^*})Y \|_2^2 =
    \| (I-P_{\mathbb{G}^*})(Z\beta^*+\varepsilon) \|_2^2 \nonumber \\[5pt] &=
    \| (I-P_{\mathbb{G}^*})\varepsilon\|_2^2 = \varepsilon'(I-P_{\mathbb{G}^*})^2\varepsilon = 
    \varepsilon'\varepsilon-\varepsilon'P_{\mathbb{G}^*}\varepsilon,
\end{align}
by using $(I-P_{\mathbb{G}^*})Z\beta^*=(I-P_{\mathbb{G}^*})Z_{\mathbb{G}^*}\beta_R^*=0$. For the estimator $\widehat{\beta}$, we repeat the previous arguments with $I-P_{\mathbb{G}}$ instead of $I-P_{\mathbb{G}^*}$ to get
\begin{align}\label{l_2-error-fusion}
    \|Y-Z\widehat{\beta}\|_2^2 &= Y'(I-P_{\mathbb{G}})Y = (Z\beta^*+\varepsilon)'(I-P_{\mathbb{G}})(Z\beta^*+\varepsilon) \nonumber \\[5pt] &=
    \|(I-P_{\mathbb{G}})Z\beta^*\|_2^2+2\varepsilon'(I-P_{\mathbb{G}})Z\beta^*+\varepsilon'\varepsilon-\varepsilon'P_{\mathbb{G}}\varepsilon.
\end{align}
Here, $(I-P_{\mathbb{G}})Z\beta^*=(I-P_{\mathbb{G}})Z_{\mathbb{G}^*}\beta_R^*=(Z_{\mathbb{G}^*}-Z_{\mathbb{G}}(Z'_{\mathbb{G}}Z_{\mathbb{G}})^{-1}Z'_{\mathbb{G}}Z_{\mathbb{G}^*})\beta_R^*$ does not necessarily vanish.
Therefore, the probability \eqref{probability-of-interest} of interest can be bounded as 
\begin{align}
    &\mathbb{P}\left( \|Y-Z\widehat{\beta}\|_2^2 < \|Y-Z\widehat{\beta}_{\text{ol}}\|_2^2 \right) \nonumber \\ &\hspace{5mm}=
    \mathbb{P}\left( \|(I-P_{\mathbb{G}})Z\beta^*\|_2^2+2\varepsilon'(I-P_{\mathbb{G}})Z\beta^*+\varepsilon'\varepsilon-\varepsilon'P_{\mathbb{G}}\varepsilon<\varepsilon'\varepsilon-\varepsilon'P_{\mathbb{G}^*}\varepsilon \right) \nonumber \\ &\hspace{5mm}=
    \mathbb{P}\left( \varepsilon'P_{\mathbb{G}}\varepsilon-2\varepsilon'(I-P_{\mathbb{G}})Z\beta^*>\|(I-P_{\mathbb{G}})Z\beta^*\|_2^2+\varepsilon'P_{\mathbb{G}^*}\varepsilon \right) \nonumber \\ &\hspace{5mm} \leq
    \mathbb{P}\left( \varepsilon'P_{\mathbb{G}}\varepsilon-2\varepsilon'(I-P_{\mathbb{G}})Z\beta^*>T\rho(\mathbb{G}, \mathbb{G}^*)\alpha_{\min} \right), \label{prob_of_hat_oracle}
    \end{align}
where $\alpha_{\min}$ is given in \eqref{grouping_sensitivity_projectionmatrix}, and we used $\varepsilon'P_{\mathbb{G}^*}\varepsilon\geq0$. 

\begin{remark}
    By dropping $\varepsilon'P_{\mathbb{G}}\varepsilon$ to arrive at \eqref{prob_of_hat_oracle}, we follow the proof of Theorem 2 in \cite{zhu2013simultaneous}. In contrast, \cite{wang2024supervised} work with $\varepsilon'(P_{\mathbb{G}}-P_{\mathbb{G}^*})\varepsilon$ instead of $\varepsilon'P_{\mathbb{G}}\varepsilon$ in \eqref{prob_of_hat_oracle}.
\end{remark}

The quantity $\alpha_{\min}$ in \eqref{prob_of_hat_oracle} is random but can be bounded from below by Proposition \ref{prop.cmin_lower_bounded_by_gammamin} with probability close to 1. Let 
\[ E_{\alpha}=\left\{ \alpha_{\min}\geq\alpha^* \right\} \]
be the corresponding event of interest, where $\alpha^*=\frac{\lambda_{\min}(\Gamma_0)}{24(d\vee s^*)}\gamma_{\min}^2$ depends on $d$ and the true GNAR model but not on $T$. Continuing from above, we then have
\begin{align}\label{ineq_prob_hat_oracle}
    &\mathbb{P}\left( \|Y-Z\widehat{\beta}\|_2^2 < \|Y-Z\widehat{\beta}_{\text{ol}}\|_2^2 \right) \leq \mathbb{P}\left(\varepsilon'P_{\mathbb{G}}\varepsilon-2\varepsilon'(I-P_{\mathbb{G}})Z\beta^*>\rho(\mathbb{G}, \mathbb{G}^*)\alpha^*T\right)+\mathbb{P}(E_{\alpha}^c). 
\end{align}
Since $\mathbb{P}(E_{\alpha}^c)$ can be bounded as in Proposition \ref{prop.cmin_lower_bounded_by_gammamin}, we focus on the first probability in the bound of \eqref{ineq_prob_hat_oracle}. Since
\begin{align}
    \varepsilon'(I - P_{\mathbb{G}})Z\beta^* 
    &= \varepsilon'\left( I-Z_{\mathbb{G}}(Z'_{\mathbb{G}}Z_{\mathbb{G}})^{-1}Z'_{\mathbb{G}} \right)Z_{\mathbb{G}^*}\beta_R^* \nonumber \\[10pt] &=
    \varepsilon'(Z_{\mathbb{G}^*}-Z_{\mathbb{G}})\beta_R^*-\varepsilon'Z_{\mathbb{G}}(Z'_{\mathbb{G}}Z_{\mathbb{G}})^{-1}Z'_{\mathbb{G}}(Z_{\mathbb{G}^*}-Z_{\mathbb{G}})\beta_R^* \nonumber \\[10pt] &=
    \varepsilon'\Psi_{\mathbb{G}}\varepsilon_{\bullet}-\varepsilon'Z_{\mathbb{G}}(Z'_{\mathbb{G}}Z_{\mathbb{G}})^{-1}Z'_{\mathbb{G}}(Z_{\mathbb{G}^*}-Z_{\mathbb{G}})\beta_R^*\label{decomp_of_epsilon_product}
\end{align}
by using \eqref{epsilon_quadratic_form1}, the probability of interest is bounded as
\begin{equation}\label{probability_of_interest}
    \mathbb{P}\left( \varepsilon'P_{\mathbb{G}}\varepsilon-2\varepsilon'\Psi_{\mathbb{G}}\varepsilon_{\bullet}+2\varepsilon'Z_{\mathbb{G}}(Z'_{\mathbb{G}}Z_{\mathbb{G}})^{-1}Z'_{\mathbb{G}}(Z_{\mathbb{G}^*}-Z_{\mathbb{G}})\beta_R^*>\rho(\mathbb{G}, \mathbb{G}^*)\alpha^*T \right)\leq p_1+p_2+p_3,
\end{equation}
where
\begin{equation}\label{p_1_p_2_p_3}
    \begin{aligned}
    p_1 &= \mathbb{P}\left( \varepsilon'P_{\mathbb{G}}\varepsilon>\delta_1\rho(\mathbb{G}, \mathbb{G}^*)\alpha^*T \right), \\[5pt] 
    p_2 &= \mathbb{P}\left( \varepsilon'\Psi_{\mathbb{G}}\varepsilon_{\bullet}<-\delta_2\rho(\mathbb{G}, \mathbb{G}^*)\alpha^*T \right), \\[5pt]
    p_3 &= \mathbb{P}\left( \varepsilon'Z_{\mathbb{G}}(Z'_{\mathbb{G}}Z_{\mathbb{G}})^{-1}Z'_{\mathbb{G}}(Z_{\mathbb{G}^*}-Z_{\mathbb{G}})\beta_R^*>\delta_3\rho(\mathbb{G}, \mathbb{G}^*)\alpha^*T \right)
\end{aligned}
\end{equation}
and $\delta_1,\delta_2,\delta_3>0$ satisfy $\delta_1+2\delta_2+2\delta_3=1$. We shall bound the probabilities $p_1, p_2 ,p_3$ below separately.

\begin{remark}
    Note that in the decomposition \eqref{decomp_of_epsilon_product}, $Z_{\mathbb{G}^*}$ is effectively being replaced by $Z_{\mathbb{G}^*}-Z_{\mathbb{G}}$ in two places. This replacement is an important step of the proof in the following sense. Focusing on the last term of \eqref{decomp_of_epsilon_product}, the choice to make is between considering 
    \begin{equation}\label{product_no_diff}
        Z'_{\mathbb{G}}Z_{\mathbb{G}^*}=N'_{\mathbb{G}}Z'ZN_{\mathbb{G}^*}
    \end{equation}
    and working with 
    \begin{equation}\label{product_diff}
        Z'_{\mathbb{G}}(Z_{\mathbb{G}^*}-Z_{\mathbb{G}})=N'_{\mathbb{G}}Z'Z(N_{\mathbb{G}^*}-N_{\mathbb{G}}),
    \end{equation}
    the difference being in $N_{\mathbb{G}^*}$ and $N_{\mathbb{G}^*}-N_{\mathbb{G}}$. As noted in Remark \ref{remark_normdiff_vs_norm}, $\|N_{\mathbb{G}^*}-N_{\mathbb{G}}\|$ will tend to be smaller than $\|N_{\mathbb{G}^*}\|$, and for this reason, we work with \eqref{product_diff}. Another possibility is to consider both \eqref{product_no_diff} and \eqref{product_diff}, and take the minimum of the resulting bounds.
\end{remark}

\vspace{0.3cm}
\noindent\textit{Bounding $p_1$:} Recalling that $P_{\mathbb{G}}=Z_{\mathbb{G}}(Z'_{\mathbb{G}}Z_{\mathbb{G}})^{-1}Z'_{\mathbb{G}}$, we can bound $p_1$ as
\begin{align*}
    p_1 &= \mathbb{P}\left( \varepsilon'Z_{\mathbb{G}}(Z'_{\mathbb{G}}Z_{\mathbb{G}})^{-1}Z'_{\mathbb{G}}\varepsilon>\delta_1\rho(\mathbb{G}, \mathbb{G}^*)\alpha^*T \right) \\[10pt] &\leq
    \mathbb{P}\left( \left\| (Z'_{\mathbb{G}}Z_{\mathbb{G}})^{-1} \right\|\left\|\varepsilon'Z_{\mathbb{G}}\right\|_2^2>\delta_1\rho(\mathbb{G}, \mathbb{G}^*)\alpha^*T \right) \\[10pt] &\leq
    \mathbb{P}\left( \left\| \left(Z'_{\mathbb{G}}Z_{\mathbb{G}}\right)^{-1} \right\|>\frac{2T^{-1}}{L_{-}\xi_{-}^*\lambda_{\min}(\Gamma_0)} \right) +
    \mathbb{P}\left( \left\|\varepsilon'Z_{\mathbb{G}}\right\|_2^2>\frac{1}{2}\delta_1L_{-}\xi_{-}^*\lambda_{\min}(\Gamma_0)\rho(\mathbb{G}, \mathbb{G}^*)\alpha^*T^2 \right) \\[10pt] &=:
    p_1^{(1)}+p_1^{(2)}.
\end{align*}
In order to bound $p_1^{(1)}$, with the explanations given below, we write
\begin{align}
    p_1^{(1)} &= \mathbb{P}\left( \left\| \left(\frac{Z'_{\mathbb{G}}Z_{\mathbb{G}}}{T}\right)^{-1} \right\|>\frac{2}{L_{-}\xi_{-}^*\lambda_{\min}(\Gamma_0)} \right) \nonumber \\[5pt] &= 
    \mathbb{P}\left( \lambda_{\min}\left(\frac{Z'_{\mathbb{G}}Z_{\mathbb{G}}}{T}\right)<L_{-}\xi_{-}^*\frac{\lambda_{\min}(\Gamma_0)}{2} \right) \label{prob_p1(1)_1} \\[5pt] &\leq
    \mathbb{P}\left( \lambda_{\min}(N'_{\mathbb{G}}N_{\mathbb{G}})\lambda_{\min}\left(\frac{Z'Z}{T}\right)<L_{-}\xi_{-}^*\frac{\lambda_{\min}(\Gamma_0)}{2} \right) \label{prob_p1(1)_2} \\[5pt] &=
    \mathbb{P}\left( \xi_{-}\lambda_{\min}\left(\frac{Z'Z}{T}\right)<L_{-}\xi_{-}^*\frac{\lambda_{\min}(\Gamma_0)}{2} \right) \label{prob_p1(1)_3} \\[5pt] &\leq
    \mathbb{P}\left( \lambda_{\min}\left(\frac{Z'Z}{T}\right)<\frac{\lambda_{\min}(\Gamma_0)}{2} \right) \label{prob_p1(1)_4} \\[5pt] &\leq
    2e^{-c_1T(\eta_1\wedge\eta_1^2)+d\log 9}, \label{prob_p1(1)_5} 
\end{align}
where $\eta_1=\frac{\lambda_{\min}(\Gamma_0)}{8\pi\mathcal{M}(f_Y)}$ and $c_1$ is an absolute constant.
The equality \eqref{prob_p1(1)_1} follows from the observation that for a symmetric positive definite matrix $M$, we have $\|M^{-1}\|=\frac{1}{\lambda_{\min}(M)}$. The inequality \eqref{prob_p1(1)_2} holds by Lemma \ref{lemma-min-eigenvalue-of-product}. The equality \eqref{prob_p1(1)_3} uses Proposition \ref{prop-lamba_min_G(B)}. The inequality \eqref{prob_p1(1)_4} follows from Assumption \ref{assumption_xis}. Finally, \eqref{prob_p1(1)_5} is derived from Proposition \ref{prop.lambda_min_lower_bound} by setting $\eta=\eta_1$.

For $p_1^{(2)}$, we use Lemma \ref{lemma_epsilonZG_ineq} to get 
\begin{align}
    p_1^{(2)} &\leq 2(K^2+K)\left(e^{-c_2\rho(\mathbb{G}, \mathbb{G}^*)\zeta_1^2T} + e^{-c_2 \sqrt{\rho(\mathbb{G}, \mathbb{G}^*)}\zeta_1T}\right) \label{prob_p1(2)},
\end{align}
where $\zeta_1=\sqrt{\frac{\delta_1}{2d}L_{-}\xi_{-}^*\lambda_{\min}(\Gamma_0)\alpha^*}$ and $c_2=c_2(\sigma, K, C^*)$ is a constant. Taking $c^{(1)}=\min\{c_1, c_2\}$, we obtain the bound
\begin{equation}\label{upper_bound_on_probability_p1}
    \begin{aligned}
    p_1 &\leq 2e^{-c^{(1)}T(\eta_1\wedge\eta_1^2)+d\log 9} +
    2(K^2+K)\left(e^{-c^{(1)}\rho(\mathbb{G}, \mathbb{G}^*)\zeta_1^2T} + e^{-c^{(1)}\sqrt{\rho(\mathbb{G}, \mathbb{G}^*)}\zeta_1T}\right),
\end{aligned}
\end{equation}
where $\eta_1$ and $\zeta_1$ are given following \eqref{prob_p1(1)_5} and \eqref{prob_p1(2)}, respectively.

\vspace{0.5cm}
\noindent\textit{Bounding $p_2$:} By using \eqref{epsilons_relations}, write
\[ p_2=\mathbb{P}\left(\widetilde{\varepsilon}'P'_{+}\Psi_{\mathbb{G}}P_{-}\widetilde{\varepsilon}<-\delta_2\rho(\mathbb{G},\mathbb{G}^*)\alpha^*T\right). \]
By observing that $\mathbb{E}[\widetilde{\varepsilon}'P'_{+}\Psi_{\mathbb{G}}P_{-}\widetilde{\varepsilon}]=\mathbb{E}[\varepsilon'\Psi_{\mathbb{G}}\varepsilon_{\bullet}]=0$ and applying the Hanson-Wright inequality of \cite{rudelson2013vershynin}, we can bound $p_2$ as
\begin{align*}
    p_2 &\leq e^{-c^{(2)}\,\min\left\{ \frac{\delta_2^2\rho(\mathbb{G},\mathbb{G}^*)^2\alpha^{*2}T^2}{\sigma^4\|P'_{+}\Psi_{\mathbb{G}}P_{-}\|_F^2},\,\frac{\delta_2\rho(\mathbb{G},\mathbb{G}^*)\alpha^*T}{\sigma^2\|P'_{+}\Psi_{\mathbb{G}}P_{-}\|} \right\}},
\end{align*}
for some absolute constant $c^{(2)}>0$. By using \eqref{norms_of_P_matrices} and Proposition \ref{prop-Frobenius_Spectral_norm_bounds}, we conclude that
\begin{equation}\label{upper_bound_on_probability_p2}
    \begin{aligned}
        p_2 &\leq e^{-c^{(2)}\,\min\left\{ \frac{\delta_2^2\rho(\mathbb{G},\mathbb{G}^*)^2\alpha^{*2}T^2}{\sigma^4\|\Psi_{\mathbb{G}}\|_F^2},\,\frac{\delta_2\rho(\mathbb{G},\mathbb{G}^*)\alpha^*T}{\sigma^2\|\Psi_{\mathbb{G}}\|} \right\}} \\[10pt] &\leq
        e^{-c^{(2)}\min\left\{\frac{\delta_2^2\rho(\mathbb{G}, \mathbb{G}^*)^2\alpha^{*2}}{\sigma^4\psi^2}\cdot\frac{T}{d},\,\frac{\delta_2\rho(\mathbb{G}, \mathbb{G}^*)\alpha^*}{\sigma^2\psi}\cdot\frac{T}{\sqrt{d}}\right\}} \leq
        e^{-c^{(2)}\rho(\mathbb{G}, \mathbb{G}^*)^2\zeta_2^2T}+e^{-c^{(2)}\rho(\mathbb{G}, \mathbb{G}^*)\zeta_2T},
    \end{aligned}
\end{equation}
where $\psi=\frac{K}{1-C^*}\left(3K\phi_{\max}^*+2\nu_{\max}^*\right)$ and $\zeta_2=\frac{\delta_2\alpha^*}{\sigma^2\sqrt{d}\psi}$.

\vspace{0.5cm}
\noindent\textit{Bounding $p_3$:} By using \eqref{eqn-Z_G=ZM_G}, the definitions of $\beta_R^*$, $\phi_{\max}^*$, and $\nu_{\max}^*$, and the stationarity condition in Proposition~\ref{prop-stationarity}, we have $$\|\beta_R^*\|_2\leq\sqrt{K^2(\phi_{\max}^*)^2+K(\nu_{\max}^*)^2}\leq\sqrt{K^2+K}\leq\sqrt{2}K.$$ Combining this with the inequality $\|N_{\mathbb{G}}\|^2=\xi_{+}\leq L_{+}\xi_{+}^*$ from Assumption \ref{assumption_xis} and the bound \eqref{ineq_normofN_leq_rho_shorter}, we get
\begin{align*}
    p_3 &= \mathbb{P}\left(\varepsilon'Z_{\mathbb{G}}(Z'_{\mathbb{G}}Z_{\mathbb{G}})^{-1}N'_{\mathbb{G}}Z'Z(N_{\mathbb{G}^*}-N_{\mathbb{G}})\beta_R^*>\delta_3\rho(\mathbb{G},\mathbb{G}^*)\alpha^*T \right) \\[10pt] &\leq
    \mathbb{P}\left(\|\varepsilon'Z_{\mathbb{G}}\|_2\|(Z'_{\mathbb{G}}Z_{\mathbb{G}})^{-1}\|\|N_{\mathbb{G}}\|\|Z'Z\|\|N_{\mathbb{G}^*}-N_{\mathbb{G}}\|\sqrt{2}K>\delta_3\rho(\mathbb{G},\mathbb{G}^*)\alpha^*T \right) \\[10pt] &\leq
    \mathbb{P}\left(\|\varepsilon'Z_{\mathbb{G}}\|_2\left\|\left(\frac{Z'_{\mathbb{G}}Z_{\mathbb{G}}}{T}\right)^{-1}\right\|\sqrt{L_{+}\xi_{+}^*}\left\|\frac{Z'Z}{T}\right\|\|N_{\mathbb{G}^*}-N_{\mathbb{G}}\|\sqrt{2}K>\delta_3\rho(\mathbb{G},\mathbb{G}^*)\alpha^*T \right) \\[10pt] &\leq
    \mathbb{P}\left(\|\varepsilon'Z_{\mathbb{G}}\|_2\left\|\left(\frac{Z'_{\mathbb{G}}Z_{\mathbb{G}}}{T}\right)^{-1}\right\|\lambda_{\max}\left(\frac{Z'Z}{T}\right)>\frac{\delta_3}{2\sqrt{2L_{+}\xi_{+}^*}K}\sqrt{\rho(\mathbb{G},\mathbb{G}^*)}\alpha^*T \right) \\[10pt] &\leq
    \mathbb{P}\left(\|\varepsilon'Z_{\mathbb{G}}\|_2>\frac{L_{-}\xi_{-}^*\delta_3\lambda_{\min}(\Gamma_0)\sqrt{\rho(\mathbb{G},\mathbb{G}^*)}\alpha^*}{8\sqrt{2}\lambda_{\max}(\Gamma_0)\sqrt{L_{+}\xi_{+}^*}K}T\right) \\[5pt] &\hspace{5mm}+\mathbb{P}\left( \left\| \left(\frac{Z'_{\mathbb{G}}Z_{\mathbb{G}}}{T}\right)^{-1} \right\|>\frac{2}{L_{-}\xi_{-}^*\lambda_{\min}(\Gamma_0)} \right) +
    \mathbb{P}\left( \lambda_{\max}\left(\frac{Z'Z}{T}\right)>2\lambda_{\max}(\Gamma_0) \right) \\[10pt] &=: p_3^{(1)}+p_3^{(2)}+p_3^{(3)}.
\end{align*}
For $p_3^{(1)}$, we use Lemma \ref{lemma_epsilonZG_ineq} to get 
\begin{equation}\label{upper_bound_on_probability_p3(1)}
    p_3^{(1)} \leq 2(K^2+K)\left(e^{-c_3\rho(\mathbb{G}, \mathbb{G}^*)\zeta_3^2T}+e^{-c_3\sqrt{\rho(\mathbb{G},\mathbb{G}^*)}\zeta_3T} \right),
\end{equation}
where $c_3=c_3(\sigma, K, C^*)>0$ is a constant and $\zeta_3=\frac{L_{-}\xi_{-}^*\delta_3\lambda_{\min}(\Gamma_0)\alpha^*}{8\lambda_{\max}(\Gamma_0)\sqrt{L_{+}\xi_{+}^*d}K}$.
The term $p_3^{(2)}$ is identical to $p_1^{(1)}$ and can be bounded as in \eqref{prob_p1(1)_5}. For $p_3^{(3)}$, Proposition \ref{prop.lambda_min_lower_bound} yields
\begin{equation}\label{ineq_lambda_max}
    \mathbb{P}\left( \lambda_{\max}\left(\frac{Z'Z}{T}\right)>2\lambda_{\max}(\Gamma_0) \right)\leq
    2e^{-c_4(\eta_2\wedge\eta_2^2)T+d\log 9},
\end{equation}
for some absolute constant $c_4>0$ and $\eta_2=\frac{\lambda_{\max}(\Gamma_0)}{4\pi\mathcal{M}(f_Y)}$. Overall,
\begin{equation}\label{upper_bound_on_probability_p3}
    \begin{aligned}
        p_3 &\leq 2e^{-c^{(3)}(\eta_1\wedge\eta_1^2)T+d\log 9}+2e^{-c^{(3)}(\eta_2\wedge\eta_2^2)T+d\log 9}     \\[5pt] &\hspace{5mm}+
        2(K^2+K)\left(e^{-c^{(3)}\rho(\mathbb{G}, \mathbb{G}^*)\zeta_3^2T} + e^{-c^{(3)}\sqrt{\rho(\mathbb{G},\mathbb{G}^*)}\zeta_3T} \right),
    \end{aligned}
\end{equation}
where $\eta_1, \eta_2, \zeta_3$ are given following \eqref{prob_p1(1)_5}, \eqref{ineq_lambda_max}, \eqref{upper_bound_on_probability_p3(1)}, respectively, and $c^{(3)}=\min\{c_1, c_3, c_4\}$.

\begin{remark}
    The bounds on $p_1^{(1)}$ and $p_3^{(2)}$ use the $N_{\mathbb{G}}$ factorization to reduce $\lambda_{\min}(Z'_{\mathbb{G}}Z_{\mathbb{G}}/T)$ to $\lambda_{\min}(Z'Z/T)$, bounded by Proposition~\ref{prop.lambda_min_lower_bound} at a cost of $d\log 9$. An alternative is to use the error representation, expressing $v'(Z'_{\mathbb{G}}Z_{\mathbb{G}}/T)v=\|\widetilde{\Psi}_{\mathbb{G},v}\varepsilon_{\bullet}\|_2^2/T$ for $v\in\mathbb{S}^{K^2+K-1}$ and a suitable matrix $\widetilde{\Psi}_{\mathbb{G},v}$, and then using a net approximation over the lower-dimensional sphere at cost $(K^2+K)\log 9$. We do not pursue this, for two main reasons. First, and most importantly, the bound $p_3^{(3)}$ in \eqref{ineq_lambda_max} requires controlling $\lambda_{\max}(Z'Z/T)$ for the full matrix $Z'Z$ regardless of any reduction to $Z'_{\mathbb{G}}Z_{\mathbb{G}}$; hence its $d\log 9$ cost persists in Theorem~\ref{thm-misspecification-probability} even if $p_1^{(1)}$ is improved. Second, the $\lambda_{\min}$ direction under the error representation requires a uniform lower bound on $\|\widetilde{\Psi}_{\mathbb{G},v}\|_F^2$ over all $v\in\mathbb{S}^{K^2+K-1}$, which would require an additional lemma not presently in the paper.
\end{remark}

\vspace{0.3cm}
Combining \eqref{proof-unionbound}, \eqref{probability-of-interest}, \eqref{ineq_prob_hat_oracle} and \eqref{probability_of_interest}, and writing $p_l=p_l(\rho(\mathbb{G}, \mathbb{G}^*))$, $l=1,2,3$, to emphasize the dependence on $\rho(\mathbb{G}, \mathbb{G}^*)$, we bound the misspecification probability as
\begin{align*}
    \mathbb{P}\left( \widehat{\mathbb{G}}_{\text{hf}}\nsim \mathbb{G}^* \right) &\leq \sum\limits_{[\mathbb{G}]:\,\mathbb{G}\in\Theta(K^*,\,s_\natural^*),\, \mathbb{G}\nsim\mathbb{G}^*}\left[ \sum_{l=1}^3 p_l(\rho(\mathbb{G}, \mathbb{G}^*))+\mathbb{P}(E_\alpha^c)\right]
    \\[10pt] &\leq
        \sum\limits_{[\mathbb{G}]:\,\mathbb{G}\in\Theta(K^*,\,s_\natural^*),\, \mathbb{G}\nsim\mathbb{G}^*}\left[ \sum_{l=1}^3 p_l(\widetilde{\rho}(\mathbb{G}, \mathbb{G}^*))+\mathbb{P}(E_\alpha^c)\right],
\end{align*}
where $\widetilde{\rho}(\mathbb{G}, \mathbb{G}^*)=\rho_e(A, A^*)+\min_{\pi\in\Pi_K}\rho_g(\pi(\mathcal{G}), \mathcal{G}^*)+\min_{\pi\in\Pi_K}\rho_{e,g}(\pi(\mathbb{G}), \mathbb{G}^*)\leq\rho(\mathbb{G}, \mathbb{G}^*)$, which leads to the last bound above in view of \eqref{p_1_p_2_p_3}. It is more convenient to work with $\widetilde{\rho}(\mathbb{G}, \mathbb{G}^*)$ since its three terms have more explicit ranges. Set $m_e=\rho_e(A, A^*)$, $m_g=\min_{\pi\in\Pi_K}\rho_g(\pi(\mathcal{G}), \mathcal{G}^*)$ and $m_{e,g}=\min_{\pi\in\Pi_K}\rho_{e,g}(\pi(\mathbb{G}), \mathbb{G}^*)$. Under Assumption \ref{assumption_sparsities}, $0\leq m_e\leq 2s^*$. For $m_g$ and $m_{e,g}$, consider the quantity $S(\pi)=\sum_{i=1}^d1_{\{\pi(g_i)=g_i^*\}}$. The proof of Lemma \ref{lemma_rho-upperbound} shows that $\max_{\pi\in\Pi_K}S(\pi)\geq\lceil\frac{d}{K}\rceil$. Hence,
\[ 0\leq m_g=\min_{\pi\in\Pi_K}\sum_{i=1}^d1_{\{\pi(g_i)\neq g_i^*\}}=d-\max_{\pi\in\Pi_K}S(\pi)\leq d-\Big\lceil\frac{d}{K}\Big\rceil=:m_g^{\max}. \]
For any permutation $\pi\in\Pi_K$, observe that 
\[ \sum_{i,j=1}^d1_{\{(\pi(g_i), \pi(g_j))\neq(g_i^*, g_j^*)\}}=\sum_{i,j=1}^d(1-1_{\{\pi(g_i)=g_i^*\}}1_{\{\pi(g_j)=g_j^*\}})=d^2-S(\pi)^2. \]
Therefore,
\[ \min\limits_{\pi\in\Pi_K}\sum_{i,j=1}^d1_{\{(\pi(g_i), \pi(g_j))\neq(g_i^*, g_j^*)\}}=d^2-\left(\max_{\pi\in\Pi_K}S(\pi)\right)^2\leq d^2-\Big\lceil\frac{d}{K}\Big\rceil^2 \]
and
\[ 0\leq m_{e,g}=\min\limits_{\pi\in\Pi_K}\sum_{i,j=1}^d1_{\{a_{ij}=a_{ij}^*=1\}}1_{\{(\pi(g_i), \pi(g_j))\neq(g_i^*, g_j^*)\}}\leq\min\left\{ s^*,\,\,d^2-\Big\lceil\frac{d}{K}\Big\rceil^2 \right\}=:m_{e,g}^{\max}. \]
If $N(m_e, m_g, m_{e,g})$ denotes the number of equivalence classes $[\mathbb{G}]$ with $\mathbb G\in\Theta(K^*,s_\natural^*)$ satisfying $m_e=\rho_e(A, A^*)$, $m_g=\min_{\pi\in\Pi_K}\rho_g(\pi(\mathcal{G}), \mathcal{G}^*)$ and $m_{e,g}=\min_{\pi\in\Pi_K}\rho_{e,g}(\pi(\mathbb{G}), \mathbb{G}^*)$, and $\widetilde{m}=m_e+m_g+m_{e,g}$, then
\begin{align}\label{upper_bound_on_missp_prob}
    \mathbb{P}\left( \widehat{\mathbb{G}}_{\text{hf}}\nsim \mathbb{G}^* \right) &\leq \sum_{m_e=0}^{2s^*}\sum_{m_g=0}^{m_g^{\max}}\sum_{m_{e,g}=0}^{m_{e,g}^{\max}}1_{\{\widetilde{m}\geq1\}}N(m_e, m_g, m_{e,g})\left( \sum_{l=1}^3p_l(\widetilde{m})+\mathbb{P}(E_{\alpha}^c) \right).
\end{align}

To bound $N(m_e,m_g,m_{e,g})$, we count a larger collection of networks and group labelings, without imposing the individual degree constraints or the bounds on $\xi_-$ and $\xi_+$. This can only increase the count; the probability bounds above remain applied only to candidates in $\Theta(K^*,s_\natural^*)$. Set
\begin{align*}
    m_{e,1} &= \sum_{i,j=1}^d1_{\{a_{ij}=0, a_{ij}^*=1\}} \quad\text{and}\quad 
    m_{e,2} = \sum_{i,j=1}^d1_{\{a_{ij}=1, a_{ij}^*=0\}}.
\end{align*}
We have $m_{e,1}+m_{e,2}=m_e$ and
\begin{align*}
    N(m_e, m_g, m_{e,g})&\leq\binom{d}{m_g}(K-1)^{m_g}\sum_{ \substack{ m_{e,1}+m_{e,2}=m_e \\ 0\leq m_{e,1}, m_{e,2}\leq s^*}}\binom{s^*}{m_{e,1}}\binom{d^2-d-s^*}{m_{e,2}}\binom{s^*-m_{e,1}}{m_{e,g}},
\end{align*}
where $\binom{d}{m_g}(K-1)^{m_g}$ expresses the number of ways to choose $m_g$ misgrouped nodes and assign each a wrong label, $\binom{s^*}{m_{e,1}}$ counts the number of ways to select $m_{e,1}$ true edges in $A^*$ missing from $A$, $\binom{d^2-d-s^*}{m_{e,2}}$ similarly concerns $m_{e,2}$ edges in $A$ missing from $A^*$, and $\binom{s^*-m_{e,1}}{m_{e,g}}$ is for the number of mismatched ordered group pairs among the remaining edges common to $A$ and $A^*$. Substituting $m_{e,2}$ in the sum and bounding the last binomial term, we get
\begin{align}
    N(m_e, m_g, m_{e,g})&\leq\binom{d}{m_g}(K-1)^{m_g}\sum_{m_{e,1}=\max\{0, m_e-(d^2-d-s^*)\}}^{\min\{m_e, s^*\}}\binom{s^*}{m_{e,1}}\binom{d^2-d-s^*}{m_e-m_{e,1}}\binom{s^*-m_{e,1}}{m_{e,g}} \nonumber \\[5pt] &\leq
    \binom{d}{m_g}(K-1)^{m_g}\sum_{m_{e,1}=0}^{m_e}\binom{s^*}{m_{e,1}}\binom{d^2-d-s^*}{m_e-m_{e,1}}\binom{s^*}{m_{e,g}} \nonumber \\[5pt] &=
    \binom{d}{m_g}(K-1)^{m_g}\binom{d^2-d}{m_e}\binom{s^*}{m_{e,g}}.\label{upper_bound_on_Nm}
\end{align}

The bounds \eqref{upper_bound_on_missp_prob} and \eqref{upper_bound_on_Nm}, and those for $p_1, p_2, p_3$ in \eqref{upper_bound_on_probability_p1}, \eqref{upper_bound_on_probability_p2}, \eqref{upper_bound_on_probability_p3} and for $\mathbb{P}(E_\alpha^c)$ in Proposition \ref{prop.cmin_lower_bounded_by_gammamin} imply that, with $c=\min\{c^{(1)}, c^{(2)}, c^{(3)}\}$,
\begin{equation}\label{overall_bound_long}
    \begin{aligned}
    &\mathbb{P}\left( \widehat{\mathbb{G}}_{\text{hf}}\nsim\mathbb{G}^* \right) \leq \sum_{m_g=0}^{d}\sum_{m_e=0}^{2s^*}\sum_{m_{e,g}=0}^{s^*}1_{\{\widetilde{m}\geq1\}}\binom{d}{m_g}(K-1)^{m_g}\binom{d^2-d}{m_e}\binom{s^*}{m_{e,g}}\cdot \\[5pt] &\hspace{10mm}\cdot\Bigg(4e^{-cT(\eta_1\wedge\eta_1^2)+d\log 9}+2e^{-cT(\eta_2\wedge\eta_2^2)+d\log 9}+
    2(K^2+K)\left(e^{-c\widetilde{m}\zeta_1^2T}+e^{-c \sqrt{\widetilde{m}}\zeta_1T}\right) \\[5pt] &\hspace{15mm}+e^{-c\widetilde{m}^2\zeta_2^2T}+e^{-c\widetilde{m}\zeta_2T} +
    2(K^2+K)\left(e^{-c\widetilde{m}\zeta_3^2T}+e^{-c\sqrt{\widetilde{m}}\zeta_3T}\right)        \\[5pt] &\hspace{15mm}+ 2e^{-cT(\zeta_4\wedge\zeta_4^2)+\log d + \max\limits_{i\in[d]}\left\{r_i^*\left(\log d\wedge\log\left(\frac{21ed}{r_i^*}\right)\right)\right\}}\Bigg) \\[10pt] &\leq
    4\sum_{m_g=0}^{d}\sum_{m_e=0}^{2s^*}\sum_{m_{e,g}=0}^{s^*}1_{\{\widetilde{m}\geq1\}}\binom{d}{m_g}(K-1)^{m_g}\binom{d^2-d}{m_e}\binom{s^*}{m_{e,g}}\cdot \\[5pt] &\hspace{10mm}\cdot\bigg(e^{-cT(\eta_1\wedge\eta_1^2)+d\log 9}+e^{-cT(\eta_2\wedge\eta_2^2)+d\log 9} \\[5pt] &\hspace{15mm}+
    e^{-cT(\zeta_4\wedge\zeta_4^2)+\log d + \max\limits_{i\in[d]}\left\{r_i^*\left(\log d\wedge\log\left(\frac{21ed}{r_i^*}\right)\right)\right\}} \\[5pt] &\hspace{15mm}+
    (K^2+K)e^{-C_{1/2}\sqrt{m_e}T}e^{-C_{1/2}\sqrt{m_g}T}e^{-C_{1/2}\sqrt{m_{e,g}}T} \\[5pt] &\hspace{15mm}+
    (K^2+K+\tfrac{1}{4})e^{-C_{1}m_eT}e^{-C_{1}m_gT}e^{-C_{1}m_{e,g}T}  \\[5pt] &\hspace{15mm}+
    (K^2+K)e^{-C_{2}m_e^2T}e^{-C_{2}m_g^2T}e^{-C_{2}m_{e,g}^2T}\bigg),
\end{aligned}
\end{equation}
where $C_{1/2} = \frac{c}{\sqrt{3}}\min\left\{ \zeta_1, \zeta_3 \right\}$, $C_{1} = c\min\left\{ \zeta_1^2, \zeta_2, \zeta_3^2 \right\}$, $C_{2}=c\zeta_2^2$, and the inequality in \eqref{overall_bound_long} follows from 
\[ \widetilde{m}^2\geq m_e^2+m_g^2+m_{e,g}^2 \quad\text{and}\quad \sqrt{\widetilde{m}}\geq\frac{\sqrt{m_e}+\sqrt{m_g}+\sqrt{m_{e,g}}}{\sqrt{3}}. \]

Set
\[ R_{d,T}=e^{-cT(\eta_1\wedge\eta_1^2)+d\log 9}+e^{-cT(\eta_2\wedge\eta_2^2)+d\log 9}+e^{-cT(\zeta_4\wedge\zeta_4^2)+\log d + \max\limits_{i\in[d]}\left\{r_i^*\left(\log d\wedge\log\left(\frac{21ed}{r_i^*}\right)\right)\right\}}, \]
and for $p\in\{0,\frac{1}{2}, 1, 2\}$, 
\[ G^{(p)}=\sum_{m_g=1}^d\binom{d}{m_g}(K-1)^{m_g}e^{-C_pTm_g^p}, \quad E^{(p)}=\sum_{m_e=1}^{2s^*}\binom{d^2-d}{m_e}e^{-C_pTm_e^p}, \]
\[ GE^{(p)}=\sum_{m_{e,g}=1}^{s^*}\binom{s^*}{m_{e,g}}e^{-C_pTm_{e,g}^p}, \]
where $C_0=0$, in addition to $C_{1/2}, C_{1}, C_{2}$ appearing above. Then, the bound \eqref{overall_bound_long} can be expressed as 
\begin{equation}\label{overall_bound_with_GEPs}
\begin{aligned}
    \mathbb{P}\left(\widehat{\mathbb{G}}_{\text{hf}}\nsim\mathbb{G}^*\right)&\leq 4R_{d,T}\Bigl[G^{(0)}+E^{(0)}+GE^{(0)}+G^{(0)}E^{(0)}\\&\qquad\qquad {}+G^{(0)}GE^{(0)}+E^{(0)}GE^{(0)}+G^{(0)}E^{(0)}GE^{(0)}\Bigr]\\[5pt]
    &\quad+\sum_{p\in\{\frac12,1,2\}}\bigl(4(K^2+K)+\mathbf{1}_{\{p=1\}}\bigr)\Bigl[G^{(p)}+E^{(p)}+GE^{(p)}\\
    &\qquad\qquad {}+G^{(p)}E^{(p)}+G^{(p)}GE^{(p)}+E^{(p)}GE^{(p)}+G^{(p)}E^{(p)}GE^{(p)}\Bigr].
\end{aligned}
\end{equation}
The bounds on $G^{(p)}$, $E^{(p)}$ and $GE^{(p)}$ for $p\in\{\frac{1}{2}, 1, 2\}$ are given in Lemma \ref{technical-lemma-double_sums}. For $p=0$, we have 
\[ G^{(0)}=K^d-1, \quad E^{(0)}\leq d^2-d+\frac{d^2-d-2s^*+1}{d^2-d-4s^*+1}\binom{d^2-d}{2s^*}=:E_0, \quad GE^{(0)}=2^{s^*}-1, \]
where the inequality for $E^{(0)}$ follows from \eqref{technical-lemma_double_sum_over_m_power_p} in Lemma \ref{technical-lemma-double_sums}.
By applying those bounds to \eqref{overall_bound_with_GEPs}, and with 
\begin{align*}
    \widetilde{C}_0 &= \frac{d^2-d-2s^*+1}{d^2-d-4s^*+1}\binom{d^2-d}{2s^*}=E_0-d^2+d, \\[5pt] 
    \widetilde{C}_p &= (d^2-d)e^{-C_pT}+\frac{d^2-d-2s^*+1}{d^2-d-4s^*+1}\binom{d^2-d}{2s^*}e^{-2^pC_pT} \\[5pt] &=(d^2-d)e^{-C_pT}+\widetilde{C}_0e^{-2^pC_pT}, \qquad p\in\left\{ \frac{1}{2}, 1, 2 \right\},
\end{align*}
we obtain
\begin{align}
    \mathbb{P}\left( \widehat{\mathbb{G}}_{\text{hf}}\nsim\mathbb{G}^* \right) &\leq 4R_{d,T}\Big( K^d+E_0+2^{s^*}-2+(K^d-1)E_0+(K^d-1+E_0)(2^{s^*}-1)+(K^d-1)(2^{s^*}-1)E_0 \Big) \nonumber \\[7pt] &\hspace{-5mm}+
    4(K^2+K)\bigg( d(K-1)K^{d-1}e^{-C_{1/2}T}+\widetilde{C}_{1/2}+s^*2^{s^*-1}e^{-C_{1/2}T}+d(K-1)K^{d-1}e^{-C_{1/2}T}\widetilde{C}_{1/2} \nonumber \\[5pt]
    &\hspace{-3mm}+d(K-1)K^{d-1}e^{-C_{1/2}T}s^*2^{s^*-1}e^{-C_{1/2}T}+s^*2^{s^*-1}e^{-C_{1/2}T}\widetilde{C}_{1/2} \nonumber \\[5pt]
    &\hspace{-3mm}+ds^*(K-1)2^{s^*-1}K^{d-1}e^{-2C_{1/2}T}\widetilde{C}_{1/2}\bigg) \nonumber \\[7pt] &\hspace{-5mm}+
    \bigl(4(K^2+K)+1\bigr)\bigg( (1+(K-1)e^{-C_1T})^d-1+\widetilde{C}_1+(1+e^{-C_1T})^{s^*}-1 \nonumber \\[5pt]
    &\hspace{-3mm}+\left((1+(K-1)e^{-C_1T})^d-1\right)\widetilde{C}_1+\left((1+(K-1)e^{-C_1T})^d-1\right)\left((1+e^{-C_1T})^{s^*}-1\right) \nonumber \\[5pt]
    &\hspace{-3mm}+\widetilde{C}_1\left((1+e^{-C_1T})^{s^*}-1\right)+\widetilde{C}_1\left((1+(K-1)e^{-C_1T})^d-1\right)\left((1+e^{-C_1T})^{s^*}-1\right)\bigg) \nonumber \\[7pt] &\hspace{-5mm}+
    4(K^2+K)\bigg( d(K-1)e^{-C_2T+\widetilde{W}(C_2T,d,K)}+\widetilde{C}_2+s^*e^{-C_2T+\widetilde{W}(C_2T,s^*,2)} \nonumber \\[5pt]
    &\hspace{-3mm}+d(K-1)e^{-C_2T+\widetilde{W}(C_2T,d,K)}\widetilde{C}_2+d(K-1)s^*e^{-2C_2T+\widetilde{W}(C_2T,d,K)+\widetilde{W}(C_2T,s^*,2)} \nonumber \\[5pt]
    &\hspace{-3mm}+\widetilde{C}_2s^*e^{-C_2T+\widetilde{W}(C_2T,s^*,2)}+d(K-1)s^*\widetilde{C}_2e^{-2C_2T+\widetilde{W}(C_2T,d,K)+\widetilde{W}(C_2T,s^*,2)}\bigg) \nonumber \\[10pt] &\leq
    4R_{d,T}\Big( K^d+d^2-d+\widetilde{C}_0+2^{s^*}-2+(K^d-1)(d^2-d+\widetilde{C}_0) \nonumber \\[2pt]
    &\hspace{15mm}+(K^d-1+d^2-d+\widetilde{C}_0)(2^{s^*}-1)+(K^d-1)(2^{s^*}-1)(d^2-d+\widetilde{C}_0) \Big) \nonumber \\[7pt] &\hspace{-5mm}+
    4(K^2+K)\bigg( e^{-C_{1/2}T+d\log K+\log d}+e^{-C_{1/2}T+2\log d}+e^{-\sqrt{2}C_{1/2}T+\log\widetilde{C}_0} \nonumber \\[5pt]
    &\hspace{-3mm}+e^{-C_{1/2}T+\log s^*+s^*\log 2}+e^{-2C_{1/2}T+3\log d+d\log K}+e^{-2C_{1/2}T+\log\widetilde{C}_0+\log d+d\log K} \nonumber \\[5pt]
    &\hspace{-3mm}+e^{-2C_{1/2}T+\log d+d\log K+\log s^*+s^*\log 2}+e^{-2C_{1/2}T+\log s^*+2\log d+s^*\log 2} \nonumber \\[5pt]
    &\hspace{-3mm}+e^{-2C_{1/2}T+\log\widetilde{C}_0+\log s^*+s^*\log 2}+e^{-3C_{1/2}T+\log s^*+s^*\log 2+d\log K+3\log d} \nonumber \\[5pt]
    &\hspace{-3mm}+e^{-3C_{1/2}T+\log d+d\log K+\log\widetilde{C}_0+\log s^*+s^*\log 2}\bigg) \nonumber \\[7pt] &\hspace{-5mm}+
    \bigl(4(K^2+K)+1\bigr)\bigg( e^{-C_1T+dK+\log(dK)}+e^{-C_1T+2\log d}+e^{-2C_1T+\log\widetilde{C}_0}+e^{-C_1T+s^*+\log s^*} \nonumber \\[5pt]
    &\hspace{-3mm}+e^{-2C_1T+dK+3\log(dK)}+e^{-3C_1T+dK+\log(dK)+\log\widetilde{C}_0}+e^{-2C_1T+dK+\log(dK)+s^*+\log s^*} \nonumber \\[5pt]
    &\hspace{-3mm}+e^{-2C_1T+2\log d+\log s^*+s^*}+e^{-3C_1T+\log\widetilde{C}_0+s^*+\log s^*}+e^{-3C_1T+dK+3\log(dK)+s^*+\log s^*} \nonumber \\[5pt]
    &\hspace{-3mm}+e^{-4C_1T+dK+\log(dK)+\log\widetilde{C}_0+s^*+\log s^*}\bigg) \nonumber \\[7pt] &\hspace{-5mm}+
    4(K^2+K)\bigg( e^{-C_2T+\log(dK)+\widetilde{W}(C_2T,d,K)}+e^{-C_2T+2\log d}+e^{-4C_2T+\log\widetilde{C}_0} \nonumber \\[5pt]
    &\hspace{-3mm}+e^{-C_2T+\log s^*+\widetilde{W}(C_2T,s^*,2)}+e^{-2C_2T+3\log(dK)+\widetilde{W}(C_2T,d,K)}+e^{-5C_2T+\log\widetilde{C}_0+\log(dK)+\widetilde{W}(C_2T,d,K)} \nonumber \\[5pt]
    &\hspace{-3mm}+e^{-2C_2T+\log(dKs^*)+\widetilde{W}(C_2T,d,K)+\widetilde{W}(C_2T,s^*,2)}+e^{-2C_2T+2\log d+\log s^*+\widetilde{W}(C_2T,s^*,2)} \nonumber \\[5pt]
    &\hspace{-3mm}+e^{-5C_2T+\log\widetilde{C}_0+\log s^*+\widetilde{W}(C_2T,s^*,2)}+e^{-3C_2T+\log(dKs^*)+2\log d+\widetilde{W}(C_2T,d,K)+\widetilde{W}(C_2T,s^*,2)} \nonumber \\[5pt]
    &\hspace{-3mm}+e^{-6C_2T+\log\widetilde{C}_0+\log(dKs^*)+\widetilde{W}(C_2T,d,K)+\widetilde{W}(C_2T,s^*,2)}\bigg) \nonumber \\[10pt] &\leq
    36\,e^{-c\min\{\eta_1\wedge\eta_1^2,\eta_2\wedge\eta_2^2,\zeta_4\wedge\zeta_4^2\}T+d\log(9K)+3\log d+\log\widetilde{C}_0+s^*\log 2+\max\limits_{i\in[d]}\left\{r_i^*\left(\log d\wedge\log\left(\frac{21ed}{r_i^*}\right)\right)\right\}}
    \label{ineq_misp_prob_last_ineq}\\[5pt]
    &\hspace{3mm}+\bigl(132(K^2+K)+11\bigr)e^{-\min\{C_{1/2},C_1,C_2\}T+dK+s^*+3\log(dKs^*\widetilde{C}_0)+\widetilde{W}(C_2T,d,K)+\widetilde{W}(C_2T,s^*,2)}. \nonumber
\end{align}
For the first contribution in \eqref{ineq_misp_prob_last_ineq}, we use
\begin{align*}
    R_{d,T}&\leq3e^{-c\min\{\eta_1\wedge\eta_1^2, \eta_2\wedge\eta_2^2, \zeta_4\wedge\zeta_4^2\}T+d\log9+\log d + \max\limits_{i\in[d]}\left\{r_i^*\left(\log d\wedge\log\left(\frac{21ed}{r_i^*}\right)\right)\right\}}
\end{align*}
To bound the bracket multiplying $4R_{d,T}$, set $x=K^d-1$, $y=E_0$, and $z=2^{s^*}-1$, and note that the bracket equals
\[ x+y+z+xy+xz+yz+xyz=(1+x)(1+y)(1+z)-1=K^d2^{s^*}(1+E_0)-1. \]
Since $E_0=d^2-d+\widetilde C_0$ and $\widetilde C_0\geq1$, we obtain
\[ K^d2^{s^*}(1+E_0)-1\leq K^d2^{s^*}(1+d^2-d+\widetilde C_0)\leq 3d^2\widetilde C_0 K^d2^{s^*}. \]
Together with the factor $4$ multiplying $R_{d,T}$, these bounds give a prefactor of 36 with the exponent in \eqref{ineq_misp_prob_last_ineq}.
For the second contribution in \eqref{ineq_misp_prob_last_ineq}, each of the three brackets contains 11 terms, each bounded by the exponential in that contribution. The $p=1$ bracket has prefactor $4(K^2+K)+1$, and the other two have prefactor $4(K^2+K)$. This gives the combined prefactor $132(K^2+K)+11$.
Bounding both exponentials in \eqref{ineq_misp_prob_last_ineq} by the common exponential in the first inequality below, we add their prefactors. Since $K^2+K\geq2$, we have $36+132(K^2+K)+11\leq168(K^2+K)$.
Thus, we obtain
\begin{align*}
    \mathbb{P}\left( \widehat{\mathbb{G}}_{\text{hf}}\nsim\mathbb{G}^* \right)&\leq 168(K^2+K)\exp\bigg( -\min\left\{ c(\eta_1\wedge\eta_1^2), c(\eta_2\wedge\eta_2^2), c(\zeta_4\wedge\zeta_4^2), C_{1/2}, C_{1}, C_{2} \right\} T \\[5pt] &\hspace{45mm}+ (K+\log(9K))d+s^*+3\log(dKs^*\widetilde{C}_0)+\widetilde{W}(C_{2}T, d, K)\\[5pt] &\hspace{45mm}+\widetilde{W}(C_{2}T, s^*, 2)+\max\limits_{i\in[d]}\left\{r_i^*\left(\log d\wedge\log\left(\frac{21ed}{r_i^*}\right)\right)\right\}\bigg) \\[10pt] &\leq
    336\exp\bigg( -(\widetilde{\eta}\wedge\widetilde{C})T+(2K+\log(9K))d +(K+1)s^*+2\log K\\[5pt] &\hspace{35mm}+3\log(dKs^*\widetilde{C}_0)+\max\limits_{i\in[d]}\left\{r_i^*\left(\log d\wedge\log\left(\frac{21ed}{r_i^*}\right)\right)\right\}\bigg),
\end{align*}
where $\widetilde{\eta}\wedge\widetilde{C}$ is defined in \eqref{constants5_etatilde_min_Ctilde} and in the second inequality we used $K^2+K\leq2K^2$ and the bounds $\widetilde W(C_2T,d,K)\leq d(K-1)e^{-C_2T}\leq Kd$ and $\widetilde W(C_2T,s^*,2)\leq s^*e^{-C_2T}\leq Ks^*$ from Lemma~\ref{lemma-Wtilde_ineq}.
\end{proof}


\noindent\begin{proof}[Proof of Theorem \ref{thm-estimation-error}] 
The homogeneity fusion form \eqref{eqn:homogeneity-fusion} yields
\[ \widehat{\beta}_{R,\text{ol}}:=(Z'_{\mathbb{G}^*}Z_{\mathbb{G}^*})^{-1}Z'_{\mathbb{G}^*}Y=\beta_R^*+(Z'_{\mathbb{G}^*}Z_{\mathbb{G}^*})^{-1}Z'_{\mathbb{G}^*}\varepsilon \]
and thus, by \eqref{eqn-Z_G=ZM_G}, 
\[ \| \widehat{\beta}_{\text{ol}}-\beta^* \|_2 = \left\| N_{\mathbb{G}^*}\big(\widehat{\beta}_{R,\text{ol}}-\beta_R^*\big) \right\|_2 = \left\| N_{\mathbb{G}^*} (Z'_{\mathbb{G}^*}Z_{\mathbb{G}^*})^{-1}Z'_{\mathbb{G}^*}\varepsilon \right\|_2. \]
Therefore,
\begin{align}
    \mathbb{P}\left( \| \widehat{\beta}_{\text{ol}}-\beta^* \|_2>t \right) &\leq \mathbb{P}\left( \|N_{\mathbb{G}^*}\|\left\| \left(Z'_{\mathbb{G}^*}Z_{\mathbb{G}^*}\right)^{-1} \right\|\left\|\varepsilon'Z_{\mathbb{G}^*}\right\|_2>t \right) \nonumber \\[10pt] &=
    \mathbb{P}\left( \sqrt{\xi_{+}^*}\left\| \left(\frac{Z'_{\mathbb{G}^*}Z_{\mathbb{G}^*}}{T}\right)^{-1} \right\|\left\|\varepsilon'Z_{\mathbb{G}^*}\right\|_2>t\,T \right) \label{prob_oracle_interm_equality} \\[10pt] &\leq
    \mathbb{P}\left( \left\| \left(\frac{Z'_{\mathbb{G}^*}Z_{\mathbb{G}^*}}{T}\right)^{-1} \right\|>\frac{2}{\xi_{-}^*\lambda_{\min}(\Gamma_0)} \right)+\mathbb{P}\left(\left\|\varepsilon'Z_{\mathbb{G}^*}\right\|_2>\frac{t\xi_{-}^*\lambda_{\min}(\Gamma_0)}{2\sqrt{\xi_{+}^*}}T\right) \nonumber \\[10pt] &=:
    p_{\text{est}}^{(1)}+p_{\text{est}}^{(2)}, \nonumber
\end{align}
where \eqref{prob_oracle_interm_equality} uses Proposition \ref{prop-lamba_min_G(B)}.
The probability $p_{\text{est}}^{(1)}$ is bounded as 
\begin{align*}
    p_{\text{est}}^{(1)} &= \mathbb{P}\left( \lambda_{\min}\left(\frac{Z'_{\mathbb{G}^*}Z_{\mathbb{G}^*}}{T}\right)<\frac{\xi_{-}^*\lambda_{\min}(\Gamma_0)}{2} \right) \\[5pt] &\leq
    \mathbb{P}\left( \lambda_{\min}(N'_{\mathbb{G}^*}N_{\mathbb{G}^*})\lambda_{\min}\left(\frac{Z'Z}{T}\right)<\frac{\xi_{-}^*\lambda_{\min}(\Gamma_0)}{2} \right) \\[5pt] &=
    \mathbb{P}\left( \xi_{-}^*\lambda_{\min}\left(\frac{Z'Z}{T}\right)<\frac{\xi_{-}^*\lambda_{\min}(\Gamma_0)}{2} \right) \\[5pt] &=
    \mathbb{P}\left( \lambda_{\min}\left(\frac{Z'Z}{T}\right)<\frac{\lambda_{\min}(\Gamma_0)}{2} \right)\leq2e^{-cT(\eta_1\wedge\eta_1^2)+d\log 9}, 
\end{align*}
where Lemma \ref{lemma-min-eigenvalue-of-product} was used for the first inequality above, Proposition \ref{prop-lamba_min_G(B)} for the subsequent equality, and Proposition \ref{prop.lambda_min_lower_bound} for the last inequality with $\eta_1$ given following \eqref{prob_p1(1)_5}. The probability $p_{\text{est}}^{(2)}$ is bounded, according to Lemma \ref{lemma_epsilonZG_ineq}, by 
\[ 2(K^2+K)e^{-c \min\left\{ t^2\zeta_5^2\frac{T}{d},\ t\zeta_5\frac{T}{\sqrt{d}} \right\}}, \]
with $\zeta_5=\frac{\xi_{-}^*\lambda_{\min}(\Gamma_0)}{\sqrt{\xi_{+}^*}}$.
Combining the above, we get the desired bound on the estimation error.

The bound on the prediction error follows similarly as
\begin{align}
    \mathbb{P}\left( \frac{1}{\sqrt{T}}\| Z(\widehat{\beta}_{\text{ol}}-\beta^*) \|_2>t \right) &\leq \mathbb{P}\left( \|Z\|\|N_{\mathbb{G}^*}\|\left\| \left(Z'_{\mathbb{G}^*}Z_{\mathbb{G}^*}\right)^{-1} \right\|\left\|\varepsilon'Z_{\mathbb{G}^*}\right\|_2>t\sqrt{T} \right) \nonumber \\[10pt] &=
    \mathbb{P}\left( \sqrt{\lambda_{\max}(Z'Z)}\sqrt{\xi_{+}^*}\left\| \left(\frac{Z'_{\mathbb{G}^*}Z_{\mathbb{G}^*}}{T}\right)^{-1} \right\|\left\|\varepsilon'Z_{\mathbb{G}^*}\right\|_2>t\,T^{\frac{3}{2}} \right) \nonumber \\[10pt] &\leq
    \mathbb{P}\left(\sqrt{\lambda_{\max}(Z'Z)}>\sqrt{2\lambda_{\max}(\Gamma_0)T}\right) \nonumber \\[5pt] &\hspace{5mm}+\mathbb{P}\left( \left\| \left(\frac{Z'_{\mathbb{G}^*}Z_{\mathbb{G}^*}}{T}\right)^{-1} \right\|>\frac{2}{\xi_{-}^*\lambda_{\min}(\Gamma_0)} \right)\nonumber \\[5pt] &\hspace{5mm}+\mathbb{P}\left(\left\|\varepsilon'Z_{\mathbb{G}^*}\right\|_2>\frac{t\xi_{-}^*\lambda_{\min}(\Gamma_0)}{2\sqrt{2\xi_{+}^*\lambda_{\max}(\Gamma_0)}}T\right) \nonumber \\[10pt] &=
    \mathbb{P}\left(\lambda_{\max}\left(\frac{Z'Z}{T}\right)>2\lambda_{\max}(\Gamma_0)\right)+p_{\text{est}}^{(1)}+\mathbb{P}\left(\|\varepsilon'Z_{\mathbb{G}^*}\|_2>t\zeta_6T\right) \nonumber \\[10pt] &\leq
    2e^{-cT(\eta_1\wedge\eta_1^2)+d\log 9}+2e^{-cT(\eta_2\wedge\eta_2^2)+d\log 9}\nonumber \\[5pt] &\hspace{5mm}+2(K^2+K)e^{-c \min\left\{ t^2\zeta_6^2\frac{T}{d},\ t\zeta_6\frac{T}{\sqrt{d}} \right\}}, \nonumber
\end{align}
where $\zeta_6=\frac{\xi_{-}^*\lambda_{\min}(\Gamma_0)}{2\sqrt{2\xi_{+}^*\lambda_{\max}(\Gamma_0)}}$ and the last inequality above follows from Proposition \ref{prop.lambda_min_lower_bound} with $\eta_2$ given following \eqref{ineq_lambda_max}.
\end{proof}

\subsection{Homogeneity fusion with estimated or known network}\label{appendix_twostepprocedure}
This subsection collects the results and proofs for Section~\ref{sec:twostep}.

\subsubsection{Network recovery}\label{app:twostep:net}
Recall the quantities $\mu_{\min}(\mathcal B^*)$ and $\mu_{\max}(\mathcal B^*)$ from \eqref{M_max_M_min} and take
\begin{equation}\label{eq:Qdef}
    Q=C_Q\sigma^2\left(1+\frac{1}{\mu_{\min}(\mathcal B^*)}+\frac{\mu_{\max}(\mathcal B^*)}{\mu_{\min}(\mathcal B^*)}\right),\qquad \alpha_{\mathrm{RE}}=\frac{\sigma^2}{2\mu_{\max}(\mathcal B^*)},\qquad w=C_\omega\frac{\mu_{\max}(\mathcal B^*)}{\mu_{\min}(\mathcal B^*)},
\end{equation}
where $C_Q,C_\omega>0$ are sufficiently large absolute constants as in Propositions~4.2--4.3 of \citet{basumichailidis2015}. The following result collects three propositions from \citet{basumichailidis2015} adjusted to our notation.

\begin{lemma}\label{lemma:BM_results}
    \begin{enumerate}
        \item[(i)] There exist constants $C_D,c_1,c_2>0$ such that, for all $T\geq C_D\log d$,
        \begin{equation}\label{eq:BM43}
            \mathbb{P}\left(\frac{1}{T}\|Z'\varepsilon\|_\infty\leq Q\sqrt{\frac{2\log d}{T}}\right)\geq1-c_1e^{-c_2\log d}.
        \end{equation}
        \item[(ii)] There exist constants $C_{\mathrm{RE}},c_3,c_4>0$ such that, for $T\geq C_{\mathrm{RE}}(w^2\vee1)\|\beta^*\|_0\log d$, the matrix $\widehat\Sigma=I_d\otimes(X'X/T)$ satisfies the restricted eigenvalue condition $\mathrm{RE}(\alpha_{\mathrm{RE}},\tau)$, namely, $v'\widehat\Sigma v\geq\alpha_{\mathrm{RE}}\|v\|_2^2-\tau\|v\|_1^2$ for every $v\in\mathbb R^{d^2}$, with $\tau=\alpha_{\mathrm{RE}}(w^2\vee1)(\log d)/T$, with probability at least $1-c_3e^{-c_4\log d}$.
        \item[(iii)] If the deviation bound condition $\|Z'\varepsilon\|_\infty/T\leq Q\sqrt{2(\log d)/T}$ and the restricted eigenvalue condition $\mathrm{RE}(\alpha_{\mathrm{RE}},\tau)$ both hold, and if $\|\beta^*\|_0\,\tau\leq\alpha_{\mathrm{RE}}/32$ and $\lambda_T\geq4Q\sqrt{2(\log d)/T}$, then every Lasso solution $\widehat\beta_L$ of~\eqref{eq:lasso} satisfies
        \begin{equation}\label{eq:BM41}
            \|\widehat\beta_L-\beta^*\|_2\leq\frac{16\sqrt{\|\beta^*\|_0}\lambda_T}{\alpha_{\mathrm{RE}}}.
        \end{equation}
    \end{enumerate}
\end{lemma}

\begin{proof}
    First, for $E=(\varepsilon_1,\dots,\varepsilon_T)'\in\mathbb R^{T\times d}$, we note by \eqref{regression-main_quantities2} that $\varepsilon=\operatorname{vec}(E)$ and $Z=I_d\otimes X$. The identity $\operatorname{vec}(AMB)=(B'\otimes A)\operatorname{vec}(M)$ therefore yields
    \[ Z'\varepsilon=(I_d\otimes X')\operatorname{vec}(E)=\operatorname{vec}(X'E), \]
    which equals $T(\widehat\gamma-\widehat\Gamma\beta^*)$ in the \cite{basumichailidis2015} notation (p.\ 1557). Therefore, we can directly utilize the propositions in Section~4 of that paper. 

    Part (i) is \citet[Prop.~4.3]{basumichailidis2015} with $W=I$, VAR order $d_{BM}=1$, and $p_{BM}=d$. Part (ii) is \citet[Prop.~4.2]{basumichailidis2015} with $W=I$ and $d_{BM}=1$. Part (iii) is \citet[Prop.~4.1]{basumichailidis2015} with $W=I$. In all three, $\Sigma_\varepsilon=\sigma^2 I_d$ gives $\lambda_{\min}(\Sigma_\varepsilon)=\lambda_{\max}(\Sigma_\varepsilon)=\sigma^2$, so their $Q(\beta^*,\Sigma_\varepsilon)$, $\omega$, and $\alpha_{\mathrm{RE}}$ reduce to the expressions in \eqref{eq:Qdef}.
\end{proof}

\begin{proof}[Proof of Proposition~\ref{prop:netrecov}:]
    Write $r_T=\frac{16\sqrt{\|\beta^*\|_0}\lambda_T}{\alpha_{\mathrm{RE}}}$. The sample-size condition ensures that the conditions of Lemma~\ref{lemma:BM_results} apply. On the intersection of its deviation bound and restricted eigenvalue events, which holds with probability at least $1-ce^{-c'\log d}$, \eqref{eq:BM41} gives
    \[ \|\widehat\beta_L-\beta^*\|_\infty\leq\|\widehat\beta_L-\beta^*\|_2\leq r_T. \]
    By \eqref{eq:gammanet}, we have $r_T\leq\tau_T$ and $\gamma_{\min}^{(1)}-r_T>\tau_T$. We verify $\mathrm{supp}(\widetilde\beta)=\mathrm{supp}(\beta^*)$ in two steps.

    \smallskip\noindent\textit{No false negatives:} Take any $j\in\mathrm{supp}(\beta^*)$, so $|\beta_j^*|\geq\gamma_{\min}^{(1)}$. By the triangle inequality,
    \[ |\widehat\beta_{L,j}|\geq|\beta_j^*|-|\widehat\beta_{L,j}-\beta_j^*|\geq\gamma_{\min}^{(1)}-r_T>\tau_T, \]
    so $\widetilde\beta_j\neq0$.

    \smallskip\noindent\textit{No false positives:} Take any $j\notin\mathrm{supp}(\beta^*)$, so $\beta_j^*=0$. Then,
    \[ |\widehat\beta_{L,j}|=|\widehat\beta_{L,j}-\beta_j^*|\leq r_T\leq\tau_T, \]
    so $\widetilde\beta_j=0$.

    \smallskip\noindent
    Taken together, these imply $\widetilde A=A^*$ on the high-probability intersection, giving~\eqref{eq:netbound}.
\end{proof}

\subsubsection{Global group-recovery bounds}\label{app:twostep:baseline}
Throughout this subsection and Appendix~\ref{app:twostep:refined}, we retain the assumptions of Section~\ref{Section.Theory}, take $K=K^*\geq2$, and assume that $\mathbb G^*\in\Theta(K^*,s_\natural^*)$. We also impose the sample-size condition $T\geq\ell\frac{\mathcal M^2(f_Y)}{m^2(f_Y)}d$ of Proposition~\ref{prop.lambda_min_lower_bound}. 

Having bounded the network recovery error, we now turn to the grouping error. By \eqref{eq:decomp}, we want to control $\mathbb P(\widehat{\mathbb G}^{\,0}\nsim\mathbb G^*)$, where $\widehat{\mathbb G}^{\,0}$ is the homogeneity fusion estimator computed with the true network $A^*$ held fixed. We obtain this bound by modifying the argument following \eqref{upper_bound_on_missp_prob} in the proof of Theorem~\ref{thm-misspecification-probability} to restrict candidates $(\mathcal{G}, A)$ having network $A=A^*$. Since the network is fixed at $A^*$, every candidate $(\mathcal{G}, A=A^*)$ has $m_e=\rho_e(A,A^*)=0$. Thus, the counting bound \eqref{upper_bound_on_Nm} reduces to
\[ N(0,m_g,m_{e,g})\leq\binom{d}{m_g}(K-1)^{m_g}\binom{s^*}{m_{e,g}}. \]
An incorrect aligned grouping has $m_g\geq1$. Summing the counting bound over $1\leq m_g\leq d$ and $0\leq m_{e,g}\leq s^*$ gives
\[ \sum_{m_g=1}^{d}\sum_{m_{e,g}=0}^{s^*}\binom{d}{m_g}(K-1)^{m_g}\binom{s^*}{m_{e,g}}=(K^d-1)2^{s^*}\leq K^d2^{s^*}, \]
where the equality follows from the binomial theorem. 

We now restrict the first bound in \eqref{overall_bound_long} to $m_e=0$ and $m_g\geq1$. Since $\widetilde m=m_g+m_{e,g}\geq1$, the rates of all 7 exponential terms in \eqref{overall_bound_long} are at least $\widetilde\eta\wedge\widetilde C$, as defined in \eqref{constants5_etatilde_min_Ctilde}. The coefficients of the exponential terms sum to $10+8(K^2+K)\leq15K^2$, for $K\geq2$. Bounding their remaining exponent terms uniformly and using the count above gives
\begin{equation}\label{eq:condbound}
\begin{aligned}
\mathbb P\bigl(\widehat{\mathbb G}^{\,0}\nsim\mathbb G^*\bigr)&\leq15K^2\exp\Bigg(-(\widetilde\eta\wedge\widetilde C)T+d\log(9K)+s^*\log2+\log d\\
&\hspace{39mm}+\max_{i\in[d]}\left\{r_i^*\left(\log d\wedge\log\left(\frac{21ed}{r_i^*}\right)\right)\right\}\Bigg).
\end{aligned}
\end{equation}
Combining \eqref{eq:netbound}, \eqref{eq:decomp}, and \eqref{eq:condbound}, the two-step misspecification bound with the homogeneity fusion method is
\begin{equation}\label{two-step-missp-bound_homogfusion}
    \begin{aligned}
        \mathbb P\bigl(\widehat{\mathbb G}^{\mathrm{hf}}\nsim\mathbb G^*\bigr)&\leq15K^2\exp\Bigg(-(\widetilde\eta\wedge\widetilde C)T+d\log(9K)+s^*\log2+\log d\\
        &\hspace{39mm}+\max_{i\in[d]}\left\{r_i^*\left(\log d\wedge\log\left(\frac{21ed}{r_i^*}\right)\right)\right\}\Bigg)+c\,d^{-c'}.
    \end{aligned}
\end{equation}

\subsubsection{Nodewise group-recovery bounds}\label{app:twostep:refined}
With the network fixed at $A^*$, we bound the probability $\mathbb P(\widehat g_i\neq g_i^*)$ of misgrouping an individual node after aligning the estimated labels by \eqref{pi_hat_twostage}. We will compare the fit of each candidate grouping with that of the true grouping on a common event $\mathcal E$, specified below, on which the eigenvalues of $Z'Z/T$ and the sensitivity coefficient $\alpha_{\min}$ are controlled. First, note that
\begin{equation}\label{eq:pernode-decomp}
    \mathbb P(\widehat g_i\neq g_i^*)\leq\mathbb P(\mathcal E^c)+\mathbb P(\{\widehat g_i\neq g_i^*\}\cap\mathcal E).
\end{equation}
Write $\mathbb G=(\mathcal G,A^*)$ for each candidate. If node $i$ is misgrouped, the aligned estimate belongs to $\mathcal H(A^*)$ and assigns node $i$ a label different from $g_i^*$. Relabeling only permutes the columns of $Z_{\mathbb G}$, leaving $P_{\mathbb G}$ unchanged. By \eqref{eq:pernode-estimator}, the aligned estimate therefore has residual sum of squares no larger than that of the true labeling. Hence,
\begin{equation}\label{eq:pernode-union}
    \{\widehat g_i\neq g_i^*\}\cap\mathcal E\subseteq\bigcup_{\substack{\mathcal G\in\mathcal H(A^*),\ \mathbb G\nsim\mathbb G^*\\ \rho_g(\mathcal G,\mathcal G^*)+\rho_{e,g}(\mathbb G,\mathbb G^*)=\rho(\mathbb G,\mathbb G^*)\\ g_i\neq g_i^*}}\left(\bigl\{\|(I-P_{\mathbb G})Y\|_2^2\leq\|(I-P_{\mathbb G^*})Y\|_2^2\bigr\}\cap\mathcal E\right).
\end{equation}
We bound the probability of each residual comparison in \eqref{eq:pernode-union} in terms of the candidate's dissimilarity measure $\rho(\mathbb G,\mathbb G^*)$. To do so, we first bound the norms of $\Psi_{\mathbb G}$, the matrix defined in \eqref{matrix-Psi_G}.

Recall $\phi_{\max}^*,\nu_{\max}^*$ from \eqref{phi_max_nu_max} and $C^*\in(0,1)$ from Proposition~\ref{prop-stationarity}, and set
\[ \psi_0^2=\frac{8\bigl(\phi_{\max}^{*2}+\nu_{\max}^{*2}\bigr)}{1-C^{*2}},\qquad \psi_1^2=\frac{8\bigl(\phi_{\max}^{*2}+\nu_{\max}^{*2}\bigr)}{(1-C^*)^2}. \]
The bounds in \eqref{lemma_FrobSpec_ineq_Psi_G_Frob} and \eqref{lemma_FrobSpec_ineq_Psi_G_spectral_Frob} control $\Psi_{\mathbb G}$ uniformly over candidate groupings, with a factor $d$ in the squared norms. When $A=A^*$, a block row of $\Psi_{\mathbb G}$ vanishes whenever the corresponding node and all its network neighbors are correctly grouped. The following lemma exploits this structure to replace $d$ by the grouping discrepancy $\rho(\mathbb G,\mathbb G^*)$, with different constants. This gives tighter norm bounds for groupings close to the truth and strengthens the concentration bound for $\varepsilon'\Psi_{\mathbb G}\varepsilon_\bullet$ used below.

\begin{lemma}\label{lem:localize}
    Suppose $A=A^*$ and that the labels of $\mathcal G$ are aligned so that $\rho_g(\mathcal G,\mathcal G^*)+\rho_{e,g}(\mathbb G,\mathbb G^*)=\rho(\mathbb G,\mathbb G^*)$. Then,
    \begin{equation}\label{eq:loc-bounds}
        \|\Psi_{\mathbb G}\|_F^2\leq\psi_0^2T\rho(\mathbb G,\mathbb G^*),\qquad \|\Psi_{\mathbb G}\|^2\leq\psi_1^2\rho(\mathbb G,\mathbb G^*).
    \end{equation}
\end{lemma}

\begin{proof}
    We work with the aligned labeling in the statement of the lemma, so that $\rho_g(\mathcal G,\mathcal G^*)+\rho_{e,g}(\mathbb G,\mathbb G^*)=\rho(\mathbb G,\mathbb G^*)$. By \eqref{matrix-Psi_G}, the $i$-th block row $(\Psi_{\mathbb G})_{i\bullet}$ vanishes unless $g_i\neq g_i^*$ or there exists $j\in[d]$ such that $a_{ij}^*=1$ and $g_j\neq g_j^*$. If $n_i^*=0$, the network component of the $i$-th block row is zero under our zero-degree convention. If $n_i^*\geq1$, then $\frac{1}{n_i^*}\sum_{j:\,a_{ij}^*=1}1=1$. In either case, for a misgrouped node we obtain
    \[ \|(\Psi_{\mathbb G})_{i\bullet}\|_F\leq\frac{2\phi_{\max}^*}{n_i^*}\sum_{j:\,a_{ij}^*=1}\|\Psi_j\|_F+2\nu_{\max}^*\|\Psi_i\|_F\leq\bigl(2\phi_{\max}^*+2\nu_{\max}^*\bigr)\sqrt{\frac{T}{1-C^{*2}}}, \]
    where we used $\|\Psi_j\|_F\leq\sqrt{T/(1-C^{*2})}$ from \eqref{lemma_FrobSpec_ineq_Psi_i}.
    For a correctly grouped node ($g_i=g_i^*$), write $e_i=|\{j\in[d]:a_{ij}^*=1,\ g_j\neq g_j^*\}|\leq n_i^*$. If $n_i^*=0$, the block row is zero. Otherwise, the triangle inequality gives
    \[ \|(\Psi_{\mathbb G})_{i\bullet}\|_F\leq\frac{2\phi_{\max}^*e_i}{n_i^*}\sqrt{\frac{T}{1-C^{*2}}}. \]
    Squaring and using $e_i^2/n_i^{*2}\leq e_i$, we obtain
    \[ \|(\Psi_{\mathbb G})_{i\bullet}\|_F^2\leq4\phi_{\max}^{*2}e_i\frac{T}{1-C^{*2}}, \]
    which also holds when $n_i^*=0$.

    Summing over $i$ via Lemma~\ref{lemma_spectral_norm_stacked}, using $(2\phi_{\max}^*+2\nu_{\max}^*)^2\leq8(\phi_{\max}^{*2}+\nu_{\max}^{*2})$, and noting that
    \[ \rho_g(\mathcal G,\mathcal G^*)+\sum_{i:\,g_i=g_i^*}e_i\leq\rho_g(\mathcal G,\mathcal G^*)+\rho_{e,g}(\mathbb G,\mathbb G^*)=\rho(\mathbb G,\mathbb G^*), \]
    we obtain
    \[ \|\Psi_{\mathbb G}\|_F^2=\sum_i\|(\Psi_{\mathbb G})_{i\bullet}\|_F^2\leq\frac{8\bigl(\phi_{\max}^{*2}+\nu_{\max}^{*2}\bigr)}{1-C^{*2}}T\rho(\mathbb G,\mathbb G^*). \]
    The spectral-norm argument is analogous. Using $\|\Psi_j\|\leq\frac{1}{1-C^*}$ and applying Lemma~\ref{lemma_spectral_norm_stacked}, we obtain
    \[ \|\Psi_{\mathbb G}\|^2\leq\frac{8\bigl(\phi_{\max}^{*2}+\nu_{\max}^{*2}\bigr)}{(1-C^*)^2}\rho(\mathbb G,\mathbb G^*)=\psi_1^2\rho(\mathbb G,\mathbb G^*). \]
\end{proof}

We now specify the event $\mathcal E$ used in \eqref{eq:pernode-decomp} and \eqref{eq:pernode-union}. On this event, the eigenvalues of $Z'Z/T$ and the network-grouping sensitivity coefficient $\alpha_{\min}$ are controlled simultaneously for all candidates.

Take $\eta_1,\eta_2$ as in \eqref{constants_etas}, $\alpha^*$ as in \eqref{constants_psi_alpha}, and $\zeta_4$ as in \eqref{constants_zetas1-3}. Set
\[ E_{\min}=\left\{\lambda_{\min}\left(\frac{Z'Z}{T}\right)>\frac{\lambda_{\min}(\Gamma_0)}{2}\right\},\quad E_{\max}=\left\{\lambda_{\max}\left(\frac{Z'Z}{T}\right)<2\lambda_{\max}(\Gamma_0)\right\},\quad E_\alpha=\{\alpha_{\min}\geq\alpha^*\}, \]
and $\mathcal E=E_{\min}\cap E_{\max}\cap E_\alpha$.
Proposition~\ref{prop.lambda_min_lower_bound}, applied with $\eta=\eta_1$ and $\eta_2$, bounds $\mathbb P(E_{\min}^c)$ and $\mathbb P(E_{\max}^c)$, respectively. Proposition~\ref{prop.cmin_lower_bounded_by_gammamin} bounds $\mathbb P(E_\alpha^c)$ with concentration parameter $\zeta_4$. A union bound therefore gives
\begin{align}\label{eq:Ecomp}
    \mathbb{P}(\mathcal E^c)&\leq2\left(e^{-cT(\eta_1\wedge\eta_1^2)+d\log9}+e^{-cT(\eta_2\wedge\eta_2^2)+d\log9}+e^{-cT(\zeta_4\wedge\zeta_4^2)+\log d+\max_{i\in[d]}\left\{r_i^*\left(\log d\wedge\log\left(\frac{21ed}{r_i^*}\right)\right)\right\}}\right)\nonumber\\[3pt]
    &=:2R_{d,T},
\end{align}
where $c>0$ is chosen sufficiently small to apply simultaneously to all bounds. Define
\begin{equation}\label{eq:theta}
    \theta_2=\frac{\delta_2\alpha^*}{\sigma^2\psi_0},\qquad \theta_2'=\frac{\delta_2\alpha^*}{\sigma^2\psi_1},
\end{equation}
with $\delta_2$ as in \eqref{p_1_p_2_p_3}, and recall $\zeta_1,\zeta_3$ from \eqref{constants_zetas1-3}. The following lemma combines the residual comparison used in the global recovery proof with the bounds of Lemma~\ref{lem:localize}.

\begin{lemma}\label{lem:incr}
    Suppose $A=A^*$ and let $\mathbb G=(\mathcal G, A^*)$, where $\mathcal G\in\mathcal H(A^*)$ and $\mathbb G\nsim\mathbb G^*$. Align the labels of $\mathcal G$ so that $\rho_g(\mathcal G,\mathcal G^*)+\rho_{e,g}(\mathbb G,\mathbb G^*)=\rho(\mathbb G,\mathbb G^*)$, and write $\rho=\rho(\mathbb G,\mathbb G^*)$. Then,
    \begin{equation}\label{eq:incr}
        \begin{aligned}
            &\mathbb{P}\Bigl(\bigl\{\|(I-P_{\mathbb G})Y\|_2^2\leq\|(I-P_{\mathbb G^*})Y\|_2^2\bigr\}\cap\mathcal E\Bigr) \\[5pt]
            &\hspace{5mm}\leq 2(K^2+K)\bigl(e^{-c\rho\zeta_1^2T}+e^{-c\sqrt\rho\,\zeta_1T}+e^{-c\rho\zeta_3^2T}+e^{-c\sqrt\rho\,\zeta_3T}\bigr)+e^{-c\rho\theta_2^2T}+e^{-c\sqrt\rho\,\theta_2'T}=:\Phi(\rho).
        \end{aligned}
    \end{equation}
\end{lemma}

\begin{proof}
    Following \eqref{l_2-error-oracle}--\eqref{p_1_p_2_p_3}, the event $\bigl\{\|(I-P_{\mathbb G})Y\|_2^2\leq\|(I-P_{\mathbb G^*})Y\|_2^2\bigr\}\cap\mathcal E$ is contained in the union of the events
    \begin{equation}\label{app_LemA6_three_events}
        \left\{\varepsilon'P_{\mathbb G}\varepsilon\geq\delta_1\rho\alpha^*T\right\},\quad\left\{\varepsilon'\Psi_{\mathbb G}\varepsilon_\bullet\leq-\delta_2\rho\alpha^*T\right\},\quad\left\{\varepsilon'Z_{\mathbb G}(Z'_{\mathbb G}Z_{\mathbb G})^{-1}Z'_{\mathbb G}(Z_{\mathbb G^*}-Z_{\mathbb G})\beta_R^*\geq\delta_3\rho\alpha^*T\right\},
    \end{equation}
    each intersected with $\mathcal E$. Here, we used $\alpha_{\min}\geq\alpha^*$ on $E_\alpha$ and $\delta_1+2\delta_2+2\delta_3=1$. On $E_{\min}$, the candidate's restriction $\xi_-\geq L_-\xi_-^*$, Proposition~\ref{prop-lamba_min_G(B)}, and Lemma~\ref{lemma-min-eigenvalue-of-product} give
    \[ \lambda_{\min}\left(\frac{Z'_{\mathbb G}Z_{\mathbb G}}{T}\right)\geq\lambda_{\min}(N'_{\mathbb G}N_{\mathbb G})\lambda_{\min}\left(\frac{Z'Z}{T}\right)\geq\frac{L_-\xi_-^*\lambda_{\min}(\Gamma_0)}{2}. \]
    Therefore,
    \[ \left\|\left(\frac{Z'_{\mathbb G}Z_{\mathbb G}}{T}\right)^{-1}\right\|\leq\frac{2}{L_-\xi_-^*\lambda_{\min}(\Gamma_0)}. \]
    Using $P_{\mathbb G}=Z_{\mathbb G}(Z'_{\mathbb G}Z_{\mathbb G})^{-1}Z'_{\mathbb G}$, on the first event of \eqref{app_LemA6_three_events} intersected with $\mathcal E$ we obtain
    \[ \delta_1\rho\alpha^*T\leq\varepsilon'P_{\mathbb G}\varepsilon\leq\frac{2\|\varepsilon'Z_{\mathbb G}\|_2^2}{T L_-\xi_-^*\lambda_{\min}(\Gamma_0)}. \]
    Rearranging and using the definition of $\zeta_1$ in \eqref{constants_zetas1-3} yields
    \begin{equation}\label{app_LemA6_ineq1}
        \|\varepsilon'Z_{\mathbb G}\|_2\geq\sqrt{d\rho}\,\zeta_1T.
    \end{equation}
    For the third event, we additionally use $\|Z'Z/T\|\leq2\lambda_{\max}(\Gamma_0)$ on $E_{\max}$, $\|N_{\mathbb G}\|\leq\sqrt{L_+\xi_+^*}$, $\|N_{\mathbb G^*}-N_{\mathbb G}\|\leq2\sqrt\rho$, and $\|\beta_R^*\|_2\leq\sqrt2K$. It follows that this event intersected with $\mathcal E$ implies
    \begin{equation}\label{app_LemA6_ineq2}
        \|\varepsilon'Z_{\mathbb G}\|_2\geq\frac{\sqrt{d\rho}}{\sqrt2}\,\zeta_3T.
    \end{equation}
    Applying Lemma~\ref{lemma_epsilonZG_ineq} to \eqref{app_LemA6_ineq1} and \eqref{app_LemA6_ineq2}, and decreasing the common constant $c>0$ if necessary, bounds the sum of the probabilities of the first and third events intersected with $\mathcal E$ by
    \[ 2(K^2+K)\left(e^{-c\rho\zeta_1^2T}+e^{-c\sqrt\rho\,\zeta_1T}+e^{-c\rho\zeta_3^2T}+e^{-c\sqrt\rho\,\zeta_3T}\right). \]

    For the second event, if $\Psi_{\mathbb G}=0$, its probability is zero. Otherwise, the argument used in \eqref{upper_bound_on_probability_p2} gives
    \[ \mathbb P\left(\varepsilon'\Psi_{\mathbb G}\varepsilon_\bullet\leq-\delta_2\rho\alpha^*T\right)\leq\exp\left(-c\min\left\{\frac{\delta_2^2\rho^2\alpha^{*2}T^2}{\sigma^4\|\Psi_{\mathbb G}\|_F^2},\frac{\delta_2\rho\alpha^*T}{\sigma^2\|\Psi_{\mathbb G}\|}\right\}\right). \]
    Lemma~\ref{lem:localize} bounds the two arguments of the minimum from below by $\rho\theta_2^2T$ and $\sqrt\rho\,\theta_2'T$, respectively. Therefore, the probability is at most $e^{-c\rho\theta_2^2T}+e^{-c\sqrt\rho\,\theta_2'T}$. Combining the three bounds proves \eqref{eq:incr}.
\end{proof}

We now combine the candidate-specific bound with \eqref{eq:pernode-decomp} and \eqref{eq:pernode-union} to prove Proposition~\ref{prop:twostep:clean}. Define the rate constants
\begin{equation}\label{eq:pernode-rates}
    a_L=c\min\{\zeta_1^2,\zeta_3^2,\theta_2^2\},\qquad a_S=c\min\{\zeta_1,\zeta_3,\theta_2'\},\qquad \lambda_*=\min\{a_L,a_S/\sqrt2\}.
\end{equation}

\begin{proof}[Proof of Proposition~\ref{prop:twostep:clean}:]
    Fix $i\in[d]$. We apply \eqref{eq:pernode-decomp} and \eqref{eq:pernode-union} with $\mathcal E=E_{\min}\cap E_{\max}\cap E_\alpha$ as defined above. By \eqref{eq:Ecomp}, the first term in \eqref{eq:pernode-decomp} is at most $2R_{d,T}$. For each aligned labeling in the union in \eqref{eq:pernode-union}, let $m=\rho_g(\mathcal G,\mathcal G^*)$. There are at most $\binom{d-1}{m-1}(K-1)^m$ such labelings with exactly $m$ misgrouped nodes including $i$: choose the remaining $m-1$ nodes and assign each of the $m$ nodes an incorrect label. Moreover,
    \[ \rho=\rho(\mathbb G,\mathbb G^*)=\rho_g(\mathcal G,\mathcal G^*)+\rho_{e,g}(\mathbb G,\mathbb G^*)\geq m. \]
    Each candidate is admissible and aligned, so Lemma~\ref{lem:incr} applies. Since $\Phi(\rho)$ in \eqref{eq:incr} is decreasing in $\rho$, the union bound and $\rho\geq m$ give
    \[ \mathbb P(\{\widehat g_i\neq g_i^*\}\cap\mathcal E)\leq\sum_{m=1}^{d}\binom{d-1}{m-1}(K-1)^m\Phi(m). \]
    To collect the two types of exponential terms, write
    \[ \mathcal L_i(a)=\sum_{m=1}^{d}\binom{d-1}{m-1}(K-1)^me^{-amT},\qquad \mathcal S_i(a)=\sum_{m=1}^{d}\binom{d-1}{m-1}(K-1)^me^{-a\sqrt m\,T},\qquad a>0. \]
    These expressions are the same for every node $i$. Substituting the expression for $\Phi$ and adding $\mathbb P(\mathcal E^c)\leq2R_{d,T}$ yields
    \begin{equation}\label{eq:pernode-bound}
        \mathbb P(\widehat g_i\neq g_i^*)\leq2R_{d,T}+2(K^2+K)\bigl[\mathcal L_i(c\zeta_1^2)+\mathcal S_i(c\zeta_1)+\mathcal L_i(c\zeta_3^2)+\mathcal S_i(c\zeta_3)\bigr]+\mathcal L_i(c\theta_2^2)+\mathcal S_i(c\theta_2').
    \end{equation}
    We now bound $\mathcal L_i(a)$ and $\mathcal S_i(a)$ to simplify \eqref{eq:pernode-bound}. For $\mathcal L_i(a)$, the binomial identity $\sum_{m=1}^{d}\binom{d-1}{m-1}x^m=x(1+x)^{d-1}$ with $x=(K-1)e^{-aT}$ and the inequality $(1+x)^{d-1}\leq e^{(d-1)x}$ give
    \begin{equation}\label{eq:Li}
        \mathcal L_i(a)=(K-1)e^{-aT}\bigl(1+(K-1)e^{-aT}\bigr)^{d-1}\leq(K-1)\exp\bigl(-aT+(d-1)(K-1)e^{-aT}\bigr).
    \end{equation}
    Next, using $\sqrt{n+1}\geq(1+\sqrt n)/\sqrt2$ together with \eqref{technical-lemma-sum_over_m_square_root} of Lemma~\ref{technical-lemma-double_sums} with $q=d-1$ and $\alpha=(a/\sqrt2)T$, we get
    \begin{align}
        \mathcal S_i(a)&=(K-1)e^{-aT}+\sum_{n=1}^{d-1}\binom{d-1}{n}(K-1)^{n+1}e^{-a\sqrt{n+1}T}\nonumber\\[5pt]
        &\leq(K-1)e^{-aT/\sqrt2}\left[1+\sum_{n=1}^{d-1}\binom{d-1}{n}(K-1)^ne^{-(a/\sqrt2)\sqrt n\,T}\right]\nonumber\\[5pt]
        &\leq(K-1)e^{-aT/\sqrt2}\bigl[1+(d-1)(K-1)K^{d-2}e^{-aT/\sqrt2}\bigr].\label{eq:Si}
    \end{align}
    Under \eqref{eq:pernode-sample-size}, we have $(d-1)(K-1)e^{-a_LT}\leq1$ and $(d-1)(K-1)K^{d-2}e^{-a_ST/\sqrt2}\leq1$. Consequently, \eqref{eq:Li} gives $\mathcal L_i(a)\leq e(K-1)e^{-a_LT}$ for every $a\geq a_L$, while \eqref{eq:Si} gives $\mathcal S_i(a)\leq2(K-1)e^{-a_ST/\sqrt2}$ for every $a\geq a_S$. Substituting these bounds into \eqref{eq:pernode-bound} and using \eqref{eq:pernode-rates}, we obtain
    \[ \mathbb P(\widehat g_i\neq g_i^*)\leq2R_{d,T}+CK^3e^{-\lambda_*T} \]
    for an absolute constant $C>0$. Averaging over $i\in[d]$ gives \eqref{eq:pernode-clean}.
\end{proof}

\section{Technical lemmas}\label{appendix_technical_lemmas}
In this section, we present the technical lemmas that were used in the proofs of Theorems \ref{thm-misspecification-probability} and \ref{thm-estimation-error}.

\begin{lemma}\label{lemma_rho-upperbound}
    Under Assumption~\ref{assumption_sparsities}, for two network-grouping parameters $\mathbb G$ and $\mathbb G^*$, we have
    \[ \rho(\mathbb G,\mathbb G^*)\leq d-\left\lceil\frac{d}{K}\right\rceil+2s^*. \]
\end{lemma}

\begin{proof}
    We first bound the two edge terms jointly. Let $q_\cap=\sum_{i,j=1}^d1_{\{a_{ij}=a_{ij}^*=1\}}$ be the number of common edges. There are $s-q_\cap$ edges present only in $A$ and $s^*-q_\cap$ edges present only in $A^*$, so $\rho_e(A,A^*)=s+s^*-2q_\cap$.
    Also, for every $\pi\in\Pi_K$, we have $\rho_{e,g}(\pi(\mathbb G),\mathbb G^*)\leq q_\cap$. Consequently, since $s\leq s^*$ by Assumption~\ref{assumption_sparsities},
    \[ \rho_e(A,A^*)+\rho_{e,g}(\pi(\mathbb G),\mathbb G^*)\leq s+s^*-q_\cap\leq2s^*. \]
    To bound $\min_{\pi\in\Pi_K}\rho_g(\pi(\mathcal G),\mathcal G^*)$, we introduce the matrix $C\in\mathbb{N}_0^{K\times K}$ with elements $c_{l, k}=|\{i\in[d]:\,g_i=l, g_i^*=k\}|$. Then, $\sum_{l=1}^K\sum_{k=1}^Kc_{l, k}=d$, for $k, l\in[K]$. For a permutation $\pi\in\Pi_K$, the quantity $S(\pi)=\sum_{k=1}^Kc_{\pi^{-1}(k), k}$ expresses the number of matches after permutation, namely, $\sum_{i=1}^d1_{\{\pi(g_i)=g_i^*\}}$. We observe that
    \begin{align*}
        \max_{\pi\in\Pi_K}S(\pi)&\geq\frac{1}{K!}\sum_{\pi\in\Pi_K}\sum_{k=1}^Kc_{\pi^{-1}(k), k}=\frac{1}{K!}\sum_{k=1}^K\sum_{\pi\in\Pi_K}c_{\pi^{-1}(k), k} \\[5pt] &=
        \frac{1}{K!}\sum_{k=1}^K(K-1)!\sum_{l=1}^Kc_{l, k}=
        \frac{1}{K}\sum_{k,l=1}^Kc_{l, k}=\frac{d}{K}. 
    \end{align*}
    Since the quantity $\max_{\pi\in\Pi_K}S(\pi)$ is a non-negative integer, the above yields $\max_{\pi\in\Pi_K}S(\pi)\geq\lceil\frac{d}{K}\rceil$. Therefore,
    \[ \min_{\pi\in\Pi_K}\rho_g(\pi(\mathcal{G}), \mathcal{G}^*)=\min_{\pi\in\Pi_K}\sum_{i=1}^d1_{\{\pi(g_i)\neq g_i^*\}}=d-\max_{\pi\in\Pi_K}S(\pi)\leq d-\Big\lceil{\frac{d}{K}\Big\rceil}. \]
    Combining the three bounds, we get the desired upper bound.
\end{proof}

\vspace{0.3cm}
\begin{lemma}\label{lemma-lower_bound_on_expectation_of_product}
    Suppose that Assumption \ref{assumption_xis} holds. For any network-grouping parameter $\mathbb{G}$, we have
    \begin{equation}\label{cor-ineq-EZG'ZG}
        L_{-}\xi_{-}^*\lambda_{\min}(\Gamma_0)T\leq\lambda_{\min}(\mathbb{E}[Z'_{\mathbb{G}}Z_{\mathbb{G}}])\leq\lambda_{\max}(\mathbb{E}[Z'_{\mathbb{G}}Z_{\mathbb{G}}])\leq L_{+}\xi_{+}^*\lambda_{\max}(\Gamma_0)T.
    \end{equation}
\end{lemma}

\begin{proof}
    For the lower bound of the minimum eigenvalue, we use Lemma \ref{lemma-min-eigenvalue-of-product} to get
    \begin{align*}
        \lambda_{\min}(\mathbb{E}[Z'_{\mathbb{G}}Z_{\mathbb{G}}])&=\lambda_{\min}\left(N'_{\mathbb{G}}\mathbb{E}[Z'Z]N_{\mathbb{G}}\right)\\[5pt] &\geq
        \lambda_{\min}(N'_{\mathbb{G}}N_{\mathbb{G}})\lambda_{\min}\left(\mathbb{E}\left[\frac{Z'Z}{T}\right]\right)T\\[5pt] &=
        \xi_{-}\lambda_{\min}(\Gamma_0)T\geq L_{-}\xi_{-}^*\lambda_{\min}(\Gamma_0)T.
    \end{align*}
    For the upper bound of the maximum eigenvalue, we use the submultiplicativity of the spectral norm to get
    \begin{align*}
        \lambda_{\max}(\mathbb{E}[Z'_{\mathbb{G}}Z_{\mathbb{G}}])&=\|\mathbb{E}[Z'_{\mathbb{G}}Z_{\mathbb{G}}]\|=\|N'_{\mathbb{G}}\mathbb{E}[Z'Z]N_{\mathbb{G}}\|\\[5pt] &\leq T\|N_{\mathbb{G}}\|^2\left\|\mathbb{E}\left[\frac{Z'Z}{T}\right]\right\|= 
        \lambda_{\max}(N'_{\mathbb{G}}N_{\mathbb{G}})\lambda_{\max}(\Gamma_0)T\\[5pt] &
        =\xi_{+}\lambda_{\max}(\Gamma_0)T\leq L_{+}\xi_{+}^*\lambda_{\max}(\Gamma_0)T.
    \end{align*}
\end{proof}

\vspace{0.3cm}
\begin{lemma}\label{lemma_epsilonZG_ineq}
For $\eta>0$, we have
\begin{align*}
    &\mathbb{P}\left( \|\varepsilon'Z_{\mathbb{G}}\|_2 > \eta T \right)\leq2(K^2+K)\exp\left( -c \min\left\{ \eta^2\frac{T}{d},\ \eta\frac{T}{\sqrt{d}} \right\} \right),
\end{align*}
where $c=c(\sigma, K, C^*)>0$ is a constant depending on $\sigma, K$, and $C^*$.
\end{lemma}

\begin{proof}
By \eqref{epsilon_quadratic_form2} and \eqref{epsilons_relations},
\begin{equation}\label{eqn-decomp_of_epsilon'ZG}
    \begin{aligned}
        \left\|\varepsilon'Z_{\mathbb{G}}\right\|_2^2&=\sum_{k,l=1}^K|\varepsilon'\widetilde{\Psi}_{\mathbb{G},kl}\varepsilon_{\bullet}|^2+\sum_{k=1}^K|\varepsilon'\widetilde{\Psi}_{\mathbb{G},k}\varepsilon_{\bullet}|^2 \\[5pt] &=
        \sum_{k,l=1}^K|\,\widetilde{\varepsilon}'P'_{+}\widetilde{\Psi}_{\mathbb{G},kl}P_{-}\widetilde{\varepsilon}\,|^2+\sum_{k=1}^K|\,\widetilde{\varepsilon}'P'_{+}\widetilde{\Psi}_{\mathbb{G},k}P_{-}\widetilde{\varepsilon}\,|^2.
    \end{aligned}
\end{equation}
Then, by using the Hanson-Wright inequality, the bounds \eqref{lemma_FrobSpec_ineq_Psi_tilda_kl} and \eqref{lemma_FrobSpec_ineq_Psi_tilda_k} of Proposition \ref{prop-Frobenius_Spectral_norm_bounds}, and \eqref{norms_of_P_matrices}, we get for some absolute constant $c'>0$,
    \begin{align*}
    &\mathbb{P}\left( \|\varepsilon'Z_{\mathbb{G}}\|_2 > \eta\,T \right) 
    = \mathbb{P}\left( \|\varepsilon'Z_{\mathbb{G}}\|_2^2 > \eta^2T^2 \right) \\[10pt] &\quad\leq 
    \sum_{k,l=1}^K \mathbb{P}\left( |\,\widetilde{\varepsilon}'P'_{+}\widetilde{\Psi}_{\mathbb{G},kl}P_{-}\widetilde{\varepsilon}\,| > \frac{\eta\,T}{\sqrt{K^2 + K}} \right) 
    + \sum_{k=1}^K \mathbb{P}\left( |\,\widetilde{\varepsilon}'P'_{+}\widetilde{\Psi}_{\mathbb{G},k}P_{-}\widetilde{\varepsilon}\,| > \frac{\eta\,T}{\sqrt{K^2 + K}} \right) \\[10pt]
    &\quad \leq
    2\sum_{k,l=1}^K\exp\left( -c'\min\left\{ \frac{\eta^2 T^2}{\sigma^4(K^2+K)\| \widetilde{\Psi}_{\mathbb{G},kl}\|_F^2}, \frac{\eta\,T}{\sigma^2\sqrt{K^2+K}\| \widetilde{\Psi}_{\mathbb{G},kl}\|}\right\} \right) \\[5pt] &\hspace{10mm}+2\sum_{k=1}^K\exp\left( -c'\min\left\{\frac{\eta^2 T^2}{\sigma^4(K^2+K)\|\widetilde{\Psi}_{\mathbb{G},k}\|_F^2}, \frac{\eta\,T}{\sigma^2\sqrt{K^2+K}\|\widetilde{\Psi}_{\mathbb{G},k}\|}\right\} \right) \\[10pt]
    &\quad\leq
    2(K^2+K)\exp\left( -c'\min\left\{\frac{(1-C^{*2})\eta^2T}{\sigma^4(K^2+K)d}, \frac{(1-C^*)\eta\,T}{\sigma^2\sqrt{(K^2+K)d}} \right\} \right) \\[10pt]
    &\quad\leq
    2(K^2+K)\exp\left( -c'\min\left\{ \frac{1-C^{*2}}{\sigma^4(K^2+K)},\ \frac{1-C^*}{\sigma^2\sqrt{(K^2 + K)}} \right\} \min\left\{ \frac{\eta^2 T}{d},\ \frac{\eta\,T}{\sqrt{d}} \right\} \right),
\end{align*}
and setting $c=c(\sigma, K, C^*)=c'\min\left\{ \frac{1-C^{*2}}{\sigma^4(K^2+K)},\ \frac{1-C^*}{\sigma^2\sqrt{(K^2 + K)}} \right\}$ we get the desired inequality.
\end{proof}

\vspace{0.3cm}
\begin{lemma}\label{technical-lemma-double_sums}
    For non-negative integers $q, q_2\geq q_1$ with $2q_1<q_2+1$, we have
    \begin{align}\label{technical-lemma_double_sum_over_m_power_p}
        &\sum_{m=1}^{q_1}\binom{q_2}{m}e^{-\alpha m^p} \leq
        q_2 e^{-\alpha}+\frac{q_2-q_1+1}{q_2-2q_1+1}\binom{q_2}{q_1}e^{-2^p\alpha}, \quad p\in\left\{\frac{1}{2},\,1,\,2\right\},
    \end{align}
    \begin{align}\label{technical-lemma-sum_over_m_squared}
        &\sum_{m=1}^q\binom{q}{m}(K-1)^me^{-\alpha m^2} \leq q(K-1)\exp\left(-\alpha+\widetilde{W}(\alpha, q, K)\right),
    \end{align}
    \begin{align}\label{technical-lemma-sum_over_m_square_root}
        &\sum_{m=1}^q\binom{q}{m}(K-1)^me^{-\alpha \sqrt{m}} \leq q(K-1)K^{q-1}e^{-\alpha},
    \end{align}
    where 
    \[ \widetilde{W}(\alpha, q, K)=\frac{W^2(2q(K-1)\alpha e^{-2\alpha})+2W(2q(K-1)\alpha e^{-2\alpha})}{4\alpha} \]
    with the Lambert function $W$ defined as the inverse of the function $x\mapsto xe^x$.
\end{lemma}

\begin{proof}
    To prove \eqref{technical-lemma_double_sum_over_m_power_p},
    we first write 
    \begin{equation}\label{too_many_equations_3}
        \sum_{m=1}^{q_1}\binom{q_2}{m}e^{-\alpha m^p}\leq q_2e^{-\alpha}+e^{-2^p\alpha}\sum_{m=2}^{q_1}\binom{q_2}{m}.
    \end{equation}
    For the sum of the binomial terms, note first that for $2\leq m\leq q_1$, we have
    \[ \frac{\binom{q_2}{m-1}}{\binom{q_2}{m}}=\frac{m}{q_2-m+1}\leq\frac{q_1}{q_2-q_1+1}=:r<1. \]
    Iterating, we get
    \[ \binom{q_2}{m}\leq r^{q_1-m}\binom{q_2}{q_1}, \]
    and thus,
    \begin{equation}\label{too_many_equations_4}
        \sum_{m=2}^{q_1}\binom{q_2}{m}\leq\binom{q_2}{q_1}\sum_{j=0}^{q_1-2}r^j\leq\frac{1}{1-r}\binom{q_2}{q_1}=\frac{q_2-q_1+1}{q_2-2q_1+1}\binom{q_2}{q_1}.
    \end{equation}
    Combining \eqref{too_many_equations_4} with \eqref{too_many_equations_3}, we obtain \eqref{technical-lemma_double_sum_over_m_power_p}.
    
    To prove \eqref{technical-lemma-sum_over_m_squared}, the idea is to relate the quadratic term to an appropriate linear term and then utilize the binomial expansion. Note that for every $\lambda, m\geq0$, 
    \[ \alpha m^2\geq\lambda m-\frac{\lambda^2}{4\alpha} \]
    and hence,
    \begin{equation}\label{ineq_S_q(K-1)}
        \begin{aligned}
            S &:= \sum_{m=1}^q\binom{q}{m}(K-1)^me^{-\alpha m^2}\leq e^{\frac{\lambda^2}{4\alpha}}\sum_{m=1}^q\binom{q}{m}(K-1)^me^{-\lambda m} \\[5pt] &=
            e^{\frac{\lambda^2}{4\alpha}}\left(\left(1+(K-1)e^{-\lambda}\right)^q-1\right)\leq q(K-1)e^{\frac{\lambda^2}{4\alpha}-\lambda+q(K-1)e^{-\lambda}}=:q(K-1)e^{h(\lambda)},
        \end{aligned}
    \end{equation}
    where in the last inequality we used $(1+x)^q-1=e^{qx}-1\leq qxe^{qx}$ for $x\geq0$, $q\geq1$.
    To minimize $h(\lambda)$, we solve
    \[ h'(\lambda^*)=0\Leftrightarrow \frac{\lambda^*}{2\alpha}-1-q(K-1)e^{-\lambda^*}=0 \Leftrightarrow (\lambda^*-2\alpha) e^{\lambda^*-2\alpha}= 2\alpha q(K-1)e^{-2\alpha} \Leftrightarrow \]
    \[\lambda^*=2\alpha+W\left(2\alpha q(K-1)e^{-2\alpha}\right), \]
    where $W$ is the Lambert function, defined as the inverse of the function $x\mapsto xe^x$. Plugging back $\lambda=\lambda^*$ into \eqref{ineq_S_q(K-1)} and using $q(K-1)e^{-\lambda^*}=\frac{\lambda^*}{2\alpha}-1$, we get
    \begin{align*}
        S &\leq q(K-1)e^{\frac{(2\alpha+W(2q(K-1)\alpha e^{-2\alpha}))^2}{4\alpha}-2\alpha-W(2q(K-1)\alpha e^{-2\alpha})+q(K-1)e^{-2\alpha-W(2q(K-1)\alpha e^{-2\alpha})}} \\[5pt] &=
        q(K-1)e^{\frac{(2\alpha+W(2q(K-1)\alpha e^{-2\alpha}))^2}{4\alpha}-2\alpha-W(2q(K-1)\alpha e^{-2\alpha})+\frac{2\alpha+W(2q(K-1)\alpha e^{-2\alpha})}{2\alpha}-1} \\[5pt] &=
        q(K-1)e^{\frac{4\alpha^2+4\alpha W(2q(K-1)\alpha e^{-2\alpha})+W^2(2q(K-1)\alpha e^{-2\alpha})}{4\alpha}-2\alpha-W(2q(K-1)\alpha e^{-2\alpha})+\frac{W(2q(K-1)\alpha e^{-2\alpha})}{2\alpha}}     \\[5pt] &=
        q(K-1)e^{-\alpha+\frac{W^2(2q(K-1)\alpha e^{-2\alpha})+2W(2q(K-1)\alpha e^{-2\alpha})}{4\alpha}}.
    \end{align*}
    
    To prove \eqref{technical-lemma-sum_over_m_square_root}, we start with the identity 3.471.15 in \cite{gradshteyn2014table}:
    \begin{equation}\label{identity_book_integrals}
        \int_0^\infty t^{-\frac{1}{2}}e^{-\frac{\beta}{t}-\gamma t}dt=\sqrt{\frac{\pi}{\gamma}}e^{-2\sqrt{\beta\gamma}}.
    \end{equation}
    Applying \eqref{identity_book_integrals} with $\beta=\frac{\alpha^2}{4}$ and $\gamma=m$, we get 
    \begin{align*}
        \int_0^\infty t^{-\frac{1}{2}}e^{-\frac{\alpha^2}{4t}-mt}dt=\sqrt{\frac{\pi}{m}}e^{-\alpha\sqrt{m}}.
    \end{align*}
    Differentiating with respect to $\alpha$ yields
    \begin{equation}\label{identity_exp_minus_sqrt}
        e^{-\alpha\sqrt{m}}=\frac{\alpha}{2\sqrt{\pi}}\int_0^\infty t^{-\frac{3}{2}}\exp\left( -\frac{\alpha^2}{4t}-mt \right)dt.
    \end{equation}
    It follows that
    \begin{align*}
        &\sum_{m=1}^q\binom{q}{m}(K-1)^m e^{-\alpha\sqrt{m}} \\[5pt] &\hspace{5mm}=
        \frac{\alpha}{2\sqrt{\pi}}\int_0^\infty t^{-\frac{3}{2}}e^{-\frac{\alpha^2}{4t}}\sum_{m=1}^q\binom{q}{m}\left( (K-1)e^{-t} \right)^m dt      \\[5pt] &\hspace{5mm}=
        \frac{\alpha}{2\sqrt{\pi}}\int_0^\infty t^{-\frac{3}{2}}e^{-\frac{\alpha^2}{4t}}\left(\left( 1+(K-1)e^{-t} \right)^q-1\right) dt \\[5pt] &\hspace{5mm}\leq
        \frac{\alpha}{2\sqrt{\pi}}\int_0^\infty t^{-\frac{3}{2}}e^{-\frac{\alpha^2}{4t}}q(K-1)e^{-t}\left( 1+(K-1)e^{-t} \right)^{q-1} dt \\[5pt] &\hspace{5mm}\leq
        q(K-1)K^{q-1}\frac{\alpha}{2\sqrt{\pi}}\int_0^\infty t^{-\frac{3}{2}}e^{-\frac{\alpha^2}{4t}}e^{-t} dt \\[5pt] &\hspace{5mm}=
        q(K-1)K^{q-1}e^{-\alpha},
    \end{align*}
    where the first inequality results from $(1+x)^q-1\leq qx(1+x)^{q-1}$, $x>0$, and the last equality follows from \eqref{identity_exp_minus_sqrt} with $m=1$.
\end{proof}

\vspace{0.3cm}
\begin{lemma}\label{lemma-Wtilde_ineq}
For $x>0$, $q>0$, and $K\geq1$, define
\[ \widetilde{W}(x,q,K)=\frac{W^2(2q(K-1)x e^{-x})+2W(2q(K-1)x e^{-x})}{4x}, \]
where $W$ is the Lambert function. Then,
\[ \widetilde{W}(x,q,K) \leq q(K-1)e^{-x}, \]
for all $x>0$.
\end{lemma}

\begin{proof}
Fix $x>0$ and let $y=W(2q(K-1)x e^{-x})\geq0$. Using the defining identity $W(t)e^{W(t)}=t$ of the Lambert function, we get $y e^{y}=2q(K-1)x e^{-x}$
and thus, since $y+2\leq2e^{y}$ for all $y\geq0$, 
\[ \widetilde{W}(x,q,K)=\frac{y^2+2y}{4x}\leq\frac{2ye^y}{4x}=q(K-1)e^{-x}. \]
\end{proof}

\end{document}